\documentclass[11pt,a4paper]{article}
\usepackage[margin=27mm,top=22.5mm,bottom=21mm]{geometry}
\usepackage[T1]{fontenc}
\usepackage{lmodern,microtype,mathtools,amssymb,amsthm}
\usepackage{xcolor,needspace,tikz}
\definecolor{ink}{RGB}{38,68,93}
\usepackage[colorlinks=true,linkcolor=ink,citecolor=ink,urlcolor=ink]{hyperref}
{\theoremstyle{definition}
\newtheorem{definition}{Definition}
\newtheorem{assumption}{Assumption}}
\newtheorem{theorem}{Theorem}
\newtheorem{lemma}{Lemma}[section]
\newtheorem{proposition}[lemma]{Proposition}
{\theoremstyle{remark}
\newtheorem{remark}{Remark}[section]}
\numberwithin{equation}{section}
\newif\ifreview
\reviewfalse
\definecolor{editred}{RGB}{187,23,37}
\makeatletter
\newcommand{\revcolor}{\ifreview\color{editred}\def\@linkcolor{editred}\def\@citecolor{editred}\def\@urlcolor{editred}\fi}
\makeatother
\DeclareRobustCommand{\rev}[1]{{\revcolor #1}}

\title{Convergence to equilibrium in the nonlinear noisy\\ leaky integrate-and-fire model: relaxed flux integrals}
\author{Xu'an Dou\thanks{\scriptsize Sorbonne Universit\'e, CNRS, Universit\'e Paris Cit\'e, Laboratoire Jacques-Louis Lions, F-75005 Paris,~France.}
  \and Qingyou He\footnotemark[1]
  \and Beno\^it Perthame\thanks{\scriptsize Sorbonne Universit\'e, CNRS, Universit\'e Paris Cit\'e, Inria, Laboratoire Jacques-Louis Lions, F-75005 Paris,~France.}
  \and Delphine Salort\footnotemark[1]}
\date{ 11 December 2026}
\newcommand{\stationaryfigure}{%
\begin{tikzpicture}[x=2cm,y=2.25cm,>=stealth,font=\small,
  ax/.style={->,black!75,thin},curve/.style={ink,line width=1.05pt},
  guide/.style={densely dashed,black!42,thin}]
  \begin{scope}
    \draw[ax] (-2.05,0)--(1.24,0) node[right] {$v$};
    \draw[ax] (-2,0)--(-2,1.04) node[above] {$p_*(v)$};
    \foreach \x in {-2,-1,0,1}
      \draw (\x,0)--++(0,-.036) node[below,inner sep=2pt] {$\x$};
    \foreach \y in {0.4,0.8}
      \draw (-2,\y)--++(-.04,0) node[left,inner sep=2pt] {$\y$};
    \draw[guide] (0,0)--(0,0.790304);
    \draw[curve] (-2,0.007296)
      .. controls (-1.93333,0.009408) and (-1.86667,0.012316) .. (-1.80,0.016707)
      .. controls (-1.73333,0.021098) and (-1.66667,0.026976) .. (-1.60,0.035316)
      .. controls (-1.53333,0.043657) and (-1.46667,0.054476) .. (-1.40,0.068914)
      .. controls (-1.33333,0.083351) and (-1.26667,0.101438) .. (-1.20,0.124134)
      .. controls (-1.13333,0.146831) and (-1.06667,0.174176) .. (-1.00,0.206412)
      .. controls (-0.93333,0.238647) and (-0.86667,0.275804) .. (-0.80,0.316835)
      .. controls (-0.73333,0.357866) and (-0.66667,0.402773) .. (-0.60,0.448941)
      .. controls (-0.53333,0.495108) and (-0.46667,0.542492) .. (-0.40,0.587220)
      .. controls (-0.33333,0.631949) and (-0.26667,0.673938) .. (-0.20,0.709038)
      .. controls (-0.13333,0.744138) and (-0.06667,0.772257) .. (0.00,0.790304)
      .. controls (0.06667,0.764522) and (0.13333,0.727099) .. (0.20,0.680662)
      .. controls (0.26667,0.634224) and (0.33333,0.578853) .. (0.40,0.519189)
      .. controls (0.46667,0.459525) and (0.53333,0.395679) .. (0.60,0.332823)
      .. controls (0.66667,0.269968) and (0.73333,0.208192) .. (0.80,0.151649)
      .. controls (0.86667,0.095106) and (0.93333,0.043830) .. (1.00,0.000000);
  \end{scope}
  \begin{scope}[xshift=7.65cm]
    \draw[ax] (-2.05,0)--(1.24,0) node[right] {$v$};
    \draw[ax] (-2,0)--(-2,1.04) node[above] {$J_*(v)$};
    \foreach \x in {-2,-1,0,1}
      \draw (\x,0)--++(0,-.036) node[below,inner sep=2pt] {$\x$};
    \draw[guide] (-2,.54) node[left,black] {$n_*$}--(0,.54)--(0,0);
    \draw[guide] (1,0)--(1,.54);
    \draw[curve] (-2,0)--(0,0) (0,.54)--(1,.54);
    \draw[->,ink,line width=1.05pt] (.34,.54)--(.63,.54);
    \draw[->,brown!78!black,semithick] (1,.60)
        .. controls (1,1.06) and (0,1.06) .. (0,.60)
        node[midway,above,inner sep=2pt] {reset};
    \foreach \x/\y in {0/0,0/.54,1/.54}
      \draw[ink,fill=white,semithick] (\x,\y) circle[radius=1.5pt];
  \end{scope}
\end{tikzpicture}%
}
\begin{document}
\maketitle
\begin{abstract}
The nonlinear noisy leaky integrate-and-fire model is a Fokker-Planck equation for a mean-field neuron network. For the inhibitory case, we prove convergence to equilibrium for any coupling strength and general initial data. For a certain excitatory regime with $0<b<1$, we give a sharp condition on the initial mass distribution that ensures global existence, and then we prove convergence to equilibrium. The key is to introduce what we call \emph{relaxed flux integrals} --  they satisfy non-standard parabolic equations with resets and their boundary derivatives at thresholds give the difference between the firing rate and a reference rate. A comparison principle for their evolution equations allows us to prove exponential decay using supersolutions and
subsolutions.
\end{abstract}

\section{Introduction}
\subsection{The model and its stationary state}

We consider the nonlinear noisy leaky integrate-and-fire (NNLIF)
model~\cite{ccp,carrillo-roux}. The probability density $p(t,v)$ on $(-\infty,1)$ and
the firing rate $N(t)$ satisfy the Fokker--Planck equation
\begin{equation}\label{eq:model}
\begin{aligned}
 \partial_t p+\partial_v\!\left[(h-v+bN(t))p\right]
      &=a\partial_{vv} p+N(t)\delta_0, &&t>0,\ v<1,\\
 p(t,1)&=0, & N(t)&=-a\partial_v p(t,1^-),\\
 p(0,v)&=p_0(v).
\end{aligned}
\end{equation}
Here $a>0$, $b,h\in\mathbb R$ and $p_0$ is a probability density.
The probability current {is given by}
\begin{equation}\label{eq:J}
     J(t,v)=(h-v+bN(t))p(t,v)-a\partial_v p(t,v)\rev{.}
\end{equation}
Since $p(t,1)=0$, we have $N(t)=J(t,1^-)$.
The boundary flux $N(t)$ thus gives rise to the two most notable terms
in the equation. The Dirac source $N(t)\delta_0$ reinjects this flux
at $v=0$, preserving the total mass. The drift term
$\partial_v(bN(t)p)$ makes the equation nonlinear.

Equation~\eqref{eq:model} gives a mean-field description of a population
of spiking neurons~\cite{brunel-hakim,brunel}. Here $p(t,v)$ is the
probability density of the membrane potential $v$ at time $t$. Between spikes, the potential relaxes
towards its resting value $h$, while fluctuations in the input give rise
to diffusion with coefficient $a$. When the potential reaches $1$, the neuron spikes
and its potential is reset to $0$. The firing rate $N(t)$ is the
mean number of spikes per neuron per unit time. Through the drift
$bN(t)$, spikes push other neurons away from threshold under inhibition
($b<0$) and towards threshold under excitation ($b>0$).

We are interested in the convergence of solutions of~\eqref{eq:model}
to a stationary state, i.e.
\enlargethispage{1.15\baselineskip}
\[
 p(t,\cdot)\longrightarrow p_*\quad\text{in }L^1(-\infty,1),
 \qquad N(t)\longrightarrow n_*
 \qquad\text{as }t\to\infty.
\] Specifically we focus on the strongly nonlinear regimes where a rigorous justification has been missing.

\begin{figure}[!ht]
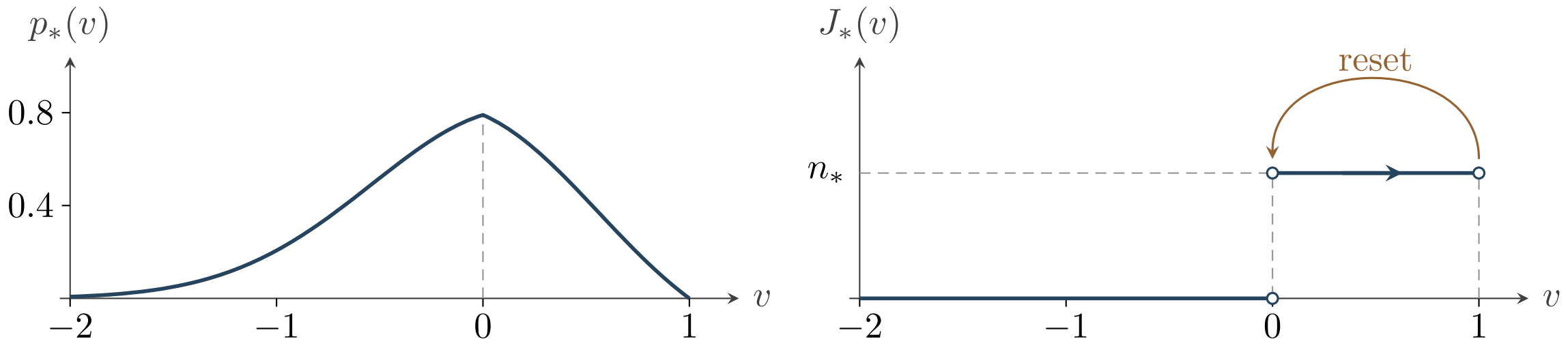

\centering
\stationaryfigure
\caption{Stationary density and probability current for $a=h=1/2$ and
$b=-1$ ($n_*\simeq 0.329$). The curved arrow represents the return of probability from threshold to reset.}
\label{fig:stationary}
\end{figure}

Convergence to a stationary state is the simplest form of long-time
behavior. It can be interpreted as asynchronous firing~\cite{brunel}.
Individual neurons continue to spike and reset, while the voltage
distribution and the population firing rate remain constant. Indeed, let $(p_*,n_*)$ be a stationary solution with $n_*>0$.
Its probability current satisfies $\partial_v J_*=n_*\delta_0$ and
vanishes at $-\infty$. Hence, away from reset (see also~\cite[Section~3.1]{ccp}),
\begin{equation}\label{eq:stationary-flux-intro}
 J_*(v)=(h-v+bn_*)p_*(v)-a \partial_v p_*(v)=n_*\mathbf{1}_{(0,1)}(v).
\end{equation}
Thus probability flows from reset to threshold at a constant net
rate $n_*$ even though the density is stationary (Figure~\ref{fig:stationary}).
In physical terms, this is a \emph{non-equilibrium stationary
state}~\cite{evans-majumdar}. In computational neuroscience, a common starting point is to compute the stationary states and then
analyze their linear stability (see, e.g., \cite[Sections~3.2--3.3]{brunel-hakim} and
\cite[Sections~4--5]{brunel}). Understanding the global convergence problem thus help us understand to what extend the stationary solution represents a typical behavior of \eqref{eq:model}. 

\paragraph{Previous results and difficulties.} The dynamical behavior of~\eqref{eq:model} is indeed more diverse than simply convergence and depends strongly on the sign of $b$. A classical solution can be continued as long as the firing rate $N(t)$ remains bounded \cite{cg}. For $b<0$, global existence is known \cite{cg,cpss} and the stationary state is unique \cite{ccp}. For $b>0$, the firing rate can blow up in finite time time. Indeed, for any fixed $b>0$,
however small, the firing rate blows up in finite time if enough
initial mass is concentrated near threshold~\cite{ccp,rs}. For $b$ large enough, any probability density initial data blows up \cite{rs}. On the other hand, if we fix the initial data first, global existence holds for
sufficiently small $b>0$, see \cite{dirt2015} for a probability proof and \cite{rs} for a PDE proof.

As for convergence to equilibrium, the pioneering work \cite{ccp} treats the linear case $b=0$ via the relative entropy method, which is extended to the weak coupling regime (small $|b|$) in \cite{cpss} (see also \cite{rs}). A systematic study based on linearization around the equilibrium is given in \cite{ccr}, which gives stability/instability criteria and in particular proves local convergence towards stationary state for arbitrary $b<0$. For a prescribed time-dependent input, \cite{rieutord-salort} used the
Doeblin--Harris method to give sufficient conditions for exponential
convergence. What is missing is a global convergence theory without requirements on the coupling strengths or initial distance to the stationary state.

The difficulties in~\eqref{eq:model} lies in the interplay between
noise, spiking and interaction. The same boundary flux
$N(t)=-a\partial_v p(t,1^-)$ determines both the singular source at
reset and the nonlinear drift at every voltage. This dependence is singular: for instance, the
$L^1$ distance between two densities gives no control over the
difference of their firing rates. Moreover, one may not in general
expect $N(t)$ to approach its stationary value monotonically. Under strong
inhibition, introducing a synaptic delay can
lead to sustained periodic oscillations~\cite{brunel-hakim,irss}. More recently, a global Lyapounov structure is developed for a related model of pulse-coupled oscillators \cite{cdrz}, which can be viewed as a version of \eqref{eq:model} with no diffusion $a=0$. However that structure no longer persists as $a>0$. The loss of this structure in the presence of diffusion has a natural microscopic interpretation. Without noise, neurons receiving the same
input remain ordered by voltage between spikes. Independent Brownian
motions allow their voltages to cross, thus destroying this order-preserving property. No gradient flow or nonlinear entropy structure is found for \eqref{eq:model} so far.

Similar mechanisms also appear in other models outside neuroscience, including the supercooled Stefan problem \cite{dns}, the model of default contagion~\cite{hls} and the banking model~\cite{eil}.

To summarize, previous results and numerical evidence (e.g.,~\cite{hlxz2021,crl2021}) suggest the following picture of \eqref{eq:model} (see also the nice summary in \cite{ccr}). In the inhibitory case $b<0$, the solution exists globally and the steady state is unique. It is natural to expect that solutions
converge to the unique stationary state, however strong the inhibition
and however far the initial density is from equilibrium. In the excitatory case $b>0$, there is no stationary state when $b$ is large, but the steady state is still unique in certain regime when $b>0$ is of moderate size. We may still expect solutions that do not blow up in finite time to converge to it. A rigorous justification of these intuitions has been missing unless $|b|$ is small or the initial data are close to equilibrium, which reflects our lack of understanding of the global, nonlinear structure of \eqref{eq:model}.

\Needspace{16\baselineskip}
\subsection{Main results}\label{sec:main-results}

\paragraph{Notion of solution} We first clarify the notion of solution of \eqref{eq:model} in this work (cf.\cite{cg,crss,rs}).

\begin{definition}\label{def:classical-probability}
Let $p_0$ be a probability density on $(-\infty,1)$ satisfying Assumption~\ref{ass:classical-data} below, and let
$0<T_*\le\infty$. A \emph{classical solution}
of~\eqref{eq:model} on $[0,T_*)$ with initial density $p_0$ is a pair
$(p,N)$ with the following properties.

\begin{enumerate}
\renewcommand{\labelenumi}{(\roman{enumi})}
\setlength{\itemsep}{2pt}
\setlength{\parskip}{0pt}
\item The density $p$ is continuous and nonnegative on
$[0,T_*)\times(-\infty,1]$ and has mass one at each time $t\in[0,T_*)$, with $p(0,v)=p_0(v)$.
It is $C^{1,2}$ in $(t,v)$ for $0<t<T_*$ and $v\in(-\infty,0)\cup(0,1)$. For $0<t<T_*$,
the one-sided derivatives in $v$ at $v=0$ and at $v=1$ exist,
and $p(t,v)$ and $\partial_v p(t,v)$ tend to zero as $v\to-\infty$. 

\item The firing rate is continuous on $[0,T_*)$, with $N(0)=-a\partial_v p_0(1^-)$.

\item The equation in~\eqref{eq:model} holds in distributions on
$(0,T_*)\times(-\infty,1)$ and classically away from reset.
The two conditions at $v=1$ hold pointwise for $0\le t<T_*$.

\end{enumerate}
\end{definition}

Throughout this paper we make the following assumption on the initial data.

\begin{assumption}[Classical initial data]\label{ass:classical-data}
The initial {probability} density $p_0$ is continuous on $(-\infty,1]$ and is $C^1$
on each of the intervals $(-\infty,0]$ and $[0,1]$. We assume that
$p_0(1)=0$ and that $p_0(v),\partial_v p_0(v)\to0$ as $v\to-\infty$.
\end{assumption}

For such initial data, there exists a unique local classical solution
$(p,N)$ with $p$ and $N$ continuous up to $t=0$. If $b<0$, the solution is global. In general, the solution can be
continued as long as the firing rate remains bounded. In other words,
if the maximal time of existence $T_*$ is finite, then
$\limsup_{t\uparrow T_*}N(t)=\infty$, see \cite{cg} and \cite[Definition~2.1 and Theorems~4.3 and~4.6]{crss} with zero delay.

\begin{remark}\label{rem:rough-data}
For simplicity we work under Assumption~\ref{ass:classical-data}. Lower regularity for the initial data is possible, see for instance the discussion following Theorem~1.11 in~\cite{cpss,carrillo-roux}. For our proofs, to use comparison principle it is convenient to have continuous and bounded density at $t=0$, otherwise we might use parabolic regularization and compare at a time $s>0$.
\end{remark}

For Theorem~\ref{thm:inhib} and for the convergence part of Theorem~\ref{thm:exc}, we also assume that the initial density has finite first absolute moment,
\begin{equation}\label{as:first-moment}
    \int_{-\infty}^1 |v|p_0(v)\,dv<\infty.
\end{equation}  Our first result gives a global characterization of the inhibitory case.

\Needspace{9\baselineskip}
\begin{theorem}\label{thm:inhib}
Let $a>0$, $b<0$ and $h\in\mathbb R$. Then there is a unique stationary probability density $p_*$, with firing
rate $n_*>0$. Let $p_0$ satisfy Assumption~\ref{ass:classical-data} and~\eqref{as:first-moment}. Then, the corresponding classical solution $(p,N)$ of~\eqref{eq:model} is global,  and there exists some $C<\infty$ such that 
\[
 |N(t)-n_*|+\|p(t,\cdot)-p_*\|_1
       \le C e^{-\lambda t},\qquad t\ge0, 
 \qquad
 \lambda=\begin{cases}
  1,&h\le0,\\[2pt]
  (h/a)/(e^{h/a}-1),&h>0 .
 \end{cases}
\]
\end{theorem}
The convergence rate $\lambda$ is independent of $b$. It is one if the leaky potential is at or below reset ($h\leq0$) and is less than one when $h>0$. The prefactor $C$ may depend on the
solution. 

We stress that we make no smallness assumption on either the strength
of inhibition $|b|$ or the initial distance to equilibrium. This is thus a global characterization in the strongly nonlinear regime. As aforementioned, previous results by relative entropies only work for $|b|$ small \cite{ccp,cpss}. The linearized framework in \cite{ccr} requires either small $|b|$ or initial data
sufficiently close to a stationary state.

Our second result is in the mildly excitatory regime with a condition on the leaky potential ($0<b<1,h\leq1-b$), and it gives a sufficient condition in terms of the initial mass near threshold for global existence and convergence.

\begin{theorem}\label{thm:exc}
Let $a>0$, $0<b<1$, and $h\le1-b$. Let $p_0$ satisfy Assumption~\ref{ass:classical-data} and suppose that
\begin{equation}\label{eq:tail}
 b\int_v^1p_0(w)\,dw\le 1-v,\qquad 0<v<1.
\end{equation}
Then the corresponding classical solution $(p,N)$ of~\eqref{eq:model} is global. If, in addition, $p_0$ satisfies \eqref{as:first-moment}, then the solution converges to the unique stationary pair
$(p_*,n_*)$. More precisely, for some $C<\infty$,
\[
 |N(t)-n_*|+\|p(t,\cdot)-p_*\|_1\le C e^{-\lambda t}
 ,\qquad t\ge0.
\]
One may take $\lambda=1$ for $h\le0$ and
$\lambda=1-h/(1-b)$ for $0<h<1-b$.
{At $h=1-b$ one may take $\lambda>0$ depending only on $a$ and $b$.}
\end{theorem}

To interpret \eqref{eq:tail}, suppose all the neurons above $v$
fired once. Their combined effect on the voltage of a neuron at $v$
would be $b\int_v^1p_0(w)\,dw$. We ask that this be at most $1-v$,
the distance from $v$ to the threshold. This condition is closely
related to the criteria used to determine whether a blow-up leads
to a nontrivial cascade (see, for instance,~\cite{dirt2015spa,dpsz2024,dtxz2026}).
What is a bit surprising is that this condition alone suffices to
control the firing rate on every finite time interval, even with reset.
We also note that \eqref{eq:tail} does not require the initial density
to be close to the stationary state.

To our knowledge, Theorem~\ref{thm:exc} is the first result to establish
global existence of classical solutions to the excitatory NNLIF model throughout the range $0<b<1$, without requiring the initial data to be close to the stationary state. The previous global existence
results in~\cite{rs,dirt2015} require $b$ to be sufficiently small
depending on the initial data. The difficulties include  to control the firing not only from the initial density, but also from the contributions of the reset mass. For results on related models (especially the supercooled Stefan problem),
see, e.g., the recent work~\cite{bgtz} (where a similar condition appears
in equation~(1.11)), the classical works~\cite{jensen1978,fp1983}
and the references therein. In those models, there is no reset.

The condition \eqref{eq:tail} is sharp in the following sense: the $1-v$ term on the right hand side cannot be replaced by $C(1-v)$ with some $C>1$. Otherwise there will be counter-examples that lead to blow-ups (Proposition~\ref{prop:exc-sharp}).

\Needspace{16\baselineskip}
\subsection{Proof strategy for \texorpdfstring{$b<0$ and $h\le0$}{b < 0 and h <= 0}}
\label{sec:flux-strategy}

Our key tools are auxiliary quantities $Z$ which we call \emph{relaxed flux
integrals}. They satisfy equations to which we can apply a comparison
principle. By constructing suitable supersolutions and subsolutions,
we obtain bounds on the firing rate $N(t)$.
\par\medskip

Let $(p,N)$ be as in Theorem~\ref{thm:inhib}. Our argument is based on building a help function $Z$ obtained incorporating the
reset into the flux. We first write \eqref{eq:model} as a continuity
equation (see, e.g.,~\cite[(1.10)]{hlxz2021}),
\[
 \partial_t p+\partial_v\widetilde J_N=0,\qquad
 \widetilde J_N=J-N\mathbf1_{(0,1)},\qquad \widetilde J_N(t,1^-)=0.
\]
The difficulty is that $N$ is not smooth enough for our purpose and thus we use 
a rate $Y$ that solves
\[
\frac{d}{dt} Y=N-Y,
\]
with an arbitrary initial value $Y(0)$. Replacing $N$ by $Y$ in both the drift and the reset gives the relaxed flux
\[
 \widetilde J_Y(t,v)=(h-v+bY(t))p(t,v)-a\partial_v p(t,v)
                   -Y(t)\mathbf1_{(0,1)}(v).
\]
At threshold, $\widetilde J_Y(t,1^-)=N(t)-Y(t)$ is precisely what
we wish to estimate. Integration turns this unknown boundary value
into the inward derivative of 
\begin{equation}\label{def:Zinh}
Z(t,v)=\int_v^1\widetilde J_Y(t,w)\,dw, \qquad Z(t,1^-)=0, \quad -\partial_v Z(t,1^-)=N-Y, 
\end{equation}
whose boundary value is zero, and is given by
\begin{equation}\label{eq:strategy-Z}
 Z(t,v)=ap(t,v)+\int_v^1(h+bY(t)-w)p(t,w)\,dw-Y(t)\eta(v),
 \qquad \eta(v)=\min\{1,1-v\}.
\end{equation}
In other words,  $Z$ is a relaxed flux integral.

Write
\begin{equation}\label{def:DR}
\mathcal D_t=a\partial_{vv}+(v-h-bN(t))\partial_v\quad \text{and} \quad \mathcal R f=-\partial_v f(t,1^-).
\end{equation}
The choice $\frac{d}{dt} Y=N-Y$ gives a closed equation for $Z$ once the drift is fixed.

\begin{lemma}\label{lem:strategy-evolution}
The function $Z$ in \eqref{def:Zinh} satisfies $\mathcal R Z=N-Y$ for $t\ge0$. For $t>0$, it satisfies
\begin{equation}\label{eq:strategy-evolution}
 (\partial_t-\mathcal D_t)Z=-Z+(\mathcal R Z)M_h,\qquad
 M_h=a\delta_0+(v-h)\mathbf1_{(0,1)} .
\end{equation}
\end{lemma}

This is a special case of Lemma~\ref{lem:ordinary-equation}. The term $-Z$ induces an exponential time decay.
Since $h\le0$, the measure $M_h$ is nonnegative,  we can therefore
apply the comparison principle of Lemma~\ref{lem:comparison}.
The function $\eta$ in \eqref{eq:strategy-Z} is the integral of the
normalized stationary current in~\eqref{eq:stationary-flux-intro}.

\begin{lemma}\label{lem:strategy-barriers}
The functions
\[
 \pm e^{-t}\eta(v)=\pm\frac{e^{-t}}{n_*}\int_v^1 J_*(w)\,dw
\]
are respectively a supersolution and a subsolution of \eqref{eq:strategy-evolution}.
\end{lemma}

Indeed, $\mathcal R\eta=1$ and
\begin{equation}\label{eq:1.3-tmp}
     -\mathcal D_t\eta=a\delta_0+(v-h-bN)\mathbf1_{(0,1)}
         =M_h-bN\mathbf1_{(0,1)}\ge M_h .
\end{equation}
The exponential factor accounts for the term $-Z$ in
\eqref{eq:strategy-evolution}. To start the comparison at $t=0$, we observe that
\[
 K_0:=\sup_{v<1}\frac{|Z(0,v)|}{\eta(v)}<\infty .
\]
Indeed, $Z(0,\cdot)$ is bounded by~\eqref{eq:strategy-Z} since $p_0$ is bounded and has finite first absolute moment. For $v\le0$ we have $\eta(v)=1$, while at threshold $Z(0,v)/(1-v)\to N(0)-Y(0)$. Comparing $Z$ with $\pm K_0e^{-t}\eta$ and taking the inward derivative at threshold, we obtain
\[
|Z(t,v)|\le K_0 e^{-t}\eta(v),\qquad
 |\partial_t Y(t)|=|N(t)-Y(t)|\le K_0 e^{-t},\qquad t\ge0 .
\]
Integrating $\partial_t Y$ shows that $Y$ and $N$ converge to a common limit
$n$ with $|N(t)-n|\le2K_0 e^{-t}$. Proposition~\ref{prop:limit}
identifies $n$ with $n_*$ and gives convergence of $p$ with the same
exponent.

\begin{remark}[Relaxation of the firing rate]
For a general reference rate $Y$, the right-hand side of
\eqref{eq:strategy-evolution} contains an additional term,
\begin{equation}\label{additional}
     (N-Y-\partial_t Y)\left(\eta(v)-b\int_v^1p(t,w)\,dw\right).
\end{equation}
Taking $Y=N$ would require control of $\partial_t N$. Choosing $\partial_t Y=N-Y$
eliminates this term. The mean voltage
$m(t)=\int_{-\infty}^1 vp(t,v)\,dv$ gives one such $Y$.
Indeed, each firing adds $b$ through the drift and removes one unit
of voltage through reset. Hence
\[
 \partial_t m+m=h+(b-1)N,\qquad
 Y=\frac{m-h}{b-1}\quad\Longrightarrow\quad \partial_t Y=N-Y .
\]
More generally, we have 
\[
 Y(t)=e^{-t}Y(0)+\int_0^t e^{-(t-u)}N(u)\,du.
\]
Thus $Y$ averages the firing rate on the time scale of the leak.
Even if $N$ oscillates, the single estimate on $\mathcal R Z$ controls
both the deviation $N-Y$ from this average and the derivative $\partial_t Y$ of
the average. In the moving frame $x=v-bY(t)$, the same choice of $Y$
removes the feedback from the drift between firings,
\[
 h-v+bN-b\partial_t Y=h-x .
\]
\end{remark}

\begin{remark}[Comparison with the density equation]
It is instructive to write the equations for $p$ and $Z$ side by side,
 \begin{align}\label{eq:p}
 (\partial_t-\mathcal D_t)p&=\phantom{-}p+(\mathcal R p)\,a\delta_0,\\
 (\partial_t-\mathcal D_t)Z&=-Z+(\mathcal R Z)\bigl[a\delta_0+(v-h)\mathbf1_{(0,1)}\bigr].
 \end{align}

The zeroth-order coefficient drops from $+1$ to $-1$. At the same
time, the boundary derivative contributes an additional source on
$(0,1)$. The more negative $h$ is, the larger its density $v-h$.
In Lemma~\ref{lem:strategy-barriers} the drift acting on $\eta$ supplies
exactly this density and leaves the nonnegative term $-bN$ on $(0,1)$.
\end{remark}

\subsection{Extensions to other regimes}

\paragraph{Inhibition with \texorpdfstring{$h>0$}{h > 0}.}
In this regime the leaky potential $h$ is greater than the reset potential zero.
The previous proof does not work since the density $v-h$ of $M_h$
in~\eqref{eq:strategy-evolution} is now negative just above reset.
In Section~\ref{sec:inh} we introduce an exponential weight in~\eqref{def:Zinh}
and change the relaxation rate,
\[
 Z(t,v)=\int_v^1 e^{-k(w-v)}\widetilde J_Y(t,w)\,dw,\qquad
 \partial_t Y=\lambda(N-Y),\qquad k=\frac ha,\quad \lambda=\frac{k}{e^k-1}.
\]
Integrating the diffusion term by parts gives a contribution $-akp$ in
the integrand, which cancels $hp$. The weighted integral still satisfies
$\mathcal R Z=N-Y$, and our choice of $\lambda$ makes the source measure
in the new evolution equation for $Z$ nonnegative.

A natural candidate for comparison with $e^{\lambda(t-s)}Z$ is the
function $A_k$ in~\eqref{eq:weighted-def}. It is a weighted version of
the function $A$ which already appears in~\eqref{additional},
\begin{equation}\label{intro-A}
 A(t,v)=\eta(v)-b\int_v^1p(t,w)\,dw .
\end{equation}
However, to start the comparison with multiples of $A_k$, we need more
control of the tail as $v\to-\infty$ than the first moment assumption
\eqref{as:first-moment} provides. We thus first give a simple proof under
an additional exponential moment assumption. To remove this assumption,
we add to a multiple of $A_k$ a function which controls the left tail
and vanishes near threshold.

\paragraph{Excitation with \texorpdfstring{$0<b<1$ and $h\le1-b$}{0 < b < 1 and h <= 1 - b}.}
The term $-bN$ in~\eqref{eq:1.3-tmp} now has the wrong sign. Our first idea is to replace $\eta$ by the function
$A$ defined in~\eqref{intro-A}. The integral term in $A$ cancels precisely
this contribution, and we obtain
\begin{equation}\label{eq:intro-A-evolution}
 (\partial_t-\mathcal D_t)A=M_h,\qquad A(t,1)=0,\qquad \mathcal R A=1 .
\end{equation}
Since $h\le1-b$ and $p$ has unit mass, we have
\[
\begin{aligned}
 (\partial_t-\mathcal D_t+1)A
 &=M_h+A\\
 &=a\delta_0+1-h\mathbf1_{(0,1)}-b\int_v^1p(t,w)\,dw
 \\&\ge a\delta_0=(\mathcal R A)\,a\delta_0 .
\end{aligned}
\]
We now make two observations.

\emph{(i)} The condition~\eqref{eq:tail} says  that
$A(0,v)\ge0$. The strong minimum
principle then allows us to deduce that
$A(s,v)>0$ whenever $s>0$ and $v<1$ 
(Lemma~\ref{lem:exc-tail}).

\emph{(ii)} Comparing the above differential inequality with~\eqref{eq:p},
we see that $e^{2(t-s)}A$ is a supersolution of the equation for $p$
itself, with $N(t)$ fixed in the drift. By the positivity (see more precisely Lemma~\ref{lem:exc-tail}) of $A(s,\cdot)$ in (i), we can choose $K_s<\infty$
such that $ap(s,\cdot)\le K_s A(s,\cdot)$. Applying the comparison principle
and taking the inward derivative at threshold, we obtain
\[
 ap(t,v)\le K_s e^{2(t-s)}A(t,v),\qquad
 N(t)\le K_s e^{2(t-s)},\qquad s\le t .
\]
This bound suffices for global existence (Lemma~\ref{lem:exc-global}),
but it grows with time.

To prove convergence, we return to the relaxed flux integral.
Writing $Z_Y$ for~\eqref{eq:strategy-Z} with a general $Y$, we see
from~\eqref{intro-A} that
\[
 Z_Y=Z_0-YA .
\]
Our strategy is to construct two reference rates $y_-$ and $y_+$ for
which the corresponding relaxed flux integrals have opposite signs.
Indeed, since both integrals vanish at threshold and $\mathcal R Z_Y=N-Y$,
the inequalities $Z_{y_+}(t,\cdot)\le0\le Z_{y_-}(t,\cdot)$ imply
\begin{equation}\label{eq:intro-N-bounds}
 y_-(t)\le N(t)\le y_+(t).
\end{equation}

To obtain these signs at time $s>0$, we choose $y_{\pm}(s)=\pm C_s$ with $C_s$ large enough and use again the postivity of $A(s,\cdot)$. 

To preserve the signs, we let both rates solve $\partial_t Y=\lambda(N-Y)$.
Taking into account the additional term~\eqref{additional}
in~\eqref{eq:strategy-evolution}, we obtain (see Lemma~\ref{lem:ordinary-equation})
\[
 (\partial_t-\mathcal D_t+1)Z_Y=(\mathcal R Z_Y)\bigl[M_h+(1-\lambda)A\bigr] .
\]
For $\lambda=0$, the measure in brackets is precisely $M_h+A$, which we
have just seen is nonnegative. To obtain the decay, we need $\lambda>0$ while still keeping
this measure nonnegative. Direct calculations show that if $h<1-b$, we can take
$\lambda=1$ for $h\le0$ and $\lambda=1-h/(1-b)$ for $0<h<1-b$. For $h=1-b$, to get a positive $\lambda$ we need to estimate the mass below reset $\int_{-\infty}^0p(t,w)dw$.

Comparison with zero now preserves both signs, so that
\eqref{eq:intro-N-bounds} holds for all $t\ge s$. Hence
\[
 \partial_t y_-=\lambda(N-y_-)\ge0,\qquad
 \partial_t y_+=\lambda(N-y_+)\le0.
\]
Both rates are thus monotone and bounded between $y_-(s)$ and $y_+(s)$,
so each has a finite limit. Subtracting their equations gives
\[
 y_+(t)-y_-(t)=2C_s e^{-\lambda(t-s)} .
\]
The two limits therefore coincide. Since both the common limit $n$ and
$N(t)$ lie in $[y_-(t),y_+(t)]$, we obtain
$|N(t)-n|\le 2C_s e^{-\lambda(t-s)}$.

\begin{remark}\label{rem:two-effects-of-N}
The quantity $A$ in~\eqref{intro-A} combines the two effects of $N$
in~\eqref{eq:model}. The term $\eta$ comes from the linear reset and
the term $-b\int_v^1p(t,w)\,dw$ from the nonlinear interaction.
Is it surprising that this combination satisfies an evolution equation
as simple as~\eqref{eq:intro-A-evolution}?
\end{remark}

\begin{remark}[A related quantity for pulse-coupled oscillators]
Our use of the positivity of $A$ to prove global existence is reminiscent
of the pointwise positivity condition on $H$ in the pulse-coupled
oscillator model of~\cite[Section~5.1]{cdrz}. Let $Q$ be the quantile
function of the phase density $\rho$ on $[0,\Phi_F]$ and $K$ the phase
response function. For $v=Q(\tau,\xi)$, we have
\begin{equation}\label{eq:pco-H}
 H=\partial_\xi Q-K(Q),\qquad
 \int_\xi^1 H(\tau,\zeta)\,d\zeta
 =\int_v^{\Phi_F}\bigl(1-K(w)\rho(\tau,w)\bigr)\,dw .
\end{equation}
For $K\equiv b$ and $\Phi_F=1$, this integral reduces to $1-v-b(1-\xi)$,
which is precisely the expression for $A$ above reset in~\eqref{intro-A},
with $\rho$ in place of $p$.
\end{remark}

\Needspace{12\baselineskip}
\subsection{Discussion and perspectives}\label{sec:discussion}

In this work, we characterize the long-term behavior of equation~\eqref{eq:model}. For the inhibitory case, we prove convergence to equilibrium for general initial data and any coupling strength. For the excitatory case, we give a sharp condition on the initial data for global existence and convergence to the stationary state in the regime $0<b<1$ and $h\leq 1-b$.

Our work contributes to the understanding of the strongly nonlinear regime, going beyond previous results for the linear case and the weak coupling regime, as well as those obtained by linearization. For the inhibitory case, it addresses a long-standing open problem in the field~\cite{ccr,rs}. For the excitatory case, to our knowledge, this is the first global existence result without any smallness assumptions. We also prove global convergence. As for limitations, the regularity requirement on our initial data might be weakened (see Remark~\ref{rem:rough-data}). Moreover, our results in the excitatory case are restricted to $0<b<1$ and $h\leq 1-b$. The dynamics could be wilder outside this regime. For instance, there can be multiple stationary states~\cite{ccp,ccr}. 

We would like to highlight the tools we used---the \textit{relaxed flux integrals} in~\eqref{eq:strategy-Z}---which allow us to handle even the strongly nonlinear regime. This naturally suggests two directions for further work. One is to gain a deeper understanding of these quantities beyond the interpretations already given in this paper. For instance, why do these quantities satisfy such good evolution equations? The other direction is to try to extend these methods to more complicated scenarios, including a general drift function $f(v)$ instead of the leaky term $-v+h$~\cite{prs}, the case with delays~\cite{crss,irss}, dynamics with blow-ups~\cite{dpsz2024,dou-zhou,ut-austin}, and the excitatory--inhibitory case~\cite{brunel,cs2017,carrillo-roux}. Ultimately, can this method provide new tools for understanding neural dynamics in computational neuroscience? In short, while this work addresses some open questions, we hope that it will raise even more.

\paragraph{Arrangement of the paper.}
Section~\ref{sec:preliminaries} contains the preliminaries: the comparison principle,
the passage from convergence of the firing rate to that of the density,
and some regularity estimates.
In Section~\ref{sec:inh-ordinary} we derive the equation for the relaxed
flux integral and prove Theorem~\ref{thm:inhib} for $h\le0$.
In Section~\ref{sec:inh} we introduce a weighted relaxed flux integral
and complete the proof for $h>0$. In Section~\ref{sec:excproof} we prove
Theorem~\ref{thm:exc} and show that the coefficient in~\eqref{eq:tail}
is sharp. Some technical calculations and estimates are postponed to the Appendices. 

\Needspace{8\baselineskip}
\paragraph{Connection with a recent preprint.}
While preparing this manuscript, we became aware of the recent
preprint~\cite{bhattacharya}, in which the author presents a proof of
a version of our Theorem~\ref{thm:inhib}. This prompted us to
write up our results in their present form and make the manuscript
publicly available sooner than we had planned (see also the statement
on the use of AI at the end of the main text).

\Needspace{16\baselineskip}
\section{Preliminaries}\label{sec:preliminaries}

Three preliminary results are used in the proofs for all regimes.
We first establish a comparison principle for a class of parabolic equations whose source term is a nonnegative measure multiplied by a boundary derivative.
We then show how convergence of the firing rate $N$ implies convergence of the density $p$.
We also collect the regularity estimates needed in the proofs.

\subsection{A comparison principle for equations with reset}
\label{sec:comparison}

The auxiliary functions used in our proofs satisfy equations, set on $(s,T)\times(-\infty,1)$ for some  {$0\le s<T$}, of the form
\begin{equation}\label{eq:common-compare}
\begin{aligned}
 &\partial_t Z = \mathcal L_t Z+(\mathcal R Z)(t)\,\mu(t),\\
 &Z(t,1)=0,\qquad (\mathcal R Z)(t):=-\partial_v Z(t,1^-).
\end{aligned}
\end{equation}
Here $\mathcal L_t$ is a linear integro-differential operator and $\mu(t)$ is a
possibly time-dependent nonnegative measure on $(-\infty,1)$. The most
notable feature of \eqref{eq:common-compare} is that the inward derivative
at $v=1$ determines the strength of the source in the interior. The NNLIF
equation \eqref{eq:model} itself has this feature, since the source at
reset has strength $N(t)=a(\mathcal R p)(t)$. 

We expect the comparison principle to hold for \eqref{eq:common-compare}
because the evolution should preserve positivity. Indeed, if
$Z(t,\cdot)\geq 0$, then $Z(t,1)=0$ implies $(\mathcal R Z)(t)\geq0$.
In general, the term $(\mathcal R Z)(t)\,\mu(t)$ can be interpreted as
a jump from the boundary, with possible growth or decay as the mass
of $\mu(t)$ may not be normalized.

To formulate the comparison principle precisely, we now state our
assumptions on $\mathcal L_t$ and~$\mu(t)$. The operator $\mathcal L_t$ is defined as 
\[
 \mathcal L_t u=\mathcal D_t u-cu+k\mathcal I_k u,\qquad \mathcal D_t u=a \partial_{vv} u+(v-q(t))\partial_v u,
\]
where $a>0$, $q\in C([s,T])$, and $c\in\mathbb R$ and $k\ge0$ are
constant. For $k>0$, the integral operator is defined by
\[
 (\mathcal I_k u)(v)=\int_v^1 e^{-k(w-v)}u(w)\,dw.
\]
For $k=0$ the integral term is absent.
In all subsequent proofs $q(t)=h+bN(t)$. The currents in
Sections~\ref{sec:inh-ordinary} and~\ref{sec:excproof} have $\mathcal L_t=\mathcal D_t-1$.
The weighted current used in Section~\ref{sec:inh} correspond to $\mathcal L_t=\mathcal D_t-1+k\mathcal I_k$ with
$k=h/a$. Multiplying a current by $e^{\lambda(t-s)}$ replaces $\mathcal L_t$ by
$\mathcal L_t+\lambda$.

For the measure $\mu(t)$ we assume that
\[
 \mu(t)=a\delta_0+f(t,\cdot),\qquad 0\leq f(t,v)\leq M,
\]
where $f$ is measurable on $[s,T]\times(-\infty,1)$ and
$M=M_{s,T}<\infty$. Throughout this paper, we identify a locally
integrable function $g$ with the measure having density $g$ with
respect to Lebesgue measure.
In Section~\ref{sec:ordinary-application}, for example,
$f(t,v)=(v-h)\mathbf1_{(0,1)}(v)$.
In Sections~\ref{sec:inh} and~\ref{sec:excproof}, $f$ may also depend on $t$.

We take solutions, subsolutions, and supersolutions to be bounded and
continuous on $[s,T]\times(-\infty,1]$, with zero boundary value
at $v=1$ and a continuous inward derivative on $[s,T]$.
A \emph{solution} satisfies \eqref{eq:common-compare} in distributions
on $(s,T)\times(-\infty,1)$. A \emph{subsolution} ${\underline Z}$ satisfies
\[
 (\partial_t-\mathcal L_t){\underline Z}\le (\mathcal R {\underline Z})(t)\,\mu(t)
\]
in distributions on the same domain, and a \emph{supersolution} ${\overline Z}$
satisfies the reverse inequality. These inequalities include the atom
at reset.

\begin{lemma}[Comparison principle]\label{lem:comparison}
Let ${\underline Z}$ be a subsolution and ${\overline Z}$ a supersolution
of \eqref{eq:common-compare} with the same $\mathcal L_t$ and $\mu(t)$.
If ${\underline Z}(s,\cdot)\le {\overline Z}(s,\cdot)$, then for every $t\in[s,T]$,
\[
 {\underline Z}(t,\cdot)\le {\overline Z}(t,\cdot),\qquad
 (\mathcal R {\underline Z})(t)\le(\mathcal R {\overline Z})(t).
\]
\end{lemma}
The proof is given in Appendix~\ref{app:comparison}. Notice that the comparison principle is  a special case of the Generalized Relative Entropy, \cite{michelGeneralRelativeEntropy2005}.

\subsection{From the firing rate to the stationary density}\label{sec:limit}

Once $N$ is given, \eqref{eq:model} is linear in $p$. In
Sections~\ref{sec:inh-ordinary}, \ref{sec:inh} and~\ref{sec:excproof}
we obtain $|N(t)-Y(t)|\le C_s e^{-\lambda(t-s)}$ {for $t\ge s$ with some $s\ge0$}, where $\partial_t Y=\lambda(N-Y)$
and $\lambda>0$. To deduce convergence of the density, we use the
following proposition.

\begin{proposition}[Density convergence from the firing rate]\label{prop:limit}
Let $(p,N)$ be a global classical solution {with initial density satisfying Assumption~\ref{ass:classical-data}} and with finite first
absolute moment at some {$s_0\ge0$}. If $N(t)\to n$, then $n>0$ is a
stationary firing rate. The density converges in $L^1$ and $L^\infty$
to the stationary density $p_n$ with firing rate $n$. For $t\ge s_0$,
\begin{equation}\label{eq:density-from-rate}
 \|p(t)-p_n\|_1\le C\left(e^{-(t-s_0)}
     +\int_{s_0}^t e^{-(t-u)}|N(u)-n|\,du\right).
\end{equation}
Suppose now that for some $0<\lambda\le1$ a reference rate
$Y$ satisfies
\[
 \partial_t Y=\lambda(N-Y),\qquad |N(t)-Y(t)|\le C e^{-\lambda(t-s_0)}
 {,\qquad t\ge s_0}.
\]
Then $Y$ and $N$ have a common limit $n$, and for $t\ge s_0$,
\[
 |N(t)-n|+\|p(t)-p_n\|_1+\|p(t)-p_n\|_\infty
 \le C' e^{-\lambda(t-s_0)}.
\]
\end{proposition}

To our knowledge, the closest results in the literature are due to
Rieutord and Salort~\cite[Theorems~3 and~4]{rieutord-salort}, who consider
a prescribed time-dependent inhibitory input and use the Doeblin--Harris
method to prove exponential convergence.

Note that the last estimate in Proposition~\ref{prop:limit} gives the same
exponent for $p$ and $N$, also when $\lambda=1$.
The proof is given in Appendix~\ref{app:density}.
Under inhibition, the stationary pair is unique by \cite[Theorem~3.1(i)]{ccp}, after
shifting the voltage by $h$. In the excitatory range of
Theorem~\ref{thm:exc}, uniqueness is recorded in
Lemma~\ref{lem:limit-unique} of the same appendix.

\subsection{\texorpdfstring{Regularity estimates}{Regularity estimates}}\label{sec:positive-reg}

To start the comparisons in Sections~\ref{sec:inh-ordinary},
\ref{sec:inh} and~\ref{sec:excproof}, we shall use the following
local bounds.

\begin{lemma}[Density and moment bounds]\label{lem:reg-local}
Let $(p,N)$ be a classical solution on $[0,T_*)$. For every $0<T<T_*$,
the density is bounded (i.e., in $L^\infty$) on $[0,T]\times(-\infty,1)$, with
\begin{equation}\label{eq:uniform-positive-density}
 \sup_{0\le t\le T}\|p(t,\cdot)\|_\infty
 \le C(a)\left(1+\|p_0\|_\infty+\max_{0\le t\le T}N(t)\right).
\end{equation}
If $p_0$ has finite first absolute moment, then this moment is also bounded
on $[0,T]$.
\end{lemma}

In Section~\ref{sec:inh-moment} we shall also use the following estimate
on the left tail of $p$.

\begin{lemma}[Exponential tails]\label{lem:exp-tail}
Let $(p,N)$ be as in Lemma~\ref{lem:reg-local}. Suppose that $p_0$
has a finite exponential moment, i.e.,
\begin{equation}\label{eq:exp-moment}
 \int_{-\infty}^1 e^{-\theta v}p_0(v)\,dv<\infty
 \qquad\text{for some }\theta>0 .
\end{equation}
Then for each $0<s<T_*$ there is $C_s<\infty$ such that
\[
 p(s,v)\le C_s e^{r_s v},\qquad r_s=\theta e^s,\qquad v<0 .
\]
In particular, if the solution is global, then for any $r>0$ we have
$p(s,v)\le C_s e^{rv}$ for $v<0$ and all sufficiently large $s$.
\end{lemma}

The proofs of Lemmas~\ref{lem:reg-local} and~\ref{lem:exp-tail}
are given in Appendix~\ref{app:density}.

{In Section~\ref{sec:excproof} we use the continuation criterion recalled in Section~\ref{sec:main-results} to deduce global existence from a bound on $N$.}

\section{The relaxed flux integral and the inhibitory case with \texorpdfstring{$h\leq 0$}{h <= 0}}\label{sec:inh-ordinary}

We first derive the evolution equation~\eqref{eq:exc-current} for the relaxed
flux integral $Z(t,v)$ associated with the voltage density $p(t,v)$ and a
general reference firing rate $Y\in C^1$. At the firing threshold $v=1$,
the identity $-\partial_v Z(t,1^-)=N(t)-Y(t)$ relates the boundary
derivative of $Z$ to the difference between the population firing rate
$N(t)$ and the reference rate $Y(t)$.

This will be the key tool in all our proofs. We then show how a simple choice of $Y$ gives the convergence
result in the inhibitory case with $h\leq0$.

\subsection{Construction of \texorpdfstring{$Z$}{Z} and its evolution equation for a general \texorpdfstring{$Y\in C^1$}{a C1 reference rate}}\label{sec:general-flux}

We present a structure that holds for a general $Y\in C^1$, regardless of the signs of $b$ and $h$. Let $(p,N)$ be a classical solution of \eqref{eq:model}
on $[0,T_*)$. We write
\[
 \mathcal D_t=a\partial_{vv}+(v-h-bN(t))\partial_v
\]
and recall that $\mathcal R f=-\partial_v f(1^-)$. 

\begin{lemma}\label{lem:ordinary-equation}
Let $0\le s<T<T_*$ and $Y\in C^1([s,T])$. Recall that
$\eta(v)=\int_v^1\mathbf1_{(0,1)}(w)\,dw=\min\{1,1-v\}$ and set
\begin{equation}\label{eq:ordinary-Z}
 Z(t,v)=ap(t,v)+\int_v^1(h+bY(t)-w)p(t,w)\,dw-Y(t)\eta(v).
\end{equation}
Then, for $s\le t\le T$, we have $Z(t,1)=0$ and $\mathcal R Z=N-Y$. Moreover, we find 
\begin{equation}\label{eq:exc-current}
 (\partial_t-\mathcal D_t+1)Z=(N-Y)M_h+(N-Y-\partial_t Y)A ,
\end{equation}
where
\begin{equation}
     M_h=a\delta_0+(v-h)\mathbf1_{(0,1)}(v),\qquad
 A(t,v)=\eta(v)-b\int_v^1p(t,w)\,dw .\label{eq:A-Mh}
\end{equation}
The equality holds in distributions on $(s,T)\times(-\infty,1)$, including across reset.
\end{lemma}

The proof is based on a direct computation. We give the details
in Appendix~\ref{app:relaxed}.

For a fixed solution $(p,N)$, let $Z_Y$ denote the relaxed flux integral
in~\eqref{eq:ordinary-Z} with reference firing rate $Y$. The constant
choices $Y\equiv0$ and $Y\equiv1$ give, respectively,
\[
\begin{aligned}
 Z_0(t,v)&=ap(t,v)+\int_v^1(h-w)p(t,w)\,dw,\\
 Z_1(t,v)&=ap(t,v)+\int_v^1(h+b-w)p(t,w)\,dw-\eta(v).
\end{aligned}
\]
Collecting the terms containing $Y(t)$ in~\eqref{eq:ordinary-Z} and
using the definition of $A$ in~\eqref{eq:A-Mh}, we obtain
\begin{equation}\label{eq:exc-z}
 Z_Y=Z_0-YA .
\end{equation}
Taking $Y\equiv1$ in~\eqref{eq:exc-z} gives $A=Z_0-Z_1$.
Subtracting the equations for $Z_0$ and $Z_1$ in~\eqref{eq:exc-current}
yields $(\partial_t-\mathcal D_t+1)A=M_h+A$. Both integrals vanish at threshold,
and their boundary derivatives satisfy $\mathcal R Z_0-\mathcal R Z_1=N-(N-1)=1$.
We thus obtain
\begin{equation}\label{eq:exc-tail}
 (\partial_t-\mathcal D_t)A=M_h,\qquad A(t,1)=0,\qquad \mathcal R A=1 .
\end{equation}

\subsection{A first application: the inhibitory case with \texorpdfstring{$h\leq0$}{h <= 0}}\label{sec:ordinary-application}

We now treat the inhibitory case ($b<0$) with $h\leq0$.
The latter condition means the leak potential is less than or equal
to the reset potential. Let $p_0$ satisfy Assumption~\ref{ass:classical-data} and~\eqref{as:first-moment}, and let $(p,N)$ be the corresponding global classical solution.

In the present case, we simply choose $Y$ so that the last term
in \eqref{eq:exc-current} vanishes. That is, we let $Y$ solve
\begin{equation}\label{eq:ordinary-Y}
 \partial_t Y(t)=N(t)-Y(t).
\end{equation}
We may prescribe $Y(0)$ arbitrarily. But this choice does not matter for the convergence result.
Indeed, any two solutions of \eqref{eq:ordinary-Y} differ
by a multiple of $e^{-t}$.

Since $\mathcal R Z=N-Y$, Lemma~\ref{lem:ordinary-equation} gives
\begin{equation}\label{eq:ordinary-evolution}
 (\partial_t-\mathcal D_t+1)Z=(\mathcal R Z)M_h,\qquad
 M_h=a\delta_0+(v-h)\mathbf1_{(0,1)}(v) .
\end{equation}
Together with $Z(t,1)=0$ from Lemma~\ref{lem:ordinary-equation},
equation~\eqref{eq:ordinary-evolution} has the form~\eqref{eq:common-compare}
with $\mathcal L_t=\mathcal D_t-1$ and $\mu(t)=M_h$. Since $h\le0$, the density of the
absolutely continuous part of $M_h$ satisfies
\[
 0\le (v-h)\mathbf1_{(0,1)}(v)\le 1-h,\qquad v<1 .
\]
Thus $M_h$ satisfies the measure hypothesis of the comparison principle
in Lemma~\ref{lem:comparison}.

Our next step is then to control $Z$ by supersolutions and
subsolutions of the same equation, and thus to control
$N-Y=\mathcal R Z$. The exponential decay comes from the damping term $Z$ on the left-hand side of \eqref{eq:ordinary-evolution}, and to construct supersolutions we use the same function $\eta(v)$ as in Lemma~\ref{lem:ordinary-equation}.

\begin{lemma}\label{lemma:inh-ordinary}
Assume $a>0$, $b<0$ and $h\le0$. Let $(p,N)$ be a global classical
solution of~\eqref{eq:model} with $p_0$ satisfying Assumption~\ref{ass:classical-data} and~\eqref{as:first-moment}.
Let $Y$ solve $\partial_t Y=N-Y$ on $[0,\infty)$ with arbitrary $Y(0)\in\mathbb R$.
Let $Z$ be given by~\eqref{eq:ordinary-Z} and
recall that $\eta(v)=\min\{1,1-v\}$.
Then the following assertions hold.

\noindent\textup{(i)} At time $0$, the ratio is bounded,
\begin{equation}\label{eq:ordinary-initial-ratio}
 K_0:=\sup_{v<1}\frac{|Z(0,v)|}{\eta(v)}<\infty .
\end{equation}
\noindent\textup{(ii)} For every $t\ge0$, this same $K_0$ gives
\begin{equation}\label{eq:ordinary-decay}
 |Z(t,v)|\le K_0 e^{-t}\eta(v),\qquad v<1,\qquad
 |N(t)-Y(t)|\le K_0 e^{-t} .
\end{equation}
\end{lemma}

\Needspace{10\baselineskip}
\begin{proof}
\emph{Step 1. The bound at time $0$.}
Fix $T>0$. Solving~\eqref{eq:ordinary-Y}, we obtain
\[
 Y(t)=e^{-t}Y(0)+\int_0^t e^{u-t}N(u)\,du,\qquad 0\le t\le T .
\]
Since $N$ is continuous on $[0,T]$, we have
$|Y(t)|\le\max\{|Y(0)|,\max_{0\le u\le T}N(u)\}$ on this interval.
In~\eqref{eq:ordinary-Z}, the first term satisfies $ap(t,v)\le a\|p(t,\cdot)\|_\infty$,
and $0\le\eta\le1$ gives $|Y(t)\eta(v)|\le |Y(t)|$.
For the integral term, positivity and unit mass of $p$ give
\[
\begin{aligned}
 \left|\int_v^1(h+bY(t)-w)p(t,w)\,dw\right|
 &\le |h+bY(t)|\int_v^1p(t,w)\,dw+\int_v^1|w|p(t,w)\,dw\\
 &\le |h|+|b||Y(t)|+\int_{-\infty}^1|w|p(t,w)\,dw .
\end{aligned}
\]
Adding the three bounds in~\eqref{eq:ordinary-Z} yields
\begin{equation}\label{eq:ordinary-Z-bound}
 \|Z(t,\cdot)\|_\infty
 \le a\|p(t,\cdot)\|_\infty+|h|+(1+|b|)|Y(t)|
      +\int_{-\infty}^1 |w|p(t,w)\,dw .
\end{equation}
By Lemma~\ref{lem:reg-local}, both $\|p(t,\cdot)\|_\infty$ and the first
absolute moment of $p$ are bounded on $[0,T]$.
Thus $Z$ is bounded on $[0,T]\times(-\infty,1]$.

For $v\le0$, $\eta(v)=1$, so~\eqref{eq:ordinary-Z-bound} gives
$\sup_{v\le0}|Z(0,v)|/\eta(v)\le\|Z(0,\cdot)\|_\infty$.
For $0\le v<1$, $\eta(v)=1-v$. Using $Z(0,1)=0$ and
$\mathcal R Z=N-Y$ from Lemma~\ref{lem:ordinary-equation}, we obtain
\[
\lim_{v\uparrow1}\frac{Z(0,v)}{\eta(v)}=\lim_{v\uparrow1}\frac{Z(0,v)-Z(0,1)}{1-v}
=-\partial_v Z(0,1^-)=N(0)-Y(0).
\]
Thus $Z(0,\cdot)/\eta$ extends continuously to $[0,1]$.Together with the bound on $v\le0$, this proves~\eqref{eq:ordinary-initial-ratio}.

\par\medskip
\noindent\emph{Step 2. Comparison on $[0,T]$.}
Set $H(t,v)=e^tZ(t,v)$. By~\eqref{eq:ordinary-evolution} and Lemma~\ref{lem:ordinary-equation}, $H$ satisfies
\begin{equation}\label{eq:ordinary-H}
\begin{aligned}
 (\partial_t-\mathcal D_t)H
 &=e^t(\partial_t-\mathcal D_t+1)Z=(\mathcal R H)M_h,\\
 H(t,1)&=0,\qquad (\mathcal R H)(t)=e^t\bigl(N(t)-Y(t)\bigr).
\end{aligned}
\end{equation}
Continuity of $H$ follows from~\eqref{eq:ordinary-Z}, and
\eqref{eq:ordinary-Z-bound} and~\eqref{eq:ordinary-H} give
\[
 \sup_{0\le t\le T}\|H(t,\cdot)\|_\infty
 \le e^T\sup_{0\le t\le T}\|Z(t,\cdot)\|_\infty<\infty,
 \qquad \mathcal R H\in C([0,T]).
\]
The identities $\partial_v\eta=-\mathbf1_{(0,1)}$, $\partial_{vv}\eta=-\delta_0$ and
$\mathcal R\eta=1$ give, by~\eqref{eq:ordinary-evolution} and $bN\le0$,
\begin{equation}\label{eq:ordinary-barrier}
\begin{aligned}
 (\partial_t-\mathcal D_t)\eta-(\mathcal R\eta)M_h
 &=a\delta_0+(v-h-bN)\mathbf1_{(0,1)}-M_h\\
 &=-bN\mathbf1_{(0,1)}\ge0 .
\end{aligned}
\end{equation}
Thus $-K_0\eta$ and $K_0\eta$ are a subsolution and a supersolution of
\eqref{eq:ordinary-H}, respectively. At $t=0$, \eqref{eq:ordinary-initial-ratio} gives
\[
 -K_0\eta(v)\le H(0,v)=Z(0,v)\le K_0\eta(v).
\]
Applying Lemma~\ref{lem:comparison} with $\mathcal L_t=\mathcal D_t$ and $\mu(t)=M_h$, we obtain
\[
 -K_0\eta(v)\le H(t,v)\le K_0\eta(v),\qquad
 -K_0\le(\mathcal R H)(t)\le K_0,\qquad 0\le t\le T .
\]
Multiplying both bounds by $e^{-t}$ and using~\eqref{eq:ordinary-H}, we obtain
\[
\begin{aligned}
 |Z(t,v)| &= e^{-t}|H(t,v)|
            \le K_0 e^{-t}\eta(v),\qquad v<1,\\
 |N(t)-Y(t)| &= e^{-t}|(\mathcal R H)(t)|
            \le K_0 e^{-t} .
\end{aligned}
\]
Since $T>0$ was arbitrary, these estimates prove~\eqref{eq:ordinary-decay} for all $t\ge0$.
\end{proof}
\begin{proof}[Proof of Theorem~\ref{thm:inhib} for $h\le0$]
Let $Y$ solve \eqref{eq:ordinary-Y} with $Y(0)=N(0)$.
By Lemma~\ref{lemma:inh-ordinary}, $|\partial_t Y(t)|=|N(t)-Y(t)|\le K_0e^{-t}$ for $t\ge0$.
Thus $Y$ has a limit $n$ and $|Y(t)-n|\le K_0e^{-t}$. It follows that $|N(t)-n|\le2K_0e^{-t}$.
Proposition~\ref{prop:limit} with $s_0=0$ and $\lambda=1$ gives the desired convergence to a stationary state, which is unique since $b<0$ (see~\cite[Theorem~3.1(i)]{ccp}).
\end{proof}

\section{Inhibitory case with \texorpdfstring{$h> 0$}{h > 0}}\label{sec:inh}

We now prove Theorem~\ref{thm:inhib} for $h>0$. Biologically this means the leaky potential is larger than the reset potential. Mathematically this means the drift term has a stronger tendency to send things to the right, compared to the case $h\leq0$.
As in Section~\ref{sec:ordinary-application}, let $p_0$ satisfy Assumption~\ref{ass:classical-data} and~\eqref{as:first-moment}, and let $(p,N)$ be the corresponding global solution.

\subsection{The weighted integrals}

The previous proof for $h\leq 0$ in Section~\ref{sec:ordinary-application} does not work here. If we define the same $Z$, then the density $(v-h)\mathbf1_{(0,1)}$ of the absolutely continuous part of $M_h$ in \eqref{eq:ordinary-evolution} is negative just to the right of $v=0$. To this end, we introduce a weight in the definition of $Z$ as well as change the equation for $Y$.

We define
\begin{equation}\label{eq:weighted-def}
\begin{aligned}
 Z(t,v)&=ap(t,v)+\int_v^1 e^{-k(w-v)}
 \bigl[(bY(t)-w)p(t,w)-Y(t)\mathbf1_{(0,1)}(w)\bigr]\,dw,\\
 A_k(t,v)&=\int_v^1 e^{-k(w-v)}
 \bigl[\mathbf1_{(0,1)}(w)-bp(t,w)\bigr]\,dw .
\end{aligned}
\end{equation} Here $k=h/a$ is positive and $Y$ solves
\[
 \partial_t Y(t)=\lambda\bigl(N(t)-Y(t)\bigr),\qquad
 \lambda=k/(e^k-1)\in(0,1].
\] As in Section~\ref{sec:ordinary-application}, we may prescribe $Y(0)$ arbitrarily and the specific value does not matter. Note that if $k=h=0$, then the weight $e^{-k(w-v)}=1$, $Z$ returns to the previous definition~\eqref{eq:ordinary-Z} and $A_k$ becomes the function \eqref{eq:A-Mh}. Moreover, when $k$ approaches zero, $\lambda$ goes to one, and the equation for $Y$ returns to \eqref{eq:ordinary-Y}.

We first compute the equations for $Z$ and $A_k$, which now involves an integral operator. Recall that
\begin{equation}\label{eq:Ik-def}
 (\mathcal I_k f)(v)=\int_v^1 e^{-k(w-v)}f(w)\,dw,\qquad
 \mathcal D_t=a\partial_{vv}+(v-h-bN(t))\partial_v .
\end{equation} 

\begin{lemma}\label{lemma:inh-weighted}
At the firing threshold, the functions $Z$ and $A_k$ defined in~\eqref{eq:weighted-def}
satisfy
\[
 Z(t,1)=A_k(t,1)=0,\qquad \mathcal R Z=N-Y,\qquad \mathcal R A_k=1,\qquad t\ge0 .
\]
With $\mathcal L_t=\mathcal D_t-1+k\mathcal I_k$, their evolution equations for $t>0$ take the form
\begin{equation}\label{eq:inh-weight-system}
 (\partial_t-\mathcal L_t)Z=(N-Y)W_\lambda,\qquad
 (\partial_t-\mathcal L_t-\lambda)A_k=W_\lambda .
\end{equation}
The source measure $W_\lambda$ is given by
\begin{equation}\label{eq:inh-weight-source}
 W_\lambda=a\delta_0+e^{-k(1-v)}-\lambda \mathcal I_k\mathbf1_{(0,1)}
                  +(1-\lambda)|b|\mathcal I_k p .
\end{equation}
\end{lemma}
The proof is a direct computation. We give the details
in Appendix~\ref{app:weighted-equation}.

\begin{remark}[The choice of the weight]
Write $Z_Y$ for the relaxed flux integral in
\eqref{eq:ordinary-Z}. The current we integrated there is
\[
 -\partial_v Z_Y=(h+bY-v)p-a\partial_v p-Y\mathbf1_{(0,1)} .
\]
Can we use the diffusion term to cancel $hp$ after integration?
With a weight $\rho(w-v)$ normalized by $\rho(0)=1$, we have
\[
 \int_v^1 \rho(w-v)(hp-a\partial_w p)(t,w)\,dw
 =ap(t,v)+\int_v^1(h\rho+a\partial_x\rho)(w-v)p(t,w)\,dw .
\]
Thus we want $a\partial_x\rho+h\rho=0$, which gives $\rho(x)=e^{-kx}$
with $k=h/a$. Integrating the current with this weight gives
precisely the function $Z$ in \eqref{eq:weighted-def}.
\end{remark}

\begin{remark}[The choice of $\lambda$]
The comparison principle in Lemma~\ref{lem:comparison} requires the source
measure $W_\lambda$ in~\eqref{eq:inh-weight-source} to be nonnegative.
Since $(1-\lambda)|b|\mathcal I_k p\ge0$ for $0<\lambda\le1$, it suffices to require
\[
 e^{-k(1-v)}-\lambda(\mathcal I_k\mathbf1_{(0,1)})(v)\ge0
 \qquad\text{for all }v<1 .
\]
As the proof of Lemma~\ref{lem:weighted-positive} shows, the largest
value of $\lambda$ satisfying this inequality is $k/(e^k-1)$.
\end{remark}

\begin{lemma}[Positivity of $W_\lambda$ and $A_k$]\label{lem:weighted-positive}
For $\lambda=k/(e^k-1)$ we have
\[
 0\le W_\lambda-a\delta_0\le 1+(1-\lambda)|b| .
\]
Moreover, $A_k(t,v)\ge (\mathcal I_k\mathbf1_{(0,1)})(v)>0$ for every $t\ge0$
and $v<1$. In particular,
\begin{equation}\label{eq:Ak-tail}
 A_k(t,v)\ge \frac{1-e^{-k}}{k}\,e^{kv},\qquad v\le0.
\end{equation}
\end{lemma}

\begin{proof}
\emph{Step 1. The choice of $\lambda$.}
To compare $\lambda \mathcal I_k\mathbf1_{(0,1)}$ with $e^{-k(1-v)}$
in~\eqref{eq:inh-weight-source}, we divide both terms by $e^{kv}$.
By~\eqref{eq:Ik-def}, we have
\begin{subequations}
\begin{equation}\label{eq:Ik-indicator}
 0<e^{-kv}(\mathcal I_k\mathbf1_{(0,1)})(v)
 =\int_{\max\{v,0\}}^1 e^{-kw}\,dw
 \le\int_0^1 e^{-kw}\,dw
 =\frac{1-e^{-k}}{k},\qquad v<1 .
\end{equation}
The upper bound in~\eqref{eq:Ik-indicator} is attained for every $v\le0$.
Since $e^{-kv}e^{-k(1-v)}=e^{-k}$, it follows that
\[
\begin{aligned}
 \lambda(\mathcal I_k\mathbf1_{(0,1)})(v)\le e^{-k(1-v)}
 \quad\text{for all }v<1
 &\quad\Longleftrightarrow\quad
 \lambda\,\frac{1-e^{-k}}{k}\le e^{-k}\\
 &\quad\Longleftrightarrow\quad
 \lambda\le\frac{k}{e^k-1}.
\end{aligned}
\]
For $\lambda=k/(e^k-1)$, we have $e^{-k}=\lambda\int_0^1 e^{-kw}\,dw$.
Using this identity and~\eqref{eq:Ik-indicator}, we compute the difference
in~\eqref{eq:inh-weight-source} as
\begin{equation}\label{eq:Ik-difference}
\begin{aligned}
 e^{-k(1-v)}-\lambda(\mathcal I_k\mathbf1_{(0,1)})(v)
 &=\lambda e^{kv}\left(\int_0^1 e^{-kw}\,dw
             -\int_{\max\{v,0\}}^1 e^{-kw}\,dw\right)\\
 &=\lambda e^{kv}\int_0^{\max\{v,0\}}e^{-kw}\,dw\\
 &=\begin{cases}
 0,&v\le0,\\[1mm]
 \dfrac{e^{kv}-1}{e^k-1},&0<v<1 .
 \end{cases}
\end{aligned}
\end{equation}

\par\medskip
\noindent\emph{Step 2. Bounds on $W_\lambda$ and $A_k$.}
The kernel in~\eqref{eq:Ik-def} satisfies $0<e^{-k(w-v)}\le1$ for $w\ge v$.
Since $p(t,\cdot)$ is a probability density, we have
\begin{equation}\label{eq:Ik-mass}
 0\le (\mathcal I_k p)(t,v)
 =\int_v^1 e^{-k(w-v)}p(t,w)\,dw
 \le\int_v^1p(t,w)\,dw
 \le\int_{-\infty}^1p(t,w)\,dw=1 .
\end{equation}
\end{subequations}
The inequality $e^k>1+k$ implies $0<\lambda<1$.
Applying~\eqref{eq:Ik-difference} and~\eqref{eq:Ik-mass}
to~\eqref{eq:inh-weight-source}, we obtain the first assertion,
\[
\begin{aligned}
 0\le W_\lambda-a\delta_0
 &=\underbrace{e^{-k(1-v)}-\lambda \mathcal I_k\mathbf1_{(0,1)}}_{\in[0,1)}
   +(1-\lambda)|b|\underbrace{\mathcal I_k p}_{\in[0,1]}\\
 &\le 1+(1-\lambda)|b| .
\end{aligned}
\]
Since $b<0$, \eqref{eq:Ik-mass} implies $-b\mathcal I_k p\ge0$.
Together with~\eqref{eq:weighted-def} and~\eqref{eq:Ik-indicator}, this gives
\[
 A_k(t,v)=(\mathcal I_k\mathbf1_{(0,1)})(v)+|b|(\mathcal I_k p)(t,v)
 \ge (\mathcal I_k\mathbf1_{(0,1)})(v)>0,\qquad v<1 .
\]
For $v\le0$, equality in~\eqref{eq:Ik-indicator} now gives~\eqref{eq:Ak-tail}, i.e., 
\[
 A_k(t,v)\ge (\mathcal I_k\mathbf1_{(0,1)})(v)
 =e^{kv}\int_0^1e^{-kw}\,dw
 =\frac{1-e^{-k}}{k}\,e^{kv} . \qedhere
\]
\end{proof}

\subsection{Comparison under an exponential moment condition}\label{sec:inh-moment}
To estimate $N-Y$, we fix {$s\ge0$} and set
\[
 H(t,v)=e^{\lambda(t-s)}Z(t,v),\qquad t\ge s .
\]
The boundary conditions in Lemma~\ref{lemma:inh-weighted} imply
\[
 H(t,1)=A_k(t,1)=0,\qquad
 \mathcal R H=e^{\lambda(t-s)}\mathcal R Z=e^{\lambda(t-s)}(N-Y),
 \qquad \mathcal R A_k=1 .
\]
Since $\mathcal L_t$ acts only on $v$, the product rule and the first equation
in~\eqref{eq:inh-weight-system} yield
\[
\begin{aligned}
 (\partial_t-\mathcal L_t-\lambda)H
 &=\lambda H+e^{\lambda(t-s)}(\partial_t-\mathcal L_t)Z-\lambda H\\
 &=e^{\lambda(t-s)}(N-Y)W_\lambda\\
 &=(\mathcal R H)W_\lambda .
\end{aligned}
\]
For $A_k$, the second equation in~\eqref{eq:inh-weight-system} and
$\mathcal R A_k=1$ give
\[
 (\partial_t-\mathcal L_t-\lambda)A_k=W_\lambda=(\mathcal R A_k)W_\lambda .
\]
Thus $H$ and $A_k$ satisfy the same equation
\begin{equation}\label{eq:inh-common}
 (\partial_t-\mathcal L_t-\lambda)u=(\mathcal R u)W_\lambda,\qquad u(t,1)=0 .
\end{equation}
By linearity, $\pm C_s A_k$ also solve~\eqref{eq:inh-common} for any $C_s>0$.
To bound $|\mathcal R H|$ by $C_s\mathcal R A_k=C_s$ using
Lemma~\ref{lem:comparison}, we first need to bound $|H(s,v)|=|Z(s,v)|$
by $C_s A_k(s,v)$ for all $v<1$. The next lemma uses~\eqref{eq:exp-moment}
to control the ratio $|Z(s,v)|/A_k(s,v)$ as $v\to-\infty$.

\begin{lemma}[Starting the comparison]\label{lem:inh-weight-start}
Suppose that \eqref{eq:exp-moment} holds. Then for all sufficiently
large $s$ there is $C_s<\infty$ such that
\begin{equation}\label{eq:weighted-start}
 |Z(s,v)|\le C_s A_k(s,v),\qquad v<1 .
\end{equation}
\end{lemma}

\begin{proof}
\emph{Step 1. The estimate for $v\le0$.}
Collecting the terms containing $Y$ in~\eqref{eq:weighted-def}
and using~\eqref{eq:Ik-def}, we obtain
\begin{equation}\label{eq:weighted-Lone}
\begin{aligned}
 Z&=ap-\mathcal I_k(vp)+bY \mathcal I_k p-Y \mathcal I_k\mathbf1_{(0,1)}\\
  &=ap-\mathcal I_k(vp)-Y\underbrace{\bigl(\mathcal I_k\mathbf1_{(0,1)}-b\mathcal I_k p\bigr)}_{=A_k}\\
  &=ap-\mathcal I_k(vp)-Y A_k .
\end{aligned}
\end{equation}
For $v\le0$, we apply the triangle inequality to~\eqref{eq:weighted-Lone}
at time $s$ and use the lower bound~\eqref{eq:Ak-tail} to obtain
\begin{subequations}
\begin{equation}\label{eq:weighted-ratio-reduction}
\begin{aligned}
 \frac{|Z(s,v)|}{A_k(s,v)}
 &\le |Y(s)|+\frac{ap(s,v)+|\mathcal I_k(vp)(s,v)|}{A_k(s,v)}\\
 &\le |Y(s)|+\frac{k}{1-e^{-k}}
      \Bigl(ae^{-kv}p(s,v)+e^{-kv}|\mathcal I_k(vp)(s,v)|\Bigr).
\end{aligned}
\end{equation}
Let $\theta$ be as in~\eqref{eq:exp-moment} and choose $s>0$ so large
that $r_s=\theta e^s>k$. By Lemma~\ref{lem:exp-tail} and continuity
at reset, there is a constant $C<\infty$ depending on $s$ such that
\begin{equation}\label{eq:weighted-density-tail}
 0\le e^{-kv}p(s,v)\le C e^{(r_s-k)v}\le C,\qquad v\le0 .
\end{equation}
We split the integral in~\eqref{eq:weighted-ratio-reduction} at $w=0$.
Using~\eqref{eq:Ik-def}, \eqref{eq:weighted-density-tail} and the unit mass
of $p(s,\cdot)$, we find
\begin{equation}\label{eq:weighted-integral-tail}
\begin{aligned}
 e^{-kv}|\mathcal I_k(vp)(s,v)|
 &=\left|\int_v^1 w e^{-kw}p(s,w)\,dw\right|\\
 &\le\int_v^0(-w)e^{-kw}p(s,w)\,dw
      +\int_0^1 w e^{-kw}p(s,w)\,dw\\
 &\le C\int_{-\infty}^0(-w)e^{(r_s-k)w}\,dw
      +\int_0^1\underbrace{we^{-kw}}_{\le1}p(s,w)\,dw\\
 &\le \frac{C}{(r_s-k)^2}+1 .
\end{aligned}
\end{equation}
Substituting~\eqref{eq:weighted-density-tail} and~\eqref{eq:weighted-integral-tail}
into~\eqref{eq:weighted-ratio-reduction}, we obtain
\begin{equation}\label{eq:weighted-ratio-left}
 \sup_{v\le0}\frac{|Z(s,v)|}{A_k(s,v)}
 \le |Y(s)|+\frac{k}{1-e^{-k}}
       \left(aC+\frac{C}{(r_s-k)^2}+1\right)<\infty .
\end{equation}

\par\medskip
\noindent\emph{Step 2. The estimate for $0\le v<1$.}
By the definition of a classical solution, $p(s,\cdot)$ is continuous
on $[0,1)$, including at reset. For $f\in L^1(0,1)$, the expression
$(\mathcal I_k f)(v)=e^{kv}\int_v^1 e^{-kw}f(w)\,dw$ in~\eqref{eq:Ik-def}
is continuous in $v$. Thus both $Z(s,\cdot)$ and $A_k(s,\cdot)$
in~\eqref{eq:weighted-def} are continuous on $[0,1)$, and so is their
ratio since $A_k>0$ by Lemma~\ref{lem:weighted-positive}.
At $v=1$, the boundary conditions in
Lemma~\ref{lemma:inh-weighted} yield
\[
\begin{aligned}
 \lim_{v\uparrow1}\frac{Z(s,v)}{A_k(s,v)}
 &=\lim_{v\uparrow1}
   \frac{\bigl(Z(s,v)-Z(s,1)\bigr)/(1-v)}
        {\bigl(A_k(s,v)-A_k(s,1)\bigr)/(1-v)}\\
 &=\frac{-\partial_v Z(s,1^-)}{-\partial_v A_k(s,1^-)}
   =\frac{N(s)-Y(s)}{1}=N(s)-Y(s).
\end{aligned}
\]
The ratio therefore extends continuously to $[0,1]$, which implies
\begin{equation}\label{eq:weighted-ratio-right}
 \sup_{0\le v<1}\frac{|Z(s,v)|}{A_k(s,v)}<\infty .
\end{equation}
\end{subequations}
Combining~\eqref{eq:weighted-ratio-left} and~\eqref{eq:weighted-ratio-right},
we obtain~\eqref{eq:weighted-start} with
\[
 C_s=\sup_{v<1}\frac{|Z(s,v)|}{A_k(s,v)}<\infty . \qedhere
\]
\end{proof}

We are now able to prove Theorem~\ref{thm:inhib} for $h>0$ under the additional
assumption \eqref{eq:exp-moment}.
\begin{proof}[Proof of Theorem~\ref{thm:inhib} for $h>0$ under \eqref{eq:exp-moment}]
\emph{Step 1. Bounds on $H$ and $A_k$.}
We take $Y(0)=N(0)$ and let $Y$ solve
\begin{subequations}
\begin{equation}\label{eq:inh-reference}
 \partial_t Y=\lambda(N-Y),\qquad t\ge0,\qquad
 \lambda=\frac{k}{e^k-1}\in(0,1),\qquad k=\frac{h}{a}.
\end{equation}
Choose $s>0$ as in Lemma~\ref{lem:inh-weight-start} and fix $T>s$.
Lemma~\ref{lem:reg-local} and the continuity of $Y$ imply
\begin{equation}\label{eq:inh-local-bounds}
 \sup_{0\le t\le T}\left(\|p(t)\|_\infty+
 \int_{-\infty}^1 |w|p(t,w)\,dw+|Y(t)|\right)<\infty .
\end{equation}
For $f\in L^1(-\infty,1)$, \eqref{eq:Ik-def} gives
\[
 |(\mathcal I_k f)(v)|\le\int_v^1 e^{-k(w-v)}|f(w)|\,dw
 \le\int_v^1|f(w)|\,dw\le\|f\|_1 .
\]
Applying this bound to~\eqref{eq:weighted-def} and~\eqref{eq:weighted-Lone}
and recalling that $H=e^{\lambda(t-s)}Z$, we obtain, for $s\le t\le T$,
\[
\begin{aligned}
 \|A_k(t)\|_\infty
 &\le \|\mathbf1_{(0,1)}\|_1+|b|\|p(t)\|_1=1+|b|,\\
 \|H(t)\|_\infty
 &=e^{\lambda(t-s)}\|Z(t)\|_\infty\\
 &\le e^{\lambda(T-s)}
 \left(a\|p(t)\|_\infty+\int_{-\infty}^1|w|p(t,w)\,dw+(1+|b|)|Y(t)|\right).
\end{aligned}
\]
Thus $H$ and $A_k$ are bounded on $[s,T]\times(-\infty,1]$
by~\eqref{eq:inh-local-bounds} and continuous by~\eqref{eq:weighted-def}.
Lemma~\ref{lemma:inh-weighted} gives
\begin{equation}\label{eq:inh-comparison-traces}
 H(t,1)=A_k(t,1)=0,\qquad
 \mathcal R H=e^{\lambda(t-s)}(N-Y)\in C([s,T]),\qquad
 \mathcal R A_k=1 .
\end{equation}

\par\medskip
\noindent\emph{Step 2. Comparison and decay of $N-Y$.}
Equation~\eqref{eq:inh-common} has the form~\eqref{eq:common-compare}
with operator $\mathcal L_t+\lambda$ and measure $\mu(t)=W_\lambda$.
Indeed, Lemmas~\ref{lemma:inh-weighted} and~\ref{lem:weighted-positive} give
\[
\begin{aligned}
 (\mathcal L_t+\lambda)u&=\mathcal D_t u-(1-\lambda)u+k\mathcal I_k u,\\
 0&\le W_\lambda-a\delta_0\le 1+(1-\lambda)|b| .
\end{aligned}
\]
At $t=s$, \eqref{eq:weighted-start} yields
\[
 -C_s A_k(s,v)\le H(s,v)=Z(s,v)\le C_s A_k(s,v),\qquad v<1 .
\]
Applying Lemma~\ref{lem:comparison} to the three solutions
$-C_s A_k$, $H$ and $C_s A_k$ of~\eqref{eq:inh-common}, we obtain
\begin{equation}\label{eq:inh-comparison-order}
\begin{aligned}
 -C_s A_k(t,v)&\le H(t,v)\le C_s A_k(t,v),\\
 -C_s(\mathcal R A_k)(t)&\le(\mathcal R H)(t)\le C_s(\mathcal R A_k)(t),
\end{aligned}
\qquad s\le t\le T .
\end{equation}
Since $C_s$ in~\eqref{eq:weighted-start} is independent of $T$,
\eqref{eq:inh-comparison-order} holds for all $t\ge s$.
Using~\eqref{eq:inh-comparison-traces} and multiplying by $e^{-\lambda(t-s)}$, we obtain
\begin{equation}\label{eq:inh-comparison-decay}
\begin{aligned}
 |Z(t,v)|&=e^{-\lambda(t-s)}|H(t,v)|
       \le C_s e^{-\lambda(t-s)}A_k(t,v),\\
 |N(t)-Y(t)|&=e^{-\lambda(t-s)}|(\mathcal R H)(t)|
       \le C_s e^{-\lambda(t-s)} .
\end{aligned}
\end{equation}

\par\medskip
\noindent\emph{Step 3. Convergence to equilibrium.}
By~\eqref{eq:inh-comparison-decay} for $t\ge s$ and the continuity
of $N-Y$ on $[0,s]$, we have
\begin{equation}\label{eq:inh-reference-bound}
 \sup_{t\ge0}e^{\lambda t}|N(t)-Y(t)|
 \le e^{\lambda s}
 \max\left\{C_s,\max_{0\le u\le s}|N(u)-Y(u)|\right\}<\infty .
\end{equation}
\end{subequations}
The exponential moment assumption~\eqref{eq:exp-moment} implies that
$p_0$ has finite first absolute moment.
Since $b<0$, the stationary pair $(p_*,n_*)$ is unique
by~\cite[Theorem~3.1(i)]{ccp}. Applying Proposition~\ref{prop:limit}
at $s_0=0$ with~\eqref{eq:inh-reference} and~\eqref{eq:inh-reference-bound}, we conclude that
\[
 |N(t)-n_*|+\|p(t,\cdot)-p_*\|_1
 \le Ce^{-\lambda t},\qquad
 \lambda=\frac{h/a}{e^{h/a}-1},\qquad  t\ge0 . \qedhere
\]
\end{proof}

\subsection{Removing the exponential moment assumption}\label{sec:inh-remove}

Assumption \eqref{eq:exp-moment} holds for many typical choices of
initial data, including compactly supported densities and those with
Gaussian or exponential tails. We used it only to start the comparison
in Lemma~\ref{lem:inh-weight-start}. If $p_0(v)\sim C|v|^{-m}$ as
$v\to-\infty$ with $m>2$, then $p_0$ has a finite first absolute moment,
but \eqref{eq:weighted-start} fails at every positive time, as shown
in Appendix~\ref{app:weighted-polynomial}.

The difficulty in \eqref{eq:weighted-start} arises only as $v\to-\infty$.
To estimate $N-Y$, however, we only need to control the derivative of
$Z$ at $v=1$. Our idea is then to add to a multiple of $A_k$ a function
which controls the left tail and vanishes near threshold.
This correction allows us to start the comparison at $t=0$. We complete the proof of
Theorem~\ref{thm:inhib} in Appendix~\ref{app:weighted}.
\section{The excitatory case}\label{sec:excproof}

Let $0<b<1$ and $h\leq1-b$. {Let $p_0$ satisfy
Assumption~\ref{ass:classical-data} and let $(p,N)$ be the corresponding
classical solution on its maximal interval $[0,T_*)$.
In the proof of Theorem~\ref{thm:exc} we assume the initial bound
on the mass near threshold}
\begin{equation}\label{eq:exc-initial-tail}
 b\int_v^1p_0(w)\,dw\leq 1-v,\qquad 0<v<1.
\end{equation}
We first compare the density $p$ with a multiple of $A$ to rule out
finite-time blow-up. We then use $A$ to choose two reference rates
that bound $N$ from above and below and approach one another
exponentially. We shall need the first moment only for this second step.
Finally, in \hyperref[prop:exc-sharp]{Section~5.4} we show that the
coefficient one in~\eqref{eq:exc-initial-tail} is sharp.

\subsection{The equation for \texorpdfstring{$A$}{A} and global existence}\label{sec:exc-global}

Recall from~\eqref{eq:A-Mh} that
\[
 A(t,v)=\eta(v)-b\int_v^1p(t,w)\,dw,\qquad
 \eta(v)=\min\{1,1-v\}.
\]
For $0<v<1$, condition~\eqref{eq:exc-initial-tail} is equivalent to
$A(0,v)\geq0$. For $v\leq0$, we have $\eta(v)=1$, so conservation of mass yields
\[
 A(t,v)=1-b\int_v^1p(t,w)\,dw
 =1-b+b\int_{-\infty}^v p(t,w)\,dw
 \geq1-b>0,\qquad 0\leq t<T_* .
\]
Recall from~\eqref{eq:exc-tail} that
\[
 (\partial_t-\mathcal D_t)A=M_h,\qquad A(t,1)=0,\qquad \mathcal R A=1 .
\]
Since $p(t,\cdot)$ has unit mass and $h\leq1-b$, the formula for
$M_h$ in~\eqref{eq:A-Mh} yields
\begin{equation}\label{eq:exc-A-super}
\begin{aligned}
 (\partial_t-\mathcal D_t+1)A
 &=M_h+A\\
 &=a\delta_0+1-h\mathbf1_{(0,1)}(v)-b\int_v^1p(t,w)\,dw\\
 &\geq a\delta_0+1-b-h\mathbf1_{(0,1)}(v)
 \geq a\delta_0 .
\end{aligned}
\end{equation}
This inequality has two consequences. It makes $A$ strictly positive
at positive times, even if $A(0,\cdot)$ vanishes on an interval.
It also gives a supersolution with which we can compare the density.

\begin{lemma}[Strict positivity at positive times]\label{lem:exc-tail}
For each $0<s<T_*$ there is $\varepsilon_s>0$ such that
\begin{equation}\label{eq:exc-open}
 A(s,v)\geq\varepsilon_s\eta(v),\qquad v<1.
\end{equation}
\end{lemma}

In particular, \eqref{eq:exc-open} implies that a slightly stronger
version of \eqref{eq:exc-initial-tail} holds at every positive time
$s<T_*$, namely
\[
 b\int_v^1p(s,w)\,dw\leq(1-\varepsilon_s)(1-v){,\qquad 0<v<1}.
\]

\begin{proof}
\emph{Step 1. The initial and boundary values of $A$.}
Fix $0<s<T_*$. By Definition~\ref{def:classical-probability}, we have 
\begin{subequations}
\begin{equation}\label{eq:exc-p-trace}
 p\in C([0,s]\times[0,1]),\qquad p(0,\cdot)=p_0,\qquad N\in C([0,s]).
\end{equation}
By~\eqref{eq:A-Mh} and~\eqref{eq:exc-p-trace}, $A$ is continuous
on $[0,s]\times[0,1]$. The initial bound~\eqref{eq:exc-initial-tail}
and conservation of mass yield
\begin{equation}\label{eq:exc-A-trace}
\begin{aligned}
 A(0,v)&=1-v-b\int_v^1p_0(w)\,dw\ge0, &&0<v<1,\\
 A(t,0)&=1-b\int_0^1p(t,w)\,dw\ge1-b>0, &&0\le t\le s,\\
 A(t,1)&=0, &&0\le t\le s .
\end{aligned}
\end{equation}

\par\medskip
\noindent\emph{Step 2. Strict positivity.}
Multiplying~\eqref{eq:exc-A-super} by $e^t$ on $0<v<1$, we obtain
\begin{equation}\label{eq:exc-A-comparison}
 (\partial_t-\mathcal D_t)(e^t A)=e^t(\partial_t-\mathcal D_t+1)A\ge0,
 \qquad 0<t\le s,\quad 0<v<1 .
\end{equation}
By~\eqref{eq:exc-A-trace}, the minimum of $e^t A$ on the parabolic
boundary is zero, and the lateral boundary values satisfy
\[
 e^t A(t,0)\ge e^t(1-b)>0=e^t A(t,1),\qquad 0\le t\le s .
\]
Since $N$ is bounded on $[0,s]$ by~\eqref{eq:exc-p-trace} and the two
boundary values differ at every time, the strong minimum principle
applied to~\eqref{eq:exc-A-comparison} yields $e^s A(s,v)>0$ for $0<v<1$.
Together with $A(s,0)\ge1-b$ in~\eqref{eq:exc-A-trace}, this proves
\begin{equation}\label{eq:exc-A-positive}
 A(s,v)>0,\qquad 0\le v<1,\quad 0<s<T_* .
\end{equation}

\par\medskip
\noindent\emph{Step 3. The lower bound for $A(s,\cdot)/\eta$.}
Since $p(s,\cdot)$ is continuous at $v=1$ and $p(s,1)=0$
by~\eqref{eq:model}, the formula~\eqref{eq:A-Mh} yields
\begin{equation}\label{eq:exc-A-threshold}
 0\le 1-\frac{A(s,v)}{1-v}
 =\frac{b}{1-v}\int_v^1p(s,w)\,dw
 \le b\sup_{v\le w\le1}p(s,w)\longrightarrow0,\qquad v\uparrow1 .
\end{equation}
\end{subequations}
By~\eqref{eq:exc-A-positive} and~\eqref{eq:exc-A-threshold},
$A(s,v)/(1-v)$ extends to a positive continuous function on $[0,1]$
with value $1$ at $v=1$. We may therefore take
\[
 \varepsilon_s=\min\left\{1-b,\inf_{0\le w<1}\frac{A(s,w)}{1-w}\right\}>0 .
\]
By~\eqref{eq:A-Mh} and the choice of $\varepsilon_s$, we obtain
\[
\begin{aligned}
 A(s,v)&=1-b\int_v^1p(s,w)\,dw\ge1-b\ge\varepsilon_s\eta(v),
 &&v\le0,\\
 A(s,v)&\ge\varepsilon_s(1-v)=\varepsilon_s\eta(v),
 &&0<v<1 .
\end{aligned}
\]
This proves~\eqref{eq:exc-open}.
\end{proof}

\Needspace{8\baselineskip}
For global existence, we compare with the solution $p$ itself. {We start at a positive time $s$ because the initial bound
\eqref{eq:exc-initial-tail} allows $A(0,v)=0$ for some $0<v<1$.}

\begin{lemma}[Global existence]\label{lem:exc-global}
For every $0<s<T_*$ we have
\begin{equation}\label{eq:exc-p-bound}
 K_s:=\sup_{v<1}\frac{ap(s,v)}{A(s,v)}<\infty,\qquad
 N(t)\leq K_s e^{2(t-s)},\qquad s\leq t<T_*.
\end{equation}
In particular, $T_*=\infty$.
\end{lemma}

\begin{proof}
\emph{Step 1. The bound on $K_s$.}
Fix $0<s<T<T_*$. For $v\le0$, we have $\eta(v)=1$.
By~\eqref{eq:exc-open} and Lemma~\ref{lem:reg-local}, we obtain
\begin{subequations}
\begin{equation}\label{eq:exc-ratio-left}
 \sup_{v\le0}\frac{ap(s,v)}{A(s,v)}
 \le \frac{a}{\varepsilon_s}\|p(s,\cdot)\|_\infty<\infty .
\end{equation}
At $v=1$, the boundary conditions in~\eqref{eq:model}
and the limit in~\eqref{eq:exc-A-threshold} yield
\begin{equation}\label{eq:exc-ratio-threshold}
\begin{aligned}
 \lim_{v\uparrow1}\frac{ap(s,v)}{1-v}
 &=a\lim_{v\uparrow1}\frac{p(s,v)-p(s,1)}{1-v}
 =-a\partial_v p(s,1^-)=N(s),\\
 \lim_{v\uparrow1}\frac{ap(s,v)}{A(s,v)}
 &=\lim_{v\uparrow1}\frac{ap(s,v)}{1-v}\,\frac{1-v}{A(s,v)}=N(s).
\end{aligned}
\end{equation}
By~\eqref{eq:exc-A-positive} and~\eqref{eq:exc-ratio-threshold},
the ratio $ap(s,\cdot)/A(s,\cdot)$ extends continuously to $[0,1]$
with value $N(s)$ at $v=1$. Compactness of $[0,1]$ therefore yields
\begin{equation}\label{eq:exc-ratio-bound}
 \sup_{0\le v<1}\frac{ap(s,v)}{A(s,v)}<\infty .
\end{equation}
Combining~\eqref{eq:exc-ratio-left} and~\eqref{eq:exc-ratio-bound},
we obtain $K_s<\infty$ as asserted in~\eqref{eq:exc-p-bound}.

\par\medskip
\noindent\emph{Step 2. Comparison with $K_s A$.}
Expanding the drift in~\eqref{eq:model}, we obtain
\[
 (\partial_t-\mathcal D_t-1)p=N(t)\delta_0,\qquad
 \mathcal D_t=a\partial_{vv}+(v-h-bN(t))\partial_v .
\]
To recover the operator in~\eqref{eq:exc-A-super}, set
$H(t,v)=ae^{-2(t-s)}p(t,v)$. By~\eqref{eq:model} and~\eqref{eq:exc-tail},
the boundary values and derivatives satisfy
\begin{equation}\label{eq:exc-global-traces}
 H(t,1)=A(t,1)=0,\qquad
 (\mathcal R H)(t)=e^{-2(t-s)}N(t),\qquad (\mathcal R A)(t)=1 .
\end{equation}
Using~\eqref{eq:exc-global-traces} and~\eqref{eq:exc-A-super}, we compute
\begin{equation}\label{eq:exc-global-equations}
\begin{aligned}
 (\partial_t-\mathcal D_t+1)H
 &=ae^{-2(t-s)}\bigl((\partial_t-\mathcal D_t+1)p-2p\bigr)\\
 &=ae^{-2(t-s)}N(t)\delta_0=a(\mathcal R H)(t)\delta_0,\\
 (\partial_t-\mathcal D_t+1)(K_s A)
 &\ge aK_s\delta_0=a\bigl(\mathcal R(K_s A)\bigr)(t)\delta_0 .
\end{aligned}
\end{equation}
By~\eqref{eq:A-Mh} and~\eqref{eq:exc-open}, $A$ is continuous on
$[s,T]\times(-\infty,1]$ and $0\le A\le\eta\le1$.
The continuity of $p$ implies that of $H$. By Lemma~\ref{lem:reg-local}
and the definition of $K_s$ in~\eqref{eq:exc-p-bound}, we have
\[
\begin{aligned}
 \sup_{s\le t\le T}\|H(t,\cdot)\|_\infty
 &\le a\sup_{s\le t\le T}\|p(t,\cdot)\|_\infty<\infty,\\
 H(s,v)&=ap(s,v)\le K_s A(s,v),\qquad v<1 .
\end{aligned}
\]
{Since $N\in C([0,T])$, we have $h+bN\in C([s,T])$}, and
\eqref{eq:exc-global-traces} implies $\mathcal R H,\mathcal R(K_s A)\in C([s,T])$.
Applying Lemma~\ref{lem:comparison} to~\eqref{eq:exc-global-equations}
with $\mathcal L_t=\mathcal D_t-1$ and $\mu(t)=a\delta_0$, we obtain
\begin{equation}\label{eq:exc-global-order}
\begin{aligned}
 ae^{-2(t-s)}p(t,v)&=H(t,v)\le K_s A(t,v),\\
 e^{-2(t-s)}N(t)&=(\mathcal R H)(t)\le K_s(\mathcal R A)(t)=K_s ,
\end{aligned}
\qquad s\le t\le T .
\end{equation}
\end{subequations}

\par\medskip
\noindent\emph{Step 3. Global existence.}
Since $K_s$ depends only on the solution at time $s$,
\eqref{eq:exc-global-order} yields the second bound in~\eqref{eq:exc-p-bound},
\[
 N(t)\le K_s e^{2(t-s)},\qquad s\le t<T_* .
\]
If $T_*<\infty$, this bound implies
\[
 \sup_{s\le t<T_*}N(t)\le K_s e^{2(T_*-s)}<\infty .
\]
This contradicts the continuation criterion in
Section~\ref{sec:main-results}. Hence $T_*=\infty$.
\end{proof}

\subsection{The relaxed flux integral and exponential convergence}\label{sec:exc-convergence}

The bound in \eqref{eq:exc-p-bound} grows with time. How can we obtain
two bounds on $N$ whose difference tends to zero? We now assume that
$p_0$ has finite first absolute moment and return to the relaxed flux
integral of Section~\ref{sec:general-flux}. By \eqref{eq:exc-z},
\[
 Z_Y=Z_0-YA,\qquad
 Z_0(t,v)=ap(t,v)+\int_v^1(h-w)p(t,w)\,dw .
\]
Since $Z_Y(t,1)=0$ and $\mathcal R Z_Y=N-Y$, we have
\[
 Z_Y(t,\cdot)\leq0\ \Longrightarrow\ N(t)\leq Y(t),\qquad
 Z_Y(t,\cdot)\geq0\ \Longrightarrow\ N(t)\geq Y(t).
\]
We first choose the initial value of $Y$ so that $Z_Y$ has the desired
sign. We then choose the equation for $Y$ so that this sign is preserved.

\begin{lemma}[The choice of the initial reference rates]\label{lem:exc-start}
Suppose that $p_0$ satisfies~\eqref{as:first-moment}. For any $s>0$,
\begin{equation}\label{eq:exc-ks}
 C_s:=\sup_{v<1}\frac{|Z_0(s,v)|}{A(s,v)}<\infty .
\end{equation}
In particular, taking $y_\pm(s)=\pm C_s$ gives
\[
 Z_{y_+}(s,\cdot)\leq0\leq Z_{y_-}(s,\cdot).
\]
\end{lemma}

\begin{proof}
\emph{Step 1. The bound on $C_s$.}
Fix $s>0$. Since $p_0$ has finite first absolute moment,
Lemma~\ref{lem:reg-local} yields
\[
 \int_{-\infty}^1 |w|p(s,w)\,dw<\infty .
\]
For $v\le0$, conservation of mass and~\eqref{eq:A-Mh} give
\[
 A(s,v)=1-b\int_v^1p(s,w)\,dw\ge1-b>0 .
\]
Taking $Y\equiv0$ in~\eqref{eq:ordinary-Z} and using~\eqref{eq:exc-p-bound},
we obtain, for $v\le0$,
\begin{subequations}
\begin{equation}\label{eq:exc-Z-ratio-left}
\begin{aligned}
 \frac{|Z_0(s,v)|}{A(s,v)}
 &\le \frac{ap(s,v)}{A(s,v)}
     +\frac{1}{A(s,v)}\int_v^1 |h-w|p(s,w)\,dw\\
 &\le K_s+\frac{1}{1-b}
     \left(|h|+\int_{-\infty}^1 |w|p(s,w)\,dw\right)<\infty .
\end{aligned}
\end{equation}
At $v=1$, Lemma~\ref{lem:ordinary-equation} with $Y\equiv0$
and~\eqref{eq:exc-tail} give
\[
 Z_0(s,1)=A(s,1)=0,\qquad
 (\mathcal R Z_0)(s)=N(s),\qquad (\mathcal R A)(s)=1 .
\]
Dividing both $Z_0(s,v)$ and $A(s,v)$ by $1-v$, we obtain
\begin{equation}\label{eq:exc-Z-ratio-limit}
 \lim_{v\uparrow1}\frac{Z_0(s,v)}{A(s,v)}
 =\lim_{v\uparrow1}\frac{Z_0(s,v)-Z_0(s,1)}{1-v}\,
                   \frac{1-v}{A(s,v)-A(s,1)}
 =\frac{(\mathcal R Z_0)(s)}{(\mathcal R A)(s)}=N(s).
\end{equation}
By~\eqref{eq:exc-A-positive} and~\eqref{eq:exc-Z-ratio-limit},
the ratio $Z_0(s,\cdot)/A(s,\cdot)$ extends continuously to $[0,1]$.
It follows that
\begin{equation}\label{eq:exc-Z-ratio-right}
 \sup_{0\le v<1}\frac{|Z_0(s,v)|}{A(s,v)}<\infty .
\end{equation}
\end{subequations}
Combining~\eqref{eq:exc-Z-ratio-left} and~\eqref{eq:exc-Z-ratio-right}
proves~\eqref{eq:exc-ks}.

\par\medskip
\noindent\emph{Step 2. The signs of $Z_{y_+}$ and $Z_{y_-}$ at time $s$.}
Since $A(s,v)>0$ by~\eqref{eq:exc-open}, the definition of $C_s$
in~\eqref{eq:exc-ks} implies
\[
 -C_s A(s,v)\le Z_0(s,v)\le C_s A(s,v),\qquad v<1 .
\]
Substituting $y_\pm(s)=\pm C_s$ into~\eqref{eq:exc-z}, we conclude that
\[
\begin{aligned}
 Z_{y_+}(s,v)&=Z_0(s,v)-C_s A(s,v)\le0,\\
 Z_{y_-}(s,v)&=Z_0(s,v)+C_s A(s,v)\ge0, \qquad v<1. 
\end{aligned}
\qedhere
\]
\end{proof}

How do we preserve these inequalities? By \eqref{eq:exc-current},
\[
 (\partial_t-\mathcal D_t+1)Z_Y=(N-Y)M_h+(N-Y-\partial_t Y)A .
\]
Taking $\partial_t Y=\lambda(N-Y)$ gives $N-Y-\partial_t Y=(1-\lambda)\mathcal R Z_Y$.
Thus
\begin{equation}\label{eq:exc-common}
 (\partial_t-\mathcal D_t+1)Z_Y=(\mathcal R Z_Y)\mu_\lambda,\qquad
 \mu_\lambda=M_h+(1-\lambda)A .
\end{equation}
We can compare $Z_Y$ with zero as long as $\mu_\lambda\geq0$.
How large can we take $\lambda$?

\begin{lemma}[The choice of $\lambda$ and the two bounds on $N$]\label{lem:exc-bracket}
Suppose that $p_0$ satisfies~\eqref{as:first-moment}.
Fix $s>0$ and $\lambda\in[0,1]$, and let $\mu_\lambda$ be the measure
defined in~\eqref{eq:exc-common}. For each $t\geq0$, we have
\begin{equation}\label{eq:exc-source-interior}
 \mu_\lambda(t,\cdot)\geq0
 \quad\Longleftrightarrow\quad (1-\lambda)A(t,0)\geq h .
\end{equation}
Suppose that $(1-\lambda)A(t,0)\geq h$ for every $t\geq s$.
Let $C_s$ be given by~\eqref{eq:exc-ks} and let the two reference
rates $y_-$ and $y_+$ solve
\[
 \partial_t y_\pm(t)=\lambda\bigl(N(t)-y_\pm(t)\bigr),\qquad t\geq s,\qquad
 y_\pm(s)=\pm C_s .
\]
For every $t\geq s$, the firing rate $N$ and the two reference rates satisfy
\begin{equation}\label{eq:exc-rate-estimate}
 y_-(t)\leq N(t)\leq y_+(t)\leq C_s,\qquad
 y_+(t)-y_-(t)=2C_s e^{-\lambda(t-s)} .
\end{equation}
If $\lambda>0$, the firing rate $N$ and the density $p$ satisfy the
convergence estimate in Theorem~\ref{thm:exc} with exponent $\lambda$.
\end{lemma}

\begin{proof}
\emph{Step 1. Nonnegativity of $\mu_\lambda$.}
Fix $t\ge0$. By~\eqref{eq:A-Mh} and~\eqref{eq:exc-common}, we have
\begin{subequations}
\begin{equation}\label{eq:exc-mu-form}
 \mu_\lambda(t,\cdot)=a\delta_0+(v-h)\mathbf1_{(0,1)}(v)
       +(1-\lambda)A(t,v)
 \qquad\text{in }\mathcal D'(-\infty,1).
\end{equation}
For $v<0$, conservation of mass yields
\[
 (1-\lambda)A(t,v)
 =(1-\lambda)\left(1-b\int_v^1p(t,w)\,dw\right)
 \ge (1-\lambda)(1-b)\ge0 .
\]
For $0<v<1$, differentiating~\eqref{eq:A-Mh} gives
\begin{equation}\label{eq:exc-mu-right}
\begin{aligned}
 \partial_v\bigl[v-h+(1-\lambda)A(t,v)\bigr]
 &=1+(1-\lambda)\bigl(-1+bp(t,v)\bigr)\\
 &=\lambda+b(1-\lambda)p(t,v)\ge0 .
\end{aligned}
\end{equation}
By~\eqref{eq:exc-mu-right} and continuity of $A$ at $v=0$, we obtain
\[
\begin{aligned}
 \inf_{0<v<1}\bigl[v-h+(1-\lambda)A(t,v)\bigr]
 &=\lim_{v\downarrow0}\bigl[v-h+(1-\lambda)A(t,v)\bigr]\\
 &=(1-\lambda)A(t,0)-h .
\end{aligned}
\]
Since the atom in~\eqref{eq:exc-mu-form} is positive and the coefficient
on $v<0$ is nonnegative, this proves~\eqref{eq:exc-source-interior}.

\par\medskip
\noindent\emph{Step 2. Comparison with zero.}
Assume that $(1-\lambda)A(t,0)\ge h$ for all $t\ge s$ and fix $T>s$.
By~\eqref{eq:A-Mh} and~\eqref{eq:exc-open}, $0\le A\le\eta\le1$.
Thus~\eqref{eq:exc-source-interior} and~\eqref{eq:exc-mu-form} yield
\begin{equation}\label{eq:exc-mu-bound}
 0\le\mu_\lambda-a\delta_0
 =(v-h)\mathbf1_{(0,1)}+(1-\lambda)A
 \le 1+|h|+(1-\lambda).
\end{equation}
By the definition of a classical solution, $N\in C([s,T])$.
Hence $h+bN\in C([s,T])$ and $y_\pm\in C^1([s,T])$.
Using~\eqref{eq:ordinary-Z}, \eqref{eq:exc-z} and Lemma~\ref{lem:reg-local},
we obtain
\[
\begin{aligned}
 \sup_{s\le t\le T}\|Z_{y_\pm}(t)\|_\infty
 &\le \sup_{s\le t\le T}\bigl(\|Z_0(t)\|_\infty+|y_\pm(t)|\bigr)\\
 &\le \sup_{s\le t\le T}\left(a\|p(t)\|_\infty+|h|
 +\int_{-\infty}^1|w|p(t,w)\,dw+|y_\pm(t)|\right)<\infty .
\end{aligned}
\]
The functions $Z_{y_\pm}$ are continuous by~\eqref{eq:ordinary-Z}.
Since $\partial_t y_\pm=\lambda(N-y_\pm)$, Lemma~\ref{lem:ordinary-equation}
and~\eqref{eq:exc-common} give
\begin{equation}\label{eq:exc-bracket-equations}
\begin{aligned}
 (\partial_t-\mathcal D_t+1)Z_{y_\pm}
 &=(N-y_\pm)\bigl[M_h+(1-\lambda)A\bigr]
   =(\mathcal R Z_{y_\pm})\mu_\lambda,\\
 Z_{y_\pm}(t,1)&=0,\qquad
 \mathcal R Z_{y_\pm}=N-y_\pm\in C([s,T]).
\end{aligned}
\end{equation}
At $t=s$, Lemma~\ref{lem:exc-start} gives
\[
 Z_{y_+}(s,\cdot)\le0\le Z_{y_-}(s,\cdot).
\]
In view of~\eqref{eq:exc-mu-bound}, we apply Lemma~\ref{lem:comparison}
to~\eqref{eq:exc-bracket-equations} with $\mathcal L_t=\mathcal D_t-1$ and
$\mu(t)=\mu_\lambda(t,\cdot)$. Comparing each solution with zero yields
\begin{equation}\label{eq:exc-bracket-order}
\begin{aligned}
 Z_{y_+}(t,v)&\le0\le Z_{y_-}(t,v),\qquad v<1,\\
 N(t)-y_+(t)&=(\mathcal R Z_{y_+})(t)
 \le0\le(\mathcal R Z_{y_-})(t)=N(t)-y_-(t).
\end{aligned}
\end{equation}
Since $T>s$ was arbitrary, \eqref{eq:exc-bracket-order} holds for all $t\ge s$.

\par\medskip
\noindent\emph{Step 3. The two bounds on $N$.}
By~\eqref{eq:exc-bracket-order}, the reference rates satisfy
\[
 \partial_t y_-=\lambda(N-y_-)\ge0,\qquad \partial_t y_+=\lambda(N-y_+)\le0 .
\]
Using $y_\pm(s)=\pm C_s$, we conclude that
\begin{equation}\label{eq:exc-bracket-nested}
 -C_s=y_-(s)\le y_-(t)\le N(t)\le y_+(t)\le y_+(s)=C_s,\qquad t\ge s .
\end{equation}
Subtracting the two equations for $y_\pm$, we find
\[
 \partial_t (y_+-y_-)=\lambda(N-y_+)-\lambda(N-y_-)=-\lambda(y_+-y_-).
\]
Multiplying by $e^{\lambda(t-s)}$ and integrating from $s$ to $t$, we obtain
\begin{equation}\label{eq:exc-bracket-gap}
 y_+(t)-y_-(t)=e^{-\lambda(t-s)}\bigl(y_+(s)-y_-(s)\bigr)
 =2C_s e^{-\lambda(t-s)} .
\end{equation}
Together, \eqref{eq:exc-bracket-nested} and~\eqref{eq:exc-bracket-gap}
prove~\eqref{eq:exc-rate-estimate}.

\par\medskip
\noindent\emph{Step 4. Exponential convergence for $\lambda>0$.}
Set $Y=y_+$. By~\eqref{eq:exc-rate-estimate}, we have
\begin{equation}\label{eq:exc-bracket-decay}
\begin{aligned}
 \partial_t Y&=\lambda(N-Y),\\
 |N(t)-Y(t)|&=y_+(t)-N(t)\le y_+(t)-y_-(t)
 =2C_s e^{-\lambda(t-s)},\qquad t\ge s .
\end{aligned}
\end{equation}
By Lemmas~\ref{lem:exc-global} and~\ref{lem:reg-local}, the solution is
global and $p(s,\cdot)$ has finite first absolute moment.
Thus~\eqref{eq:exc-bracket-decay} allows us to apply
Proposition~\ref{prop:limit} with $s_0=s$ and $Y=y_+$.
By uniqueness of the stationary pair (Lemma~\ref{lem:limit-unique}),
the resulting estimate reads
\begin{equation}\label{eq:exc-bracket-limit}
 |N(t)-n_*|+\|p(t)-p_*\|_1
 \le C e^{-\lambda(t-s)}=C e^{\lambda s}e^{-\lambda t},\qquad t\ge s .
\end{equation}
\end{subequations}
Since $N$ is continuous on $[0,s]$ and $\|p(t)-p_*\|_1\le2$,
we can increase the constant in~\eqref{eq:exc-bracket-limit} to obtain
the estimate in Theorem~\ref{thm:exc} for all $t\ge0$.
\end{proof}

\begin{proof}[Proof of Theorem~\ref{thm:exc} for $h<1-b$]
Lemma~\ref{lem:exc-global} gives global existence.
Assume now that $p_0$ has finite first absolute moment and fix $s>0$.
We choose
\[
 \lambda=1\quad\text{if }h\leq0,\qquad
 \lambda=1-\frac{h}{1-b}\quad\text{if }0<h<1-b .
\]
In both cases $0<\lambda\le1$, and conservation of mass gives
\[
 (1-\lambda)A(t,0)\ge (1-\lambda)(1-b)=\max\{h,0\}\ge h,\qquad t\ge0 .
\]
By~\eqref{eq:exc-source-interior}, $\mu_\lambda(t,\cdot)\ge0$ for all $t\ge0$.
Lemma~\ref{lem:exc-bracket} gives the claimed convergence rate.
\end{proof}

\Needspace{13\baselineskip}

\subsection{The critical case \texorpdfstring{$h=1-b$}{h = 1 - b}}\label{sec:exc-critical}

When $h=1-b$, the bound $A(t,0)\ge1-b$ alone gives only $\lambda=0$
in~\eqref{eq:exc-source-interior}. To see what is needed for a positive
exponent, we use~\eqref{eq:A-Mh} and conservation of mass to write
\[
 A(t,0)=1-b\int_0^1p(t,w)\,dw
       =1-b+b\int_{-\infty}^0p(t,w)\,dw .
\]
For $0<\lambda<1$, the condition in Lemma~\ref{lem:exc-bracket}
therefore becomes
\begin{equation}\label{eq:exc-critical-condition}
 (1-\lambda)A(t,0)\ge h
 \quad\Longleftrightarrow\quad
 \int_{-\infty}^0p(t,w)\,dw\ge\frac{\lambda(1-b)}{b(1-\lambda)} .
\end{equation}
To choose a single $\lambda>0$ for all $t\ge1$, we need a uniform lower
bound on the mass below reset. A bound on the total firing over $[t-1,t]$
controls how far the drift can shift the Gaussian in~\eqref{eq:limit-duhamel}
to the right.

\begin{lemma}[Mass below reset]\label{lem:exc-mass}
If $h=1-b$, there exists $\alpha=\alpha(a,b)>0$ such that
\begin{equation}\label{eq:exc-mass-bound}
 \int_{-\infty}^0p(t,w)\,dw\ge\alpha,\qquad t\ge1 .
\end{equation}
\end{lemma}

\begin{proof}
\emph{Step 1. Total firing on $[t-1,t]$.}
Fix a smooth function $\phi$ on $(-\infty,1]$, independent of the solution,
such that
\[
\begin{aligned}
 \phi(w)=\partial_w\phi(w)&=0,   && w\le-1,\\
 0\le\partial_w\phi(w)&\le1,     && -1<w<0,\\
 \partial_w\phi(w)&=1,           && 0\le w\le1 .
\end{aligned}
\]
Since $\phi(1)-\phi(0)=\int_0^1\partial_w\phi(w)\,dw=1$, the contributions at reset and threshold
in~\eqref{eq:model} satisfy
\[
 N(u)\phi(0)+a\partial_v p(u,1^-)\phi(1)
 =N(u)\bigl(\phi(0)-\phi(1)\bigr)=-N(u).
\]
The bound $0\le\partial_w\phi(w)\le1$ holds for every $w\in(-\infty,1]$.
Together with conservation of mass, it yields
\[
 0\le\int_{-1}^1\phi(w)p(u,w)\,dw\le\phi(1),\qquad
 0\le\int_{-1}^1\partial_w\phi(w)p(u,w)\,dw\le1 .
\]
Testing~\eqref{eq:model} against $\phi$ and using $N(u)\ge0$, we obtain
\begin{subequations}
\begin{equation}\label{eq:exc-test-firing}
\begin{aligned}
 \partial_u\int_{-1}^1\phi(w)p(u,w)\,dw
 &=\int_{-1}^1\bigl[a\partial_{ww}\phi(w)+(h-w)\partial_w\phi(w)\bigr]p(u,w)\,dw\\
 &\quad+N(u)\left(b\int_{-1}^1\partial_w\phi(w)p(u,w)\,dw-1\right)\\
 &\le \|a\partial_{ww}\phi+(h-w)\partial_w\phi\|_\infty-(1-b)N(u).
\end{aligned}
\end{equation}
By continuity of $p$ and $N$ up to $t=0$, we may integrate
\eqref{eq:exc-test-firing} over $[t-1,t]$ for every $t\ge1$. We obtain
\begin{equation}\label{eq:exc-unit-firing}
\begin{aligned}
 (1-b)\int_{t-1}^t N(u)\,du
 &\le\int_{-1}^1\phi(w)\bigl[p(t-1,w)-p(t,w)\bigr]\,dw
     +\|a\partial_{ww}\phi+(h-w)\partial_w\phi\|_\infty\\
 &\le\phi(1)+\|a\partial_{ww}\phi+(1-b-w)\partial_w\phi\|_\infty .
\end{aligned}
\end{equation}
Thus, for every $t\ge1$, it holds that 
\begin{equation}\label{eq:exc-firing-constant}
 \int_{t-1}^t N(u)\,du\le
 \frac{\phi(1)+\|a\partial_{ww}\phi+(1-b-w)\partial_w\phi\|_\infty}{1-b}
 =:B_{a,b} .
\end{equation}

\par\medskip
\noindent\emph{Step 2. The contribution from time $t-1$.}
Fix $t\ge1$ and $w<1$. By the formula preceding~\eqref{eq:limit-duhamel},
we have $P(t,t-1;x,w)=G_1(x-m(t,w))$. Using~\eqref{eq:exc-firing-constant}
and $e^{u-t}\le1$ for $u\le t$, we bound the mean by
\begin{equation}\label{eq:exc-gaussian-mean}
\begin{aligned}
 m(t,w)&=e^{-1}w+\int_{t-1}^t e^{u-t}\bigl(h+bN(u)\bigr)\,du\\
 &\le e^{-1}+(1-b)(1-e^{-1})+bB_{a,b}=:m_{a,b} .
\end{aligned}
\end{equation}
Changing variables by $z=x-m(t,w)$ and using~\eqref{eq:exc-gaussian-mean},
we obtain
\begin{equation}\label{eq:exc-gaussian-left}
\begin{aligned}
 \int_{-\infty}^0 P(t,t-1;x,w)\,dx
 &=\int_{-\infty}^{-m(t,w)}G_1(z)\,dz\\
 &\ge\int_{-\infty}^{-m_{a,b}}G_1(z)\,dz=:\alpha(a,b)>0 .
\end{aligned}
\end{equation}

\par\medskip
\noindent\emph{Step 3. The contributions from reset and threshold.}
For $t-1\le u<t$, the two kernels in~\eqref{eq:limit-duhamel} satisfy
\[
 P(t,u;x,1)=P(t,u;x-e^{u-t},0).
\]
Changing variables in the threshold term, we obtain
\begin{equation}\label{eq:exc-reset-left}
\begin{aligned}
 \int_{-\infty}^0 K(t,u)(x)\,dx
 &=\int_{-\infty}^0\bigl[P(t,u;x,0)-P(t,u;x,1)\bigr]\,dx\\
 &=\int_{-\infty}^0P(t,u;x,0)\,dx
   -\int_{-\infty}^{-e^{u-t}}P(t,u;x,0)\,dx\\
 &=\int_{-e^{u-t}}^0 P(t,u;x,0)\,dx\ge0 .
\end{aligned}
\end{equation}

\par\medskip
\noindent\emph{Step 4. The mass below reset.}
Taking $s=t-1$ in~\eqref{eq:limit-duhamel} and integrating over $x<0$,
we obtain
\begin{equation}\label{eq:exc-mass-split}
\begin{aligned}
 \int_{-\infty}^0 p(t,x)\,dx
 &=\underbrace{\int_{-\infty}^0\int_{-\infty}^1
 P(t,t-1;x,w)p(t-1,w)\,dw\,dx}_{I_1}\\
 &\quad+\underbrace{\int_{-\infty}^0\int_{t-1}^t
 N(u)K(t,u)(x)\,du\,dx}_{I_2}.
\end{aligned}
\end{equation}
\end{subequations}
Since $P$ and $p$ are nonnegative, Tonelli's theorem
and~\eqref{eq:exc-gaussian-left} yield
\[
 I_1=\int_{-\infty}^1 p(t-1,w)
 \underbrace{\left(\int_{-\infty}^0 P(t,t-1;x,w)\,dx\right)}_{\ge\alpha}\,dw
 \ge\alpha\int_{-\infty}^1p(t-1,w)\,dw=\alpha .
\]
For $I_2$, we first check absolute integrability.
Since both Gaussians have unit mass, \eqref{eq:exc-firing-constant} yields
\[
 \int_{t-1}^t N(u)\|K(t,u)\|_1\,du
 \le 2\int_{t-1}^t N(u)\,du\le 2B_{a,b}<\infty .
\]
We may therefore exchange the order of integration by Fubini's theorem.
Using~\eqref{eq:exc-reset-left} and $N\ge0$, we obtain
\[
 I_2=\int_{t-1}^t N(u)
 \underbrace{\left(\int_{-\infty}^0 K(t,u)(x)\,dx\right)}_{\ge0}\,du
 \ge0 .
\]
Substituting both estimates into~\eqref{eq:exc-mass-split}, we conclude that
\[
 \int_{-\infty}^0 p(t,x)\,dx=I_1+I_2\ge\alpha,\qquad t\ge1 ,
\]
which proves~\eqref{eq:exc-mass-bound}.
\end{proof}

\begin{proof}[Proof of Theorem~\ref{thm:exc} for $h=1-b$]
Lemma~\ref{lem:exc-global} gives $T_*=\infty$.
Assume now that $p_0$ has finite first absolute moment.
To apply the last assertion of Lemma~\ref{lem:exc-bracket} with $s=1$,
it suffices to find $\lambda=\lambda(a,b)\in(0,1)$ such that
\begin{subequations}
\begin{equation}\label{eq:exc-critical-reset}
 (1-\lambda)A(t,0)\ge h,\qquad t\ge1 .
\end{equation}
Let $\alpha=\alpha(a,b)>0$ be the constant in Lemma~\ref{lem:exc-mass}.
In view of~\eqref{eq:exc-critical-condition}, we choose $\lambda$ so that
\begin{equation}\label{eq:exc-critical-lambda}
 \frac{\lambda(1-b)}{b(1-\lambda)}=\alpha
 \quad\Longleftrightarrow\quad
 \lambda=\frac{b\alpha}{1-b+b\alpha}\in(0,1) .
\end{equation}
With this choice, \eqref{eq:exc-mass-bound} yields
\begin{equation}\label{eq:exc-critical-sign}
 \int_{-\infty}^0p(t,w)\,dw\ge\alpha
 =\frac{\lambda(1-b)}{b(1-\lambda)},
 \qquad t\ge1 .
\end{equation}
\end{subequations}
Using~\eqref{eq:A-Mh}, conservation of mass and~\eqref{eq:exc-critical-sign},
we obtain, for every $t\ge1$,
\[
\begin{aligned}
 (1-\lambda)A(t,0)
 &=(1-\lambda)\left(1-b\int_0^1p(t,w)\,dw\right)\\
 &=(1-\lambda)(1-b)+b(1-\lambda)\int_{-\infty}^0p(t,w)\,dw\\
 &\ge (1-\lambda)(1-b)+\lambda(1-b)=1-b=h .
\end{aligned}
\]
This proves~\eqref{eq:exc-critical-reset}. Lemma~\ref{lem:exc-bracket}
with $s=1$ therefore gives
\[
 |N(t)-n_*|+\|p(t,\cdot)-p_*\|_1
 \le C e^{-\lambda t},\qquad t\ge0 .\qedhere
\]
\end{proof}

\subsection{Sharpness of the initial bound}

\begin{proposition}[Sharpness of the constant $1$]\label{prop:exc-sharp}
Fix $a>0$, $0<b<1$ and $h\le1-b$.
For every $C>1$, there exists a probability density
$p_0\in C_c^\infty(0,1)$ satisfying Assumption~\ref{ass:classical-data}
such that
\begin{equation}\label{eq:exc-sharp-ratio}
 \sup_{0<v<1}\frac{b}{1-v}\int_v^1p_0(w)\,dw=C
\end{equation}
and the corresponding classical solution blows up in finite time.
\end{proposition}

\begin{proof}
\emph{Step 1. A sufficient condition for blow-up.}
As in the proof of~\cite[Theorem~2.2]{ccp}, we fix $\mu>0$ and consider
\[
 E(t)=\int_{-\infty}^1 e^{\mu(v-1)}p(t,v)\,dv,\qquad
 0<E(t)\le1,\qquad 0\le t<T_* .
\]
Testing~\eqref{eq:model} against $e^{\mu(v-1)}$ and using
$a\partial_v p(t,1^-)=-N(t)$ and $v\le1$, we obtain
\begin{equation}\label{eq:exc-sharp-moment}
\begin{aligned}
 \partial_t E(t)
 &=\mu\int_{-\infty}^1(a\mu+h-v+bN(t))e^{\mu(v-1)}p(t,v)\,dv\\
 &\quad+\underbrace{e^{-\mu}N(t)}_{\text{reset}}
        +\underbrace{a\partial_v p(t,1^-)}_{\text{threshold}}\\
 &\ge\mu(a\mu+h-1)E(t)+N(t)\bigl[b\mu E(t)-1+e^{-\mu}\bigr].
\end{aligned}
\end{equation}
Suppose that
\begin{equation}\label{eq:exc-sharp-criterion}
 a\mu+h>1,\qquad b\mu E(0)>1 .
\end{equation}
Since $N\ge0$, \eqref{eq:exc-sharp-moment} implies
\[
 b\mu E(t)\ge1
 \quad\Longrightarrow\quad \partial_t E(t)\ge\mu(a\mu+h-1)E(t)>0 .
\]
Thus $b\mu E(t)>1$ throughout $[0,T_*)$. Integrating the differential
inequality for $E$ yields
\[
 E(0)e^{\mu(a\mu+h-1)t}\le E(t)\le1,\quad 0\le t<T_*
 \quad\Longrightarrow\quad
 T_*\le\frac{\log(1/E(0))}{\mu(a\mu+h-1)}<\infty .
\]
The continuation criterion in~\cite[Theorem~4.2]{cg} then gives
$\limsup_{t\uparrow T_*}N(t)=\infty$.

\par\medskip
\noindent\emph{Step 2. Construction of the initial density.}
What does the second inequality in~\eqref{eq:exc-sharp-criterion} have to do with the coefficient in
\eqref{eq:exc-initial-tail}? Write $x=1-v$ and set
\[
 F(x)=\int_{1-x}^1 p_0(w)\,dw,\qquad x\ge0.
\]
Condition~\eqref{eq:exc-sharp-ratio} reads $\sup_{0<x<1}bF(x)/x=C$.
Since $\partial_x F(x)=p_0(1-x)$, we have
\[
 b\mu E(0)=b\mu\int_{-\infty}^1 e^{\mu(v-1)}p_0(v)\,dv
          =b\mu\int_0^\infty e^{-\mu x}\partial_x F(x)\,dx .
\]
Integrating by parts and using $F(0)=0$ and $0\le F\le1$, we obtain
\begin{equation}\label{eq:exc-sharp-average}
\begin{aligned}
 b\mu E(0)
 &=b\mu\bigl[e^{-\mu x}F(x)\bigr]_0^\infty
   +b\mu^2\int_0^\infty e^{-\mu x}F(x)\,dx\\
 &=b\mu^2\int_0^\infty e^{-\mu x}F(x)\,dx\\
 &=\int_0^\infty \frac{bF(x)}{x}\,\mu^2x e^{-\mu x}\,dx .
\end{aligned}
\end{equation}
Since $\int_0^\infty\mu^2 x e^{-\mu x}\,dx=1$, this is a weighted
average of $bF(x)/x$. For $x\ge1$ this ratio is at most $b<1$.
Thus $b\mu E(0)>1$ if $bF(x)/x=C$ on an interval carrying more than
$1/C$ of the weight in~\eqref{eq:exc-sharp-average}.
Fix $0<L<b/C$. Direct integration gives
\[
 \int_0^L\mu^2x e^{-\mu x}\,dx=1-(1+\mu L)e^{-\mu L}
 \longrightarrow 1>\frac1C,\qquad \mu\to\infty .
\]
We can therefore choose $\mu$ large enough and then $0<\varepsilon<L$
small enough that
\begin{equation}\label{eq:exc-sharp-weight}
 a\mu+h>1,\qquad C\int_\varepsilon^L\mu^2x e^{-\mu x}\,dx>1 .
\end{equation}

To obtain $F(x)=Cx/b$ on $[\varepsilon,L]$ and $F(1)=1$, choose a
smooth nonincreasing cutoff $\chi\colon[0,\infty)\to[0,1]$ with
\[
 \chi=1\ \text{on }[0,L],\qquad \operatorname{supp}\chi\subset[0,1),
 \qquad \int_0^1\chi(y)\,dy=\frac bC .
\]
Since $L<b/C<1$, cutoffs satisfying the first two conditions can have
integrals both below and above $b/C$. A convex combination gives the
required integral. To make $p_0$ vanish near threshold, we set
\[
 F(x)=\frac Cb\bigl(1-\chi(x/\varepsilon)\bigr)\int_0^x\chi(y)\,dy,
 \qquad p_0(v)=(\partial_x F)(1-v).
\]
Both factors in $F$ are nonnegative and nondecreasing. Since $F=0$
on $[0,\varepsilon L]$ and $F=1$ near and beyond $1$, we have
\[
 0\le p_0\in C_c^\infty(0,1),\qquad
 \int_{1-x}^1p_0(w)\,dw=F(x),\qquad \int_{-\infty}^1p_0(w)\,dw=1 .
\]
The bound $0\le\chi\le1$ implies
\begin{equation}\label{eq:exc-sharp-plateau}
 \frac{bF(x)}x=C\bigl(1-\chi(x/\varepsilon)\bigr)
 \frac1x\int_0^x\chi(y)\,dy\le C,\qquad x>0 .
\end{equation}
On $[\varepsilon,L]$, $\chi(x/\varepsilon)=0$ and $\int_0^x\chi(y)\,dy=x$.
Thus equality holds in~\eqref{eq:exc-sharp-plateau} on this interval,
which proves~\eqref{eq:exc-sharp-ratio}. Restricting~\eqref{eq:exc-sharp-average}
to the same interval and using~\eqref{eq:exc-sharp-weight}, we find
\[
 b\mu E(0)\ge C\int_\varepsilon^L\mu^2x e^{-\mu x}\,dx>1 .
\]
Both conditions in~\eqref{eq:exc-sharp-criterion} hold, so Step~1 proves blow-up.
\end{proof}

\Needspace{10\baselineskip}
\section*{Acknowledgments.}
Xu'an Dou and Delphine Salort acknowledge support from the Fondation Simone et Cino Del Duca,
Institut de France.

\section*{Statement on the use of AI.}
The problem of convergence in the inhibitory case had been on our minds
for some time. In October 2026, with the assistance of generative AIs, we obtained
a proof of a qualitative version of Theorem~\ref{thm:inhib}. Although we
have since checked its correctness, the proof is rather long and not
particularly easy to understand, and we have not included it in the
present paper.

On 21 November 2026, by prompting generative AIs, we obtained a raw proof
containing the core idea of our present proof of Theorem~\ref{thm:inhib}
in the case $h\leq 0$. Through our own efforts to understand the proof,
together with further interactions with generative AIs, we came to realize that
the underlying structure of the argument is in fact quite simple, as
presented in Section~\ref{sec:flux-strategy}.

We found the idea of relaxed flux integrals particularly interesting.
With some expectation that convergence would also hold in other regimes,
we prompted generative AIs to explore these regimes using this idea. These
interactions yielded raw proofs of Theorem~\ref{thm:inhib} in the case
$h>0$ and of Theorem~\ref{thm:exc} in the excitatory case.

In preparing this manuscript, we aimed to gain a better understanding, explore alternative and possibly more natural approaches (e.g., in Sections~\ref{sec:inh-moment} and~\ref{sec:exc-global}), and improve the exposition at all scales, from the overall organization to the details of individual proofs.

In this process, we used generative AI tools to explore mathematical ideas, develop and refine arguments, check calculations, generate initial drafts, improve the presentation, and assist with literature searches. We take full responsibility for the content of this paper.

During the preparation of this manuscript, we became aware of the recent
preprint~\cite{bhattacharya}. Its appearance prompted us to make the
present version publicly available sooner. We intend to deepen our
understanding and further revise the manuscript before submitting it to a
journal.

\appendix

\section{Proof of the comparison principle}\label{app:comparison}

\begin{proof}[Proof of Lemma~\ref{lem:comparison}]
We use Kato's inequality to show that the negative part of ${\overline Z}-{\underline Z}$
vanishes. Set
\[
W={\overline Z}-{\underline Z},\qquad r(t)=(\mathcal R W)(t)=-\partial_v W(t,1^-).
\]
Subtracting the inequalities for ${\overline Z}$ and ${\underline Z}$ gives
\begin{equation}\label{eq:comparison_difference}
\begin{aligned}
(\partial_t-\mathcal L_t)W&\ge r(t)\mu(t)
\quad\text{in }\mathcal{D}'\bigl((s,T)\times(-\infty,1)\bigr),\\
W(t,1)&=0,\qquad W(s,\cdot)\ge0.
\end{aligned}
\end{equation}
Write
\[
U=W^-=\max\{-W,0\},\qquad r^-=\max\{-r,0\}.
\]
Since $-W\le U$, we have $-k\mathcal I_k W\le k\mathcal I_k U$. Using $\mu(t)\ge0$ in
\eqref{eq:comparison_difference}, we obtain
\[
 (\partial_t-\mathcal D_t+c)(-W)\le -k\mathcal I_k W-r\mu(t)
 \le k\mathcal I_k U+r^-\mu(t) .
\]
The usual convex approximation in the proof of Kato's inequality
(cf.\ \cite[Lemma~2.3]{alsayed2008}), applied to $-W$ with this
nonnegative right-hand side, gives
\begin{equation}\label{eq:comparison_kato}
 (\partial_t-\mathcal D_t+c)U\le k\mathcal I_k U+r^-\mu(t)
 \quad\text{in }\mathcal D'((s,T)\times(-\infty,1)).
\end{equation}
The boundary value and the one-sided derivative of $W$ imply
\begin{equation}\label{eq:comparison_negative_trace}
U(t,1)=0,\qquad
-\partial_v U(t,1^-)=\lim_{v\uparrow1}\frac{U(t,v)}{1-v}=r^-(t).
\end{equation}
Direct integration of~\eqref{eq:comparison_kato} does not close the estimate,
since $U$ need not be integrable and the mass $\mu(t)((-\infty,1))$ may
exceed $a$. Following the General Relative Entropy principle \cite{michelGeneralRelativeEntropy2005}, we therefore introduce a dual weight. 
We therefore choose an integrable weight with $\rho(1)=1$
to make the integral of $U$ finite and the source term small enough to be
absorbed by the boundary term $-ar^-$. A convenient choice is
\[
\rho(v)=\frac{1}{[1+\beta(1-v)]^2},\qquad v\le1.
\]
It is increasing, with $\rho(1)=1$, and satisfies
\[
\int_{-\infty}^1\rho(v)\,dv=\frac1\beta,\qquad
\rho(0)=\frac{1}{(1+\beta)^2}.
\]
Since $\mu(t)=a\delta_0+f(t,\cdot)$ with $0\le f\le M$, we can choose
$\beta>0$ large enough that
\begin{equation}\label{eq:comparison_weighted_source}
 \int_{-\infty}^1\rho(v)\,d\mu(t)(v)
 \le \frac{a}{(1+\beta)^2}+\frac M\beta
 \le\frac a2,\qquad s\le t\le T.
\end{equation}
Set
\[
E(t)=\int_{-\infty}^1\rho(v)U(t,v)\,dv.
\]
Since $U$ is bounded and continuous and $\rho$ is integrable,
$E$ is finite and continuous on $[s,T]$ by dominated convergence.

To estimate the differential terms after integration by parts, note that
\[
\frac{\partial_v\rho}{\rho}=\frac{2\beta}{1+\beta(1-v)},\qquad
\frac{\partial_{vv}\rho}{\rho}=\frac{6\beta^2}{[1+\beta(1-v)]^2}.
\]
Both $(\partial_{vv}\rho)/\rho$ and $(v-q(t))(\partial_v\rho)/\rho$ are bounded, since
$q$ is bounded on $[s,T]$. Hence, for some $C_0\ge0$,
\[
a\partial_{vv}\rho-\partial_v\bigl((v-q(t))\rho\bigr)-c\rho\le C_0\rho.
\]
For the integral term, Fubini's theorem and the monotonicity of $\rho$ give,
when $k>0$,
\[
\begin{aligned}
\int_{-\infty}^1\rho(v)k\mathcal I_k U(t,v)\,dv
&=\int_{-\infty}^1U(t,w)
  \left(k\int_{-\infty}^w e^{-k(w-v)}\rho(v)\,dv\right)\,dw\\
&\le\int_{-\infty}^1\rho(w)U(t,w)\,dw=E(t).
\end{aligned}
\]
For $k=0$, this term is absent.

Testing \eqref{eq:comparison_kato} with interior cutoffs of $\rho$,
then using \eqref{eq:comparison_negative_trace} and
\eqref{eq:comparison_weighted_source}, we obtain
\[
\begin{aligned}
\partial_t E(t)
&\le-ar^-(t)
+\int_{-\infty}^1
\bigl[a\partial_{vv}\rho-\partial_v((v-q(t))\rho)-c\rho\bigr]U(t,v)\,dv\\
&\quad+\int_{-\infty}^1\rho(v)k\mathcal I_k U(t,v)\,dv
+r^-(t)\int_{-\infty}^1\rho(v)\,d\mu(t)(v)\\
&\le(C_0+1)E(t)
+\underbrace{\left(\int_{-\infty}^1\rho(v)\,d\mu(t)(v)-a\right)}_{\le-a/2}
r^-(t)\\
&\le(C_0+1)E(t)-\frac a2r^-(t)
\quad\text{in }\mathcal{D}'(s,T).
\end{aligned}
\]
Multiplying by $e^{-(C_0+1)(t-s)}$ gives
\[
\partial_t
\bigl[e^{-(C_0+1)(t-s)}E(t)\bigr]
+\frac a2e^{-(C_0+1)(t-s)}r^-(t)\le0
\quad\text{in }\mathcal{D}'(s,T).
\]
For $s<t<T$ we integrate from $s+\varepsilon$ to $t$ and let $\varepsilon\downarrow0$. Since $E$ and $r$ are continuous on $[s,T]$, we can also take $t=T$. This gives, even when $s=0$,
\begin{equation}\label{eq:comparison_negative_energy}
e^{-(C_0+1)(t-s)}E(t)
+\frac a2\int_s^t e^{-(C_0+1)(\tau-s)}r^-(\tau)\,d\tau
\le E(s),
\qquad s\le t\le T.
\end{equation}
Finally, we have
\[
W(s,\cdot)\ge0
\quad\Longrightarrow\quad U(s,\cdot)=0
\quad\Longrightarrow\quad E(s)=0.
\]
Since $E\ge0$ and $r^-\ge0$, \eqref{eq:comparison_negative_energy} gives
\[
E(t)=0
\quad\Longrightarrow\quad U(t,\cdot)=0
\quad\Longrightarrow\quad {\underline Z}(t,\cdot)\le {\overline Z}(t,\cdot),
\]
which proves the first assertion. Since $W\ge0$ and $W(t,1)=0$,
\[
(\mathcal R {\overline Z})(t)-(\mathcal R {\underline Z})(t)
=r(t)=\lim_{v\uparrow1}\frac{W(t,v)}{1-v}\ge0,
\]
which proves the second assertion.
\end{proof}

\section{Density estimates and stationary firing rates}\label{app:density}

\paragraph{A representation on the whole line.}
We first give a formula valid on the interval of existence, which
we also use in Lemma~\ref{lem:exc-mass}.
Extend $p$ by zero for $v\ge1$. The derivative jump at reset and the
absorbing boundary at threshold give
\[
 \partial_t p=a\partial_{vv} p+\partial_v\bigl((v-h-bN(t))p\bigr)+N(t)(\delta_0-\delta_1)
 \quad\text{in }\mathcal D'((0,T_*)\times\mathbb R).
\]
For $r>0$, write
\[
 G_r(v)=\frac{e^{-v^2/[2a(1-e^{-2r})]}}{\sqrt{2\pi a(1-e^{-2r})}},
 \qquad G_\infty(v)=\frac{e^{-v^2/(2a)}}{\sqrt{2\pi a}}.
\]
Under the drift $q(t)-v$, with $q(t)=h+bN(t)$, free evolution carries
a unit mass at $w$ at time $s$ into the Gaussian density
\[
 P(t,s;v,w)=G_{t-s}\!\left(v-e^{-(t-s)}w-\int_s^t e^{u-t}q(u)\,du\right).
\]
Per unit of firing, the source at time $s$ therefore contributes the
difference $K(t,s)=P(t,s;\cdot,0)-P(t,s;\cdot,1)$.
Variation of constants gives, for $0\le s<t<T_*$,
\begin{equation}\label{eq:limit-duhamel}
 p(t)=\int_{-\infty}^{1} P(t,s;\cdot,w)p(s,w)\,dw
       +\int_s^t N(u)K(t,u)\,du .
\end{equation}
One can also obtain this formula by testing the whole-line equation
against the backward Gaussian evolution of a smooth compactly supported
final test function. The case $s=0$ follows by letting $s\downarrow0$,
since $N$ is continuous at zero and $p(s,\cdot)\to p_0$ in $L^1$.
The latter convergence follows from Scheff\'e's lemma, as the probability
densities $p(s,\cdot)$ converge pointwise to the probability density $p_0$.
Both terms are well defined since $N$ is locally integrable on $[0,T_*)$ and
\[
 \left|\int_s^t e^{u-t}q(u)\,du\right|
 \le |h|(t-s)+|b|\int_s^t N(u)\,du,\qquad
 \int_s^t N(u)\|K(t,u)\|_1\,du\le 2\int_s^t N(u)\,du .
\]

\Needspace{10\baselineskip}
\begin{proof}[Proof of Proposition~\ref{prop:limit}]
We use the representation \eqref{eq:limit-duhamel}. The two Gaussians
in $K(t,s)$ have the same variance and their centers are $e^{-(t-s)}$
apart. This is where the exponential weight in \eqref{eq:density-from-rate}
comes from. At $\lambda=1$ we shall also use the equation for $Y$ to
retain the same rate of convergence for $p$ as for $N$.

\medskip
\noindent\emph{Step 1. Gaussian kernel estimates.}
All spatial norms in this proof are on $\mathbb R$. Write $r=t-s$.
For $j=0,1,2,3$, the Gaussian scaling estimates are
\[
\|\partial_v^j G_r\|_1\le C_j(1-e^{-2r})^{-j/2},\qquad
\|\partial_v^j G_r\|_\infty\le C_j(1-e^{-2r})^{-(j+1)/2}.
\]
The Gaussian $G_r$ satisfies
\[
\partial_r G_r=ae^{-2r}\partial_{vv} G_r.
\]
For $r\ge1$ and $j=0,1$, integration from $r$ to $\infty$ and
the preceding bounds yield
\begin{equation}\label{eq:gaussian_limit_L1}
\|\partial_v^j(G_r-G_\infty)\|_1
\le a\int_r^\infty e^{-2u}\|\partial_v^{j+2} G_u\|_1\,du
\le Ce^{-2r}.
\end{equation}
To estimate $K(t,s)$, we first write the kernels starting at the reset point
$w=0$ and the threshold $w=1$ in the form
\[
\begin{aligned}
P(t,s;v,0)
&=G_r\!\left(v-\int_s^t e^{u-t}(h+bN(u))\,du\right),\\
P(t,s;v,1)
&=G_r\!\left((v-e^{-r})-\int_s^t e^{u-t}(h+bN(u))\,du\right)
=P(t,s;v-e^{-r},0).
\end{aligned}
\]
For fixed $w$, set $x=v-e^{-r}w-\int_s^t e^{u-t}(h+bN(u))\,du$.
Since $\partial_v x=1$, we have
$\partial_v^j P(t,s;v,w)=(\partial_v^j G_r)(x)$ and $dx=dv$.
For $j=0,1,2$, the $L^1(\mathbb R)$ norm is therefore
\[
\|\partial_v^j P(t,s;\cdot,w)\|_1
=\int_{\mathbb R}\bigl|\partial_v^j P(t,s;v,w)\bigr|\,dv
=\int_{\mathbb R}\bigl|(\partial_v^j G_r)(x)\bigr|\,dx
=\|\partial_v^j G_r\|_1.
\]
For $0<r\le1$, the triangle inequality and the lower bound
$1-e^{-2r}=r\int_0^2 e^{-rz}\,dz\ge(1-e^{-2})r$ imply that
\[
\begin{aligned}
\|K(t,s)\|_1&\le 2\|G_r\|_1=2,\\
\|\partial_v K(t,s)\|_1
&\le 2\|\partial_v G_r\|_1
\le C(1-e^{-2r})^{-1/2}\le Cr^{-1/2}.
\end{aligned}
\]
The threshold kernel is the reset kernel shifted to the right by $e^{-r}$.
For $r>1$ and $j=0,1$, the fundamental theorem of calculus therefore
yields
\[
\begin{aligned}
(\partial_v^j K(t,s))(v)
&=\partial_v^j P(t,s;v,0)-\partial_v^j P(t,s;v-e^{-r},0)\\
&=\int_0^{e^{-r}}\partial_v^{j+1} P(t,s;v-z,0)\,dz.
\end{aligned}
\]
Taking absolute values in this identity and integrating over $v\in\mathbb R$,
we obtain
\[
\begin{aligned}
\|\partial_v^j K(t,s)\|_1
&\le\int_0^{e^{-r}}\!\int_{\mathbb R}
  \bigl|\partial_v^{j+1} P(t,s;v-z,0)\bigr|\,dv\,dz\\
&=\int_0^{e^{-r}}\|\partial_v^{j+1} G_r\|_1\,dz
=e^{-r}\|\partial_v^{j+1} G_r\|_1.
\end{aligned}
\]
Since $1-e^{-2r}\ge1-e^{-2}$ for $r>1$, the Gaussian bounds imply
$\|\partial_v G_r\|_1+\|\partial_{vv} G_r\|_1\le C$. Thus
\[
\|K(t,s)\|_1\le e^{-r}\|\partial_v G_r\|_1\le Ce^{-r},\qquad
\|\partial_v K(t,s)\|_1\le e^{-r}\|\partial_{vv} G_r\|_1\le Ce^{-r}.
\]
Since $2\le 2e\,e^{-r}$ on $0<r\le1$, there is a constant
$C=C(a)$ such that for all $0\le s<t$,
\begin{equation}\label{eq:limit-kernel-bounds}
\|K(t,s)\|_1\le Ce^{-r},\qquad
\|\partial_v K(t,s)\|_1\le C
\begin{cases}
r^{-1/2},&0<r\le1,\\
e^{-r},&r>1.
\end{cases}
\end{equation}

\par\Needspace{8\baselineskip}\medskip
\noindent\emph{Step 2. $L^1$ convergence.}
Suppose $N(t)\to n\in\mathbb R$ and put $q_*=h+bn$.
For the constant rate $n$, the kernel difference in~\eqref{eq:limit-duhamel}
depends on $s$ and $t$ only through $r=t-s$. We denote this
difference by $K_*(r)$ and define the candidate limit $p_n$ by
\begin{equation}\label{eq:limit_density_representation}
\begin{aligned}[b]
K_*(r)(v)
&=G_r\bigl(v-q_*(1-e^{-r})\bigr)
-G_r\bigl(v-q_*(1-e^{-r})-e^{-r}\bigr),\\
p_n&=G_\infty(\cdot-q_*)+n\int_0^\infty K_*(r)\,dr.
\end{aligned}
\end{equation}
The bounds in~\eqref{eq:limit-kernel-bounds} imply
\[
\int_0^\infty
\bigl(\|K_*(r)\|_1+\|\partial_v K_*(r)\|_1\bigr)\,dr<\infty.
\]

Fix $s_0\ge0$ such that $p(s_0,\cdot)$ has finite first absolute moment.
Since $N$ is continuous on $[0,\infty)$ and $N(t)\to n$, we have
$\sup_{t\ge0}|N(t)|<\infty$. Also $n\ge0$, since
$p(t,1)=0\le p(t,v)$ and~\eqref{eq:model} imply $N(t)\ge0$.
For $s_0\le s\le t$, the drift integrals for the rates $N$ and $n$
differ by
\[
\Delta(t,s)
=\int_s^t e^{u-t}(h+bN(u))\,du-q_*(1-e^{s-t})
=b\int_s^t e^{u-t}(N(u)-n)\,du.
\]
This displacement is independent of $w$, so both Gaussian centers shift
by $\Delta(t,s)$. The definition of $K(t,s)$ and the fundamental
theorem of calculus then yield, for $s_0\le s<t$,
\begin{equation}\label{eq:kernel_translation_L1}
\begin{aligned}[b]
K(t,s)&=P(t,s;\cdot,0)-P(t,s;\cdot,1)
=\bigl[K_*(t-s)\bigr]\bigl(\cdot-\Delta(t,s)\bigr),\\
\|K(t,s)-K_*(t-s)\|_1
&\le|\Delta(t,s)|\,\|\partial_v K_*(t-s)\|_1.
\end{aligned}
\end{equation}

For fixed $t>s_0$ and $w<1$, the center of $P(t,s_0;\cdot,w)$ is
$q_*+z$, where $z=e^{s_0-t}(w-q_*)+\Delta(t,s_0)$.
The fundamental theorem of calculus and translation invariance of the
$L^1$ norm yield
\[
\begin{aligned}
P(t,s_0;v,w)-G_{t-s_0}(v-q_*)
&=-z\int_0^1(\partial_v G_{t-s_0})(v-q_*-\theta z)\,d\theta,\\
\|P(t,s_0;\cdot,w)-G_{t-s_0}(\cdot-q_*)\|_1
&\le |z|\int_0^1\|(\partial_v G_{t-s_0})(\cdot-q_*-\theta z)\|_1\,d\theta\\
&=|z|\,\|\partial_v G_{t-s_0}\|_1.
\end{aligned}
\]

Since $p(s_0,\cdot)$ has mass one, we can subtract $G_{t-s_0}(\cdot-q_*)$
inside the $w$-integral and add it back outside. The triangle inequality
and the bound above then give, for $t\ge s_0+1$,
\begin{equation}\label{eq:initial_density_L1}
\begin{aligned}[b]
&\left\|\int_{-\infty}^1P(t,s_0;\cdot,w)p(s_0,w)\,dw
-G_\infty(\cdot-q_*)\right\|_1\\
&\quad=\left\|\int_{-\infty}^1
 \bigl[P(t,s_0;\cdot,w)-G_{t-s_0}(\cdot-q_*)\bigr]p(s_0,w)\,dw
 +(G_{t-s_0}-G_\infty)(\cdot-q_*)\right\|_1\\
&\quad\le\int_{-\infty}^1
 \|P(t,s_0;\cdot,w)-G_{t-s_0}(\cdot-q_*)\|_1p(s_0,w)\,dw
 +\|G_{t-s_0}-G_\infty\|_1\\
&\quad\le\|\partial_v G_{t-s_0}\|_1\int_{-\infty}^1
 \bigl|e^{s_0-t}(w-q_*)+\Delta(t,s_0)\bigr|p(s_0,w)\,dw
 +\|G_{t-s_0}-G_\infty\|_1\\
&\quad\le Ce^{-(t-s_0)}
 \left(\int_{-\infty}^1 |w|p(s_0,w)\,dw+|q_*|\right)
 +C|\Delta(t,s_0)|+Ce^{-2(t-s_0)}\\
&\quad\le C\bigl(e^{-(t-s_0)}+|\Delta(t,s_0)|\bigr).
\end{aligned}
\end{equation}
The term $Ce^{-2(t-s_0)}$ follows from~\eqref{eq:gaussian_limit_L1}
with $j=0$ and $r=t-s_0\ge1$. The derivative bound
$\|\partial_v G_{t-s_0}\|_1\le C$ from Step~1 and the finite first
absolute moment at $s_0$ control the remaining terms.

For $t>s_0$, we split the integral defining $p_n$ at $r=t-s_0$
and set $u=t-r$ in the first part. Adding and subtracting $N(u)K_*(t-u)$
in the time integral of~\eqref{eq:limit-duhamel} with $s=s_0$ then yields
\[
\begin{aligned}
p(t)-p_n
&=\int_{-\infty}^1 P(t,s_0;\cdot,w)p(s_0,w)\,dw-G_\infty(\cdot-q_*)-n\int_{t-s_0}^\infty K_*(r)\,dr\\
&\quad+\int_{s_0}^t N(u)\bigl[K(t,u)-K_*(t-u)\bigr]\,du+\int_{s_0}^t (N(u)-n)K_*(t-u)\,du.
\end{aligned}
\]
After moving the last integral to the left, we apply~\eqref{eq:initial_density_L1}
to the term containing $p(s_0,\cdot)$ and~\eqref{eq:kernel_translation_L1}
to the difference $K(t,u)-K_*(t-u)$. Estimate~\eqref{eq:limit-kernel-bounds} controls
the tail integral and the integral of $\|\partial_v K_*(r)\|_1$.
Since $N$ is bounded on $[s_0,\infty)$, the triangle inequality yields
\begin{equation}
\begin{aligned}[b]
&\left\|p(t)-p_n-\int_{s_0}^t(N(u)-n)K_*(t-u)\,du\right\|_1\\
&\quad\le C\bigl(e^{-(t-s_0)}+|\Delta(t,s_0)|\bigr)
+n\int_{t-s_0}^\infty\|K_*(r)\|_1\,dr\\
&\qquad+\int_{s_0}^t N(u)|\Delta(t,u)|\,\|\partial_v K_*(t-u)\|_1\,du\\
&\quad\le C\left(e^{-(t-s_0)}+\sup_{s_0\le u\le t}|\Delta(t,u)|\right)\quad \text{for }t\ge s_0+1.
\end{aligned}
\label{eq:density_signed_remainder}
\end{equation}
To deduce~\eqref{eq:density-from-rate}, we first bound the displacement
on the right of~\eqref{eq:density_signed_remainder}. For $s_0\le s\le t$,
its definition gives
\[
|\Delta(t,s)|
\le |b|\int_s^t e^{u-t}|N(u)-n|\,du
\le |b|\int_{s_0}^t e^{u-t}|N(u)-n|\,du.
\]
The last expression is independent of $s$, so it also bounds the supremum.
For the integral subtracted on the left of~\eqref{eq:density_signed_remainder},
the triangle inequality and~\eqref{eq:limit-kernel-bounds} give
\[
\begin{aligned}
\left\|\int_{s_0}^t (N(u)-n)K_*(t-u)\,du\right\|_1
&\le\int_{s_0}^t |N(u)-n|\,\|K_*(t-u)\|_1\,du\\
&\le C\int_{s_0}^t e^{u-t}|N(u)-n|\,du.
\end{aligned}
\]
Adding this integral back and applying the two bounds yields
\[
\|p(t)-p_n\|_1
\le C\left(e^{-(t-s_0)}+\int_{s_0}^t e^{u-t}|N(u)-n|\,du\right),
\qquad t\ge s_0+1.
\]
To extend~\eqref{eq:density-from-rate} to $s_0\le t\le s_0+1$,
we use $\|p(t)\|_1=1$ and $e^{-(t-s_0)}\ge e^{-1}$ to obtain
\[
\|p(t)-p_n\|_1\le 1+\|p_n\|_1
\le e\bigl(1+\|p_n\|_1\bigr)e^{-(t-s_0)}.
\]
Since $p_n\in L^1$ and the convolution term is nonnegative,
replacing $C$ by $\max\{C,e(1+\|p_n\|_1)\}$
proves~\eqref{eq:density-from-rate} for all $t\ge s_0$.
Splitting the convolution at $(s_0+t)/2$ yields
\[
\int_{s_0}^t e^{u-t}|N(u)-n|\,du
\le e^{-(t-s_0)/2}\sup_{u\ge s_0}|N(u)-n|
+\sup_{u\ge(s_0+t)/2}|N(u)-n|
\longrightarrow0,
\]
which proves $p(t)\to p_n$ in $L^1$.

\par\Needspace{8\baselineskip}\medskip
\noindent\emph{Step 3. Identification of the stationary limit.}
Using the Gaussian representation from Step 2, we show that the $L^1$
limit $p_n$ satisfies the stationary form of~\eqref{eq:model} with
firing rate $n=-a\partial_v p_n(1^-)>0$.
The kernel bounds imply
\[
\|\partial_v p_n\|_1\le\|\partial_v G_\infty\|_1
+n\int_0^\infty\|\partial_v K_*(r)\|_1\,dr<\infty,
\qquad p_n\in W^{1,1}(\mathbb R).
\]
Step~2 shows that $p_n$ is the $L^1(\mathbb R)$ limit of nonnegative
densities of mass one that vanish on $[1,\infty)$. The continuous
representative of $p_n$ therefore satisfies
\begin{equation}\label{eq:limit_density_support}
p_n\ge0,\qquad \int_{\mathbb R} p_n\,dv=1,\qquad
p_n=0\quad\text{on }[1,\infty).
\end{equation}
The differential operator at firing rate $n$ is
$L_*f=a\partial_{vv} f+\partial_v((v-q_*)f)$. The Gaussian formulas and the
decay estimate~\eqref{eq:limit-kernel-bounds} give
\[
\begin{gathered}
L_*G_\infty(\cdot-q_*)=0,\qquad
L_*K_*(r)=\partial_r K_*(r),\\
\lim_{r\downarrow0}K_*(r)=\delta_0-\delta_1
\quad\text{in }\mathcal{D}'(\mathbb R),\qquad
\lim_{r\to\infty}\|K_*(r)\|_1=0.
\end{gathered}
\]
We apply $L_*$ to the representation of $p_n$ in Step~2 and
integrate $\partial_r K_*(r)$ over $[\varepsilon,R]$ to obtain
\[
L_*p_n
=n\lim_{\substack{\varepsilon\downarrow0\\R\to\infty}}
\bigl[K_*(R)-K_*(\varepsilon)\bigr]
=-n(\delta_0-\delta_1)
\quad\text{in }\mathcal{D}'(\mathbb R).
\]
Integration in $v$ determines the current up to a constant. The
condition $p_n=\partial_v p_n=0$ on $(1,\infty)$ fixes this constant and yields
\begin{equation}\label{eq:limit-current}
(q_*-v)p_n-a\partial_v p_n=n\mathbf1_{(0,1)}.
\end{equation}
Equation~\eqref{eq:limit-current} and the continuity of $p_n$ imply that
$p_n$ is $C^1$ on $(-\infty,0)$ and on $(0,1)$. Its traces at $0$
and $1$ satisfy
\[
\begin{gathered}
p_n(1)=0,\qquad p_n(0^-)=p_n(0^+),\\
-a\partial_v p_n(1^-)=-\lim_{v\uparrow1}\bigl[(q_*-v)p_n(v)-n\bigr]=n,\\
a\bigl[\partial_v p_n(0^+)-\partial_v p_n(0^-)\bigr]
=\bigl(q_*p_n(0)-n\bigr)-q_*p_n(0)=-n.
\end{gathered}
\]
If $n=0$, the representation~\eqref{eq:limit_density_representation}
reduces to $p_n(v)=G_\infty(v-q_*)$. Since $p_n$ vanishes on
$[1,\infty)$ by~\eqref{eq:limit_density_support} and $G_\infty$
is strictly positive, we would obtain
\[
0=\int_1^\infty p_n(v)\,dv
=\int_1^\infty G_\infty(v-q_*)\,dv>0.
\]
Thus $n>0$, and $(p_n,n)$ is a stationary probability solution.

\par\Needspace{8\baselineskip}\medskip
\noindent\emph{Step 4. Exponential $L^1$ convergence.}
We now assume that $\partial_t Y=\lambda(N-Y)$ and
$|N(t)-Y(t)|\le Ce^{-\lambda(t-s_0)}$ for $t\ge s_0$, with $0<\lambda\le1$.
For $s_0\le t\le T$, we integrate $\partial_t Y=\lambda(N-Y)$ over $[t,T]$
and use $|N(u)-Y(u)|\le Ce^{-\lambda(u-s_0)}$ to obtain
\[
\begin{aligned}
|Y(T)-Y(t)|
&=\lambda\left|\int_t^T(N(u)-Y(u))\,du\right|
\le C\lambda\int_t^T e^{-\lambda(u-s_0)}\,du\\
&=C\bigl(e^{-\lambda(t-s_0)}-e^{-\lambda(T-s_0)}\bigr)
\le Ce^{-\lambda(t-s_0)}.
\end{aligned}
\]
Since $\lambda>0$, the bound $Ce^{-\lambda(t-s_0)}$ tends to zero as
$t\to\infty$, uniformly for $T\ge t$.
The Cauchy criterion therefore implies that $Y(t)$ converges to some $n\in\mathbb R$.
Letting $T\to\infty$ and using the bound on $N-Y$
in the triangle inequality, we obtain for $t\ge s_0$
\begin{equation}\label{eq:density_rate_decay}
\begin{aligned}
|Y(t)-n|&\le Ce^{-\lambda(t-s_0)},\\
|N(t)-n|&\le|N(t)-Y(t)|+|Y(t)-n|\le 2Ce^{-\lambda(t-s_0)}.
\end{aligned}
\end{equation}
Steps 2 and 3 therefore apply to this limit $n$.
For $0<\lambda<1$, this bound on $N-n$ and~\eqref{eq:density-from-rate} imply
\[
\begin{aligned}
\int_{s_0}^t e^{u-t}|N(u)-n|\,du
&\le C\frac{e^{-\lambda(t-s_0)}-e^{-(t-s_0)}}{1-\lambda},\\
\|p(t)-p_n\|_1&\le C_\lambda e^{-\lambda(t-s_0)}.
\end{aligned}
\]
For $\lambda=1$, substituting the bound on $|N(u)-n|$
from~\eqref{eq:density_rate_decay} into the convolution in~\eqref{eq:density-from-rate} yields
\[
\begin{aligned}
\int_{s_0}^t e^{u-t}|N(u)-n|\,du
&\le 2C\int_{s_0}^t e^{u-t}e^{-(u-s_0)}\,du\\
&=2Ce^{-(t-s_0)}\int_{s_0}^t 1\,du
=2C(t-s_0)e^{-(t-s_0)}.
\end{aligned}
\]
The resulting $L^1$ bound contains the extra factor $1+t-s_0$.
To obtain a constant times $e^{-(t-s_0)}$, we return to
\eqref{eq:density_signed_remainder}, where $\Delta(t,s)$ contains
the signed difference $N(u)-n$.
For $\lambda=1$ we have
$\partial_t Y=N-Y$. For fixed $t$, the product rule therefore yields
\begin{equation}\label{eq:density_signed_derivative}
\partial_u\bigl[e^{u-t}(Y(u)-n)\bigr]
=e^{u-t}\bigl(\partial_u Y(u)+Y(u)-n\bigr)
=e^{u-t}(N(u)-n).
\end{equation}
For $s_0\le s\le t$, integration from $s$ to $t$ gives
\[
\int_s^t e^{u-t}(N(u)-n)\,du
=\bigl[e^{u-t}(Y(u)-n)\bigr]_{u=s}^{u=t}
=Y(t)-n-e^{s-t}(Y(s)-n).
\]
The definition of $\Delta(t,s)$ in Step~2 and the bound on $Y-n$
in~\eqref{eq:density_rate_decay} now give
\[
\begin{aligned}
|\Delta(t,s)|
&=|b|\left|\int_s^t e^{u-t}(N(u)-n)\,du\right|\\
&\le |b|\bigl(|Y(t)-n|+e^{s-t}|Y(s)-n|\bigr)\\
&\le C|b|\bigl(e^{-(t-s_0)}+e^{s-t}e^{-(s-s_0)}\bigr)\\
&=2C|b|e^{-(t-s_0)}.
\end{aligned}
\]
Taking the supremum yields
\[
\sup_{s_0\le s\le t}|\Delta(t,s)|\le 2C|b|e^{-(t-s_0)}.
\]
Substituting this bound on $\Delta$ into~\eqref{eq:density_signed_remainder}
gives
\[
\left\|p(t)-p_n-\int_{s_0}^t(N(u)-n)K_*(t-u)\,du\right\|_1
\le Ce^{-(t-s_0)},\qquad t\ge s_0+1.
\]
For $r\ge1$, the fundamental theorem of calculus applied to the two
Gaussians in~\eqref{eq:limit_density_representation} gives
\[
K_*(r)(v)=e^{-r}\int_0^1
(\partial_v G_r)\bigl(v-q_*+(q_*-\theta)e^{-r}\bigr)\,d\theta.
\]
Adding and subtracting $e^{-r}(\partial_v G_r)(v-q_*)$ yields
\[
\begin{aligned}
&K_*(r)(v)-e^{-r}(\partial_v G_\infty)(v-q_*)\\
&\quad=e^{-r}\int_0^1\!\Bigl[
(\partial_v G_r)\bigl(v-q_*+(q_*-\theta)e^{-r}\bigr)
-(\partial_v G_r)(v-q_*)\Bigr]\,d\theta\\
&\qquad{}+e^{-r}\bigl[(\partial_v G_r)(v-q_*)-(\partial_v G_\infty)(v-q_*)\bigr].
\end{aligned}
\]
For the shift $z=(q_*-\theta)e^{-r}$ in the first term, integration
along the segment from $v$ to $v+z$ and translation invariance give
\[
\|(\partial_v G_r)(\cdot+z)-\partial_v G_r\|_1
\le |z|\int_0^1\|(\partial_{vv} G_r)(\cdot+\sigma z)\|_1\,d\sigma
=|z|\|\partial_{vv} G_r\|_1.
\]
Here $|z|\le(|q_*|+1)e^{-r}$ and $\|\partial_{vv} G_r\|_1\le C$ for $r\ge1$.
Applying~\eqref{eq:gaussian_limit_L1} with $j=1$ to the second term, we obtain
\[
\begin{aligned}
\|K_*(r)-e^{-r}(\partial_v G_\infty)(\cdot-q_*)\|_1
&\le e^{-r}\left((|q_*|+1)e^{-r}\|\partial_{vv} G_r\|_1
+\|\partial_v(G_r-G_\infty)\|_1\right)\\
&\le C\bigl(e^{-2r}+e^{-3r}\bigr)\le C'e^{-2r}.
\end{aligned}
\]
For $t\ge s_0+1$, integrating~\eqref{eq:density_signed_derivative}
on $[s_0,t-1]$ and applying~\eqref{eq:density_rate_decay} yields
\[
\left|\int_{s_0}^{t-1}e^{u-t}(N(u)-n)\,du\right|
=\left|e^{-1}(Y(t-1)-n)-e^{s_0-t}(Y(s_0)-n)\right|
\le Ce^{-(t-s_0)}.
\]
Splitting the rate integral at $t-1$, we obtain
\[
\begin{aligned}
&\left\|\int_{s_0}^t(N(u)-n)K_*(t-u)\,du\right\|_1
\le\|\partial_v G_\infty\|_1
\left|\int_{s_0}^{t-1}e^{u-t}(N(u)-n)\,du\right|\\
&\qquad{}+C\int_{s_0}^{t-1}e^{s_0-u}e^{-2(t-u)}\,du
+C\int_{t-1}^t e^{s_0-u}e^{u-t}\,du
\le Ce^{-(t-s_0)}.
\end{aligned}
\]
Using $\|p(t)-p_n\|_1\le2$ on $[s_0,s_0+1]$ and combining both cases
with~\eqref{eq:density_rate_decay}, we obtain
\begin{equation}\label{eq:density_rate_L1_decay}
|N(t)-n|+\|p(t)-p_n\|_1
\le C_\lambda e^{-\lambda(t-s_0)},\qquad t\ge s_0,\quad 0<\lambda\le1.
\end{equation}

\par\Needspace{8\baselineskip}\medskip
\noindent\emph{Step 5. $L^\infty$ convergence.}
Fix $t\ge s_0+1$. We compare the Duhamel formulas for $p(t)$ and
$p_n$ on $[t-1,t]$. For each $w$, $P(t,t-1;\cdot,w)$ is a
translate of $G_1$, and~\eqref{eq:limit_density_representation}
expresses $K_*(r)$ as the difference of two translates of $G_r$.
Since $1-e^{-2r}=2\int_0^r e^{-2u}\,du\ge 2e^{-2}r$ for $0<r\le1$,
the Gaussian bounds in Step~1 give
\[
\begin{aligned}
\sup_{v,w}\bigl(P(t,t-1;v,w)+|\partial_v P(t,t-1;v,w)|\bigr)
&\le \|G_1\|_\infty+\|\partial_v G_1\|_\infty\le C,\\
\|K_*(r)\|_\infty&\le 2\|G_r\|_\infty\le Cr^{-1/2},\\
\|\partial_v K_*(r)\|_\infty&\le 2\|\partial_v G_r\|_\infty\le Cr^{-1}.
\end{aligned}
\]
Since $t-r\ge t-1\ge s_0$, the definition of $\Delta$ in Step~2 yields
\[
\begin{aligned}
|\Delta(t,t-r)|
&=|b|\left|\int_{t-r}^t e^{u-t}(N(u)-n)\,du\right|\\
&\le |b|(1-e^{-r})\sup_{t-1\le u\le t}|N(u)-n|.
\end{aligned}
\]
Applying the mean value theorem to the translation identity
in~\eqref{eq:kernel_translation_L1} and using $1-e^{-r}\le r$, we obtain
\[
\begin{aligned}
\|K(t,t-r)-K_*(r)\|_\infty
&\le |\Delta(t,t-r)|\,\|\partial_v K_*(r)\|_\infty\\
&\le C|b|\frac{1-e^{-r}}{r}\sup_{t-1\le u\le t}|N(u)-n|
\le C|b|\sup_{t-1\le u\le t}|N(u)-n|.
\end{aligned}
\]
For the stationary density, \eqref{eq:limit-duhamel} with $N\equiv n$ reads
\[
\begin{aligned}
p_n(v)&=\int_{-\infty}^1G_1\bigl(v-e^{-1}w-q_*(1-e^{-1})\bigr)p_n(w)\,dw+n\int_0^1K_*(r)(v)\,dr.
\end{aligned}
\]
\par\Needspace{10\baselineskip}
We take $s=t-1$ in~\eqref{eq:limit-duhamel} and set $r=t-u$ in the source
integral. To subtract the stationary formula, we add and subtract
$P(t,t-1;v,w)p_n(w)$ in the $w$-integral and $N(t-r)K_*(r)(v)$
in the $r$-integral. This gives
\[
\begin{aligned}
p(t,v)-p_n(v)
&=\underbrace{\int_{-\infty}^1 P(t,t-1;v,w)
\bigl[p(t-1,w)-p_n(w)\bigr]\,dw}_{I_1}\\
&\quad+\underbrace{\int_{-\infty}^1\!\Bigl[P(t,t-1;v,w)
-G_1\bigl(v-e^{-1}w-q_*(1-e^{-1})\bigr)\Bigr]p_n(w)\,dw}_{I_2}\\
&\quad+\underbrace{\int_0^1 N(t-r)
\bigl[K(t,t-r)(v)-K_*(r)(v)\bigr]\,dr}_{I_3}\\
&\quad+\underbrace{\int_0^1 \bigl[N(t-r)-n\bigr]K_*(r)(v)\,dr}_{I_4}.
\end{aligned}
\]
In $I_2$, let $x=v-e^{-1}w-q_*(1-e^{-1})$. The definition of
$\Delta$ and the mean value theorem give
\[
|P(t,t-1;v,w)-G_1(x)|
=|G_1(x-\Delta(t,t-1))-G_1(x)|
\le |\Delta(t,t-1)|\,\|\partial_v G_1\|_\infty.
\]
Put $M_t=\sup_{t-1\le u\le t}|N(u)-n|$. Using $\|p_n\|_1=1$
and the preceding bounds on the kernels and on $\Delta(t,t-r)$,
we obtain
\[
\begin{aligned}
 \|I_1\|_\infty
 &\le \|G_1\|_\infty\,\|p(t-1)-p_n\|_1,\\
 \|I_2\|_\infty
 &\le \|\partial_v G_1\|_\infty\,|\Delta(t,t-1)|\,\|p_n\|_1
 \le C|b|M_t,\\
 \|I_3\|_\infty
 &\le C\int_0^1 N(t-r)\frac{|\Delta(t,t-r)|}{r}\,dr
 \le C|b|\Bigl(\sup_{u\ge s_0}N(u)\Bigr) M_t,\\
 \|I_4\|_\infty
 &\le C\int_0^1 |N(t-r)-n|r^{-1/2}\,dr\le 2CM_t.
\end{aligned}
\]
Thus
\[
 \|p(t)-p_n\|_\infty\le C\bigl(\|p(t-1)-p_n\|_1+M_t\bigr),
 \qquad t\ge s_0+1.
\]
Since $N(t)\to n$, we have $M_t\to0$. Together with the $L^1$
convergence in Step~2, this proves uniform convergence.

Under the additional assumption on $Y$, \eqref{eq:density_rate_L1_decay}
gives
\[
 \|p(t-1)-p_n\|_1+M_t\le C_\lambda e^{-\lambda(t-1-s_0)}
 =C_\lambda e^\lambda e^{-\lambda(t-s_0)} .
\]
This proves the exponential estimate for $t\ge s_0+1$.
By Lemma~\ref{lem:reg-local}, proved below, we have
$\sup_{s_0\le t\le s_0+1}\|p(t)\|_\infty<\infty$ even when $s_0=0$,
and $p_n\in W^{1,1}(\mathbb R)\subset L^\infty(\mathbb R)$ by Step~3. Thus, increasing the constant if necessary,
the estimate holds for all $t\ge s_0$.
\end{proof}

\begin{proof}[Proof of Lemma~\ref{lem:reg-local}]
\emph{Step 1. First absolute moment.}
Fix $0<T<T_*$ and assume that $p_0$ has finite first absolute moment.
Since $N\in L^1(0,T)$, so is $q=h+bN$.
For $0\le u<t\le T$, the Gaussian $G_{t-u}$ defined before~\eqref{eq:limit-duhamel}
is centered with variance $a(1-e^{-2(t-u)})$.
Changing variables in the Gaussian integral gives
\begin{equation}\label{eq:regularity-gaussian-moment}
\begin{aligned}
 \int_{\mathbb R}|v|P(t,u;v,w)\,dv
 &=\int_{\mathbb R}\left|x+e^{u-t}w+\int_u^t e^{r-t}q(r)\,dr\right|
      G_{t-u}(x)\,dx\\
 &\le e^{u-t}|w|+\int_u^t e^{r-t}|q(r)|\,dr
      +\left(\int_{\mathbb R}x^2G_{t-u}(x)\,dx\right)^{1/2}\\
 &\le |w|+\|q\|_{L^1(0,T)}+\sqrt{a(1-e^{-2(t-u)})}\\
 &\le |w|+\|q\|_{L^1(0,T)}+\sqrt a .
\end{aligned}
\end{equation}
We omit the threshold term in~\eqref{eq:limit-duhamel} at starting time
$0$ and use~\eqref{eq:regularity-gaussian-moment} with $w$ for the
initial term and $w=0$ for the reset term. For $0<t\le T$, this gives
\begin{equation}\label{eq:regularity-first-moment}
\begin{aligned}
 \int_{-\infty}^1 |v|p(t,v)\,dv
 &\le \int_{-\infty}^1 p_0(w)\int_{\mathbb R}|v|P(t,0;v,w)\,dv\,dw+\int_0^t N(u)\int_{\mathbb R}|v|P(t,u;v,0)\,dv\,du\\
 &\le \int_{-\infty}^1 |w|p_0(w)\,dw
  +\bigl(\|q\|_{L^1(0,T)}+\sqrt a\bigr)
       \bigl(1+\|N\|_{L^1(0,T)}\bigr).
\end{aligned}
\end{equation}
The right-hand side of~\eqref{eq:regularity-first-moment} also bounds the
moment at $t=0$.

\par\Needspace{8\baselineskip}\medskip

\noindent\emph{Step 2. The density bound.}
Fix $0<T<T_*$. By Assumption~\ref{ass:classical-data}, $p_0$ is bounded.
To obtain a constant independent of $T$, we apply
\eqref{eq:limit-duhamel} over a time interval of length at most one.
For $0<t\le T$, take $s=\max\{0,t-1\}$. Omitting the nonpositive
threshold term, we obtain
\[
 p(t,v)\le \int_{-\infty}^1 P(t,s;v,w)p(s,w)\,dw
       +\int_s^t N(u)P(t,u;v,0)\,du .
\]
If $t\le1$, then $s=0$ and the first integral is bounded by
$e^t\|p_0\|_\infty\le e\|p_0\|_\infty$, since the change of variable
$z=e^{-t}w$ gives $\int_{\mathbb R}P(t,0;v,w)\,dw=e^t$.
If $t>1$, then $s=t-1$ and the first integral is bounded by
$\|G_1\|_\infty$, since $p(t-1,\cdot)$ has mass one.
In both cases,
\[
 \int_s^t N(u)P(t,u;v,0)\,du
 \le \left(\max_{0\le u\le T}N(u)\right)
       \int_0^1\frac{dr}{\sqrt{2\pi a(1-e^{-2r})}} .
\]
The last integral is finite since the integrand is $O(r^{-1/2})$ near zero.
Combining these bounds and including the initial value gives~\eqref{eq:uniform-positive-density}.
\end{proof}

\begin{proof}[Proof of Lemma~\ref{lem:exp-tail}]
\emph{Step 1. The weighted Gaussian bound.}
Fix $0\le u<s<T_*$ and recall that $r_s=\theta e^s$.
Completing the square in the exponent of $e^{-r_s x}G_{s-u}(x)$, we find that
\[
 \max_{x\in\mathbb R}\left(-r_s x-\frac{x^2}{2a(1-e^{-2(s-u)})}\right)
 =\frac{ar_s^2}{2}(1-e^{-2(s-u)})\le\frac{ar_s^2}{2}.
\]
This bounds the numerator of the weighted Gaussian. In the denominator,
concavity gives $1-e^{-2(s-u)}\ge (1-e^{-2s})(s-u)/s$, so the Gaussian formula yields
\[
 e^{-r_s x}G_{s-u}(x)
 \le\frac{e^{ar_s^2/2}}{\sqrt{2\pi a(1-e^{-2(s-u)})}}
 \le\frac{C_s}{\sqrt{s-u}} .
\]
To apply the Gaussian bound, we make the change of variable
\[
 x=v-e^{u-s}w-\int_u^s e^{z-s}q(z)\,dz .
\]
With this substitution, the kernel formula preceding~\eqref{eq:limit-duhamel}
reads $P(s,u;v,w)=G_{s-u}(x)$.
Since $r_s e^{u-s}=\theta e^u$ and $e^{z-s}\le 1$ on $[u,s]$,
the shift from $x$ to $v$ changes the exponential weight by the factor
\[
 e^{-r_s(v-x)}
 =e^{-\theta e^u w}\exp\!\left(-r_s\int_u^s e^{z-s}q(z)\,dz\right)
 \le e^{-\theta e^u w}e^{r_s\|q\|_{L^1(0,s)}} .
\]
Applying the shift estimate to the first factor and the Gaussian estimate
to the second, we obtain
\[
\begin{aligned}
 e^{-r_s v}P(s,u;v,w)
 &=e^{-r_s(v-x)}\,\bigl(e^{-r_s x}G_{s-u}(x)\bigr)\\
 &\le \bigl(e^{-\theta e^u w}e^{r_s\|q\|_{L^1(0,s)}}\bigr)
       \frac{C_s}{\sqrt{s-u}} .
\end{aligned}
\]
Since $q\in L^1(0,s)$, the factor $e^{r_s\|q\|_{L^1(0,s)}}$ is finite
and independent of $u,v,w$. Absorbing it into $C_s$, we conclude that
\[
 e^{-r_s v}P(s,u;v,w)\le C_s\,\frac{e^{-\theta e^u w}}{\sqrt{s-u}} .
\]

\par\Needspace{6\baselineskip}\medskip
\noindent\emph{Step 2. The density bound.}
At the initial time $u=0$, the weight $e^{-\theta e^u w}$ reduces to
$e^{-\theta w}$. Integrating the estimate from Step~1 against $p_0$ and
using~\eqref{eq:exp-moment}, we obtain
\[
 \int_{-\infty}^1 e^{-r_s v}P(s,0;v,w)p_0(w)\,dw
 \le \frac{C_s}{\sqrt{s}}\int_{-\infty}^1 e^{-\theta w}p_0(w)\,dw<\infty .
\]
At reset, $w=0$ and the same weight equals one. The reset term
in~\eqref{eq:limit-duhamel} therefore satisfies
\[
 \int_0^s e^{-r_s v}P(s,u;v,0)N(u)\,du
 \le C_s\int_0^s\frac{N(u)}{\sqrt{s-u}}\,du .
\]

Since $N$ is continuous on $[0,s]$, we have
\[
 \int_0^s\frac{N(u)}{\sqrt{s-u}}\,du
 \le 2\sqrt{s}\max_{0\le u\le s}N(u)<\infty .
\]
The threshold term in~\eqref{eq:limit-duhamel} is nonpositive, so the
initial and reset estimates bound $e^{-r_s v}p(s,v)$ uniformly in $v$.
Multiplication by $e^{r_s v}$ gives
\[
 p(s,v)\le C_s e^{r_s v},\qquad v<0 .
\]
If $T_*=\infty$, then for each $r>0$ we have $\theta e^s\ge r$ for all
sufficiently large $s$. For these times, $v<0$ implies
\[
 p(s,v)\le C_s e^{\theta e^s v}\le C_s e^{rv},\qquad v<0 .
\]
\end{proof}

\Needspace{20\baselineskip}
\begin{lemma}[Uniqueness of the stationary rate under excitation]\label{lem:limit-unique}
Let $a>0$, $0<b<1$ and $h\le1-b$. Then \eqref{eq:model} has a unique
stationary probability density.
\end{lemma}

\begin{proof}
After shifting the voltage by $h$, existence follows from
\cite[Theorem~3.1(ii)]{ccp} since $b<1$. By \cite[(3.2)--(3.3)]{ccp},
the firing rate $n>0$ determines the density. Exchanging the order of
integration in the mass constraint and setting $z=(w-v)/a$, we obtain
$1/n=\int_0^\infty e^{-bnz}k_h(z)\,dz$, or equivalently,
\begin{equation}\label{eq:limit-mass}
 \int_0^\infty e^{-bnz}\bigl(k_h(z)-b\bigr)\,dz=0,\qquad
 k_h(z)=\int_0^1 e^{(w-h)z-az^2/2}\,dw .
\end{equation}

The key is that $k_h-b$ changes sign exactly once. Indeed, for
$0\le az\le1-h$, Jensen's inequality on $[1-b,1]$ gives
\[
 k_h(z)>\int_{1-b}^1 e^{(w-h)z-az^2/2}\,dw
 \ge b\,e^{(2(1-h)-b-az)z/2}\ge b,
\]
since $1-h\ge b$. For $az\ge1-h$, the integrand defining $k_h$
decreases strictly to zero as $z$ increases.

Let $z_0$ be the unique point where $k_h(z_0)=b$. Multiplying
\eqref{eq:limit-mass} by $e^{bnz_0}$, we see that the new integrand
$e^{bn(z_0-z)}(k_h(z)-b)$ is strictly increasing in $n$ for every
$z\ne z_0$. Thus there is at most one such $n$.
\end{proof}

\Needspace{24\baselineskip}
\section{Equations for the relaxed flux integrals}\label{app:relaxed}

\subsection{The relaxed flux integral for a general reference rate}\label{app:ordinary-equation}

\begin{proof}[Proof of Lemma~\ref{lem:ordinary-equation}]
\emph{Step 1. Equations for $p$ and $\phi p$.}
Throughout the computation we take $s<t<T$.
Recall that the operator $\mathcal D_t$ in~\eqref{eq:exc-current} acts on the voltage variable as
\[
 \mathcal D_t=a\partial_{vv}+(v-q(t))\partial_v,\qquad q(t)=h+bN(t).
\]
To apply $\partial_t-\mathcal D_t+1$ to the three terms
in~\eqref{eq:ordinary-Z}, we write
\[
 Z=ap+F-Y\eta,\qquad
 F(t,v)=\int_v^1 f(t,w)\,dw,\qquad f(t,w)=(h+bY(t)-w)p(t,w).
\]
Expanding the drift in~\eqref{eq:model} gives
\begin{equation}\label{eq:relaxed-p}
 (\partial_t-\mathcal D_t)p=p+N\delta_0
 \qquad\text{in }\mathcal D'((0,T_*)\times(-\infty,1)).
\end{equation}
Multiplying~\eqref{eq:relaxed-p} by $a$ and adding $ap$, we obtain
\begin{equation}\label{eq:relaxed-ap}
 (\partial_t-\mathcal D_t+1)(ap)=2ap+aN\delta_0 .
\end{equation}
The integrand $f$ also contains $vp$. More generally, for a given
$C^2$ function $\phi$ of $v$, the product rule gives
\[
 \mathcal D_t(\phi p)=\phi \mathcal D_t p+2a(\partial_v\phi)(\partial_v p)+(\mathcal D_t\phi)p .
\]
Thus, using~\eqref{eq:relaxed-p} and $\phi\delta_0=\phi(0)\delta_0$, we obtain
\[
 (\partial_t-\mathcal D_t)(\phi p)
 =(\phi-\mathcal D_t\phi)p-2a(\partial_v\phi)(\partial_v p)+\phi(0)N\delta_0 .
\]
In particular, taking $\phi(v)=v$ and using $\mathcal D_t v=v-q(t)$, we find
\begin{equation}\label{eq:relaxed-vp}
 (\partial_t-\mathcal D_t)(vp)=vp-(v-q)p-2a\partial_v p=qp-2a\partial_v p .
\end{equation}

\par\medskip
\noindent\emph{Step 2. Integration of the equation for $f$.}
Since $f=(h+bY)p-vp$ and $Y$ depends only on time,
\eqref{eq:relaxed-p} and~\eqref{eq:relaxed-vp} yield
\begin{equation}\label{eq:relaxed-integrand}
\begin{aligned}
 (\partial_t-\mathcal D_t)f
 &=(h+bY)(p+N\delta_0)+b(\partial_t Y)p-(qp-2a\partial_v p)\\
 &=-b(N-Y-\partial_t Y)p+2a\partial_v p+(h+bY)N\delta_0 .
\end{aligned}
\end{equation}
We now integrate~\eqref{eq:relaxed-integrand} from $v$ to $1$.
Since $\partial_v F=-f$ and $f(t,1)=0$, integration by parts gives, for $v\ne0$,
\[
\begin{aligned}
 \int_v^1(\mathcal D_t f)(t,w)\,dw
 &=\int_v^1\bigl[a \partial_{ww} f(t,w)+(w-q(t))\partial_w f(t,w)\bigr]\,dw\\
 &=a \partial_v f(t,1^-)-a \partial_v f(t,v)-(v-q)f(t,v)-F(t,v)\\
 &=a \partial_v f(t,1^-)+\mathcal D_t F(t,v)-F(t,v).
\end{aligned}
\]
For $v<0$, the integral of the atom $a[\partial_v f]_0\delta_0$ in $a \partial_{vv} f$
cancels the interior boundary term $-a[\partial_v f]_0$, where
$[\partial_v f]_0=\partial_v f(t,0^+)-\partial_v f(t,0^-)$.
Substituting the preceding expression for $\mathcal D_t F-F$ gives, for $v\ne0$,
\begin{equation}\label{eq:relaxed-primitive}
\begin{aligned}
 (\partial_t-\mathcal D_t+1)F(t,v)
 &=\int_v^1 \partial_t f(t,w)\,dw-(\mathcal D_t F-F)(t,v)\\
 &=\int_v^1 \partial_t f(t,w)\,dw
   -\left[\int_v^1(\mathcal D_t f)(t,w)\,dw-a \partial_v f(t,1^-)\right]\\
 &=\int_v^1\bigl((\partial_t-\mathcal D_t)f\bigr)(t,w)\,dw+a \partial_v f(t,1^-).
\end{aligned}
\end{equation}
At reset, $[F]_0=[\partial_v F]_0=0$ and the integrated atom is $\mathbf1_{\{v<0\}}$.
Thus~\eqref{eq:relaxed-primitive} holds in distributions on $(s,T)\times(-\infty,1)$.

\par\medskip
\noindent\emph{Step 3. The terms $F$ and $-Y\eta$.}
For $v\ne0$, the threshold conditions $p(t,1)=0$ and $a\partial_v p(t,1^-)=-N(t)$
and the unit mass at reset give
\[
\begin{aligned}
 a \partial_v f(t,1^-)&=(h+bY-1)a\partial_v p(t,1^-)=(1-h-bY)N,\\
 \int_v^1 2a \partial_w p(t,w)\,dw&=2a\bigl(p(t,1)-p(t,v)\bigr)=-2ap(t,v),\\
 \int_v^1\delta_0(dw)&=\mathbf1_{\{v<0\}} .
\end{aligned}
\]
Substituting these three values and~\eqref{eq:relaxed-integrand}
into~\eqref{eq:relaxed-primitive}, we obtain
\begin{equation}\label{eq:relaxed-F}
\begin{aligned}
 (\partial_t-\mathcal D_t+1)F
 &=-b(N-Y-\partial_t Y)\int_v^1p(t,w)\,dw-2ap\\
 &\quad +(h+bY)N\mathbf1_{\{v<0\}}+(1-h-bY)N\\
 &=-b(N-Y-\partial_t Y)\int_v^1p(t,w)\,dw-2ap
       +N-(h+bY)N\mathbf1_{(0,1)} .
\end{aligned}
\end{equation}

From $\partial_v\eta=-\mathbf1_{(0,1)}$ and $\partial_{vv}\eta=-\delta_0$ we have
$\mathcal D_t\eta=-a\delta_0-(v-q)\mathbf1_{(0,1)}$. Differentiating $-Y\eta$ gives
\begin{equation}\label{eq:relaxed-eta}
\begin{aligned}
 (\partial_t-\mathcal D_t+1)(-Y\eta)
 &=-(\partial_t Y+Y)\eta+Y \mathcal D_t\eta\\
 &=-(\partial_t Y+Y)\eta-aY\delta_0-Y(v-h-bN)\mathbf1_{(0,1)} .
\end{aligned}
\end{equation}

\par\medskip
\noindent\emph{Step 4. The equation and boundary values for $Z$.}
Adding~\eqref{eq:relaxed-ap}, \eqref{eq:relaxed-F} and~\eqref{eq:relaxed-eta}
cancels the two terms $2ap$ and $-2ap$ and gives
\[
\begin{aligned}
 (\partial_t-\mathcal D_t+1)Z
 &=a(N-Y)\delta_0-b(N-Y-\partial_t Y)\int_v^1p(t,w)\,dw\\
 &\quad+N-(\partial_t Y+Y)\eta
       -\bigl[N(h+bY)+Y(v-h-bN)\bigr]\mathbf1_{(0,1)} .
\end{aligned}
\]
Using $1-\eta=v\mathbf1_{(0,1)}$, we collect the remaining terms by writing
\[
\begin{aligned}
 N-(\partial_t Y+Y)\eta&=(N-Y-\partial_t Y)\eta+Nv\mathbf1_{(0,1)},\\
 Nv-N(h+bY)-Y(v-h-bN)&=(N-Y)(v-h).
\end{aligned}
\]
Grouping the coefficients of $N-Y$ and $N-Y-\partial_t Y$ as in~\eqref{eq:A-Mh},
we recover~\eqref{eq:exc-current} in the form
\[
\begin{aligned}
 (\partial_t-\mathcal D_t+1)Z
 &=(N-Y)\bigl[a\delta_0+(v-h)\mathbf1_{(0,1)}\bigr]
   +(N-Y-\partial_t Y)\left[\eta-b\int_v^1p(t,w)\,dw\right]\\
 &=(N-Y)M_h+(N-Y-\partial_t Y)A .
\end{aligned}
\]
Finally, $F(t,1)=f(t,1)=0$, $\eta(1)=0$ and $\partial_v\eta(1^-)=-1$.
When $s=0$, we use $p_0(1)=0$ and $-a\partial_v p_0(1^-)=N(0)$ at the initial time. Thus for every $t\in[s,T]$ we have
\begin{align*}
 Z(t,1)&=ap(t,1)+F(t,1)-Y(t)\eta(1)=0,\\
 (\mathcal R Z)(t)&=-a\partial_v p(t,1^-)+f(t,1)+Y(t)\partial_v\eta(1^-)=N(t)-Y(t).
 \qedhere
\end{align*}
\end{proof}

\subsection{The weighted flux integral}\label{app:weighted-equation}

\begin{proof}[Proof of Lemma~\ref{lemma:inh-weighted}]
\emph{Step 1. The weighted integrals and their boundary values.}
We write $Z_Y$ for the integral in~\eqref{eq:ordinary-Z} and $Z$ for
the weighted integral in~\eqref{eq:weighted-def}.
Differentiating~\eqref{eq:ordinary-Z} and~\eqref{eq:A-Mh}, we obtain
\[
 -\partial_v Z_Y=(h+bY-v)p-a\partial_v p-Y\mathbf1_{(0,1)},\qquad
 -\partial_v A=\mathbf1_{(0,1)}-bp .
\]
For a piecewise $C^1$ function $g$ with one-sided limits at reset and
threshold, the jump $[g]_0=g(0^+)-g(0^-)$ contributes $[g]_0\delta_0$ to $\partial_v g$.
Since $\delta_0$ is the unit point mass at $w=0$, integrating the kernel
in~\eqref{eq:Ik-def} against $\delta_0$ yields
\begin{subequations}
\begin{equation}\label{eq:weighted-atom}
 (\mathcal I_k\delta_0)(v)
 =\int_v^1 e^{-k(w-v)}\,\delta_0(dw)
 =e^{kv}\int_v^1\delta_0(dw)
 =e^{kv}\mathbf1_{\{v<0\}},\qquad v\ne0.
\end{equation}
For $v<0$, integration by parts on $(v,0)$ and $(0,1)$ produces two
boundary terms at reset. By~\eqref{eq:weighted-atom}, their sum cancels
the contribution of the atom,
\[
 e^{kv}g(0^-)-e^{kv}g(0^+)+[g]_0(\mathcal I_k\delta_0)(v)
 =-e^{kv}[g]_0+e^{kv}[g]_0=0 .
\]
Thus, on the whole interval $v<1$, we obtain
\begin{equation}\label{eq:weighted-derivative}
\begin{aligned}
 \mathcal I_k(\partial_v g)&=e^{-k(1-v)} g(1^-)-g+k\mathcal I_k g\\
                           &=e^{-k(1-v)} g(1^-)+\partial_v(\mathcal I_k g)
 \qquad\text{in }\mathcal D'(-\infty,1).
\end{aligned}
\end{equation}
\end{subequations}
Since $p(t,1)=0$ and $ak=h$, \eqref{eq:weighted-derivative} yields
\[
 \mathcal I_k(hp-a\partial_v p)=h\mathcal I_k p+ap-ak\mathcal I_k p=ap .
\]
Applying $\mathcal I_k$ to $-\partial_v Z_Y$ and $-\partial_v A$, we recover
the two integrals in~\eqref{eq:weighted-def} as
\[
\begin{aligned}
 \mathcal I_k(-\partial_v Z_Y)
 &=ap+\mathcal I_k\bigl[(bY-w)p-Y\mathbf1_{(0,1)}\bigr]=Z,\\
 \mathcal I_k(-\partial_v A)&=\mathcal I_k\bigl(\mathbf1_{(0,1)}-bp\bigr)=A_k .
\end{aligned}
\]
Lemma~\ref{lem:ordinary-equation} and~\eqref{eq:exc-tail} give
$Z_Y(t,1)=A(t,1)=0$. Thus~\eqref{eq:weighted-derivative} implies
\begin{equation}\label{eq:weighted-transform}
 Z=Z_Y-k\mathcal I_k Z_Y,\qquad A_k=A-k\mathcal I_k A .
\end{equation}
For $f\in\{Z_Y,A\}$, we have $(\mathcal I_k f)(1)=0$ and
$\partial_v(\mathcal I_k f)(1^-)=k(\mathcal I_k f)(1)-f(1)=0$.
It follows from~\eqref{eq:weighted-transform}, Lemma~\ref{lem:ordinary-equation}
and~\eqref{eq:exc-tail} that
\begin{equation}\label{eq:weighted-traces}
 Z(t,1)=A_k(t,1)=0,\qquad
 \mathcal R Z=\mathcal R Z_Y=N-Y,\qquad \mathcal R A_k=\mathcal R A=1 .
\end{equation}
In particular, these identities hold at $t=0$ since the derivative of $\mathcal I_k f$ at threshold vanishes also for $f=Z_Y(0,\cdot)$ and $f=A(0,\cdot)$.

\par\medskip
\noindent\emph{Step 2. The diffusion and drift terms.}
Recall from~\eqref{eq:Ik-def} that
\[
 \mathcal D_t=a\partial_{vv}+(v-q(t))\partial_v,\qquad q(t)=h+bN(t).
\]
For $f\in\{Z_Y,A\}$, we suppress the time variable when there is no ambiguity.
Since $f(1)=0$, applying~\eqref{eq:weighted-derivative} with $g=f$ gives
\[
\begin{aligned}
 \mathcal I_k(\partial_v f)&=e^{-k(1-v)} f(1^-)+\partial_v(\mathcal I_k f)=\partial_v(\mathcal I_k f),\\
 \partial_v\bigl(\mathcal I_k(\partial_v f)\bigr)&=\partial_{vv}(\mathcal I_k f) .
\end{aligned}
\]
For $g=\partial_v f$, the boundary term in~\eqref{eq:weighted-derivative} involves
$\partial_v f(1^-)$. By~\eqref{eq:weighted-traces}, we have
\[
 \partial_v Z_Y(t,1^-)=Y(t)-N(t),\qquad \partial_v A(t,1^-)=-1 .
\]
Applying~\eqref{eq:weighted-derivative} with $g=\partial_v f$ and using
$\partial_v f(1^-)=-\mathcal R f$, we obtain
\begin{equation}\label{eq:weighted-diffusion}
\begin{aligned}
 a\mathcal I_k(\partial_{vv} f)&=a\,e^{-k(1-v)} \partial_v f(1^-)+a\partial_v\bigl(\mathcal I_k(\partial_v f)\bigr)\\
          &=a\,e^{-k(1-v)} \partial_v f(1^-)+a\partial_{vv}(\mathcal I_k f)\\
          &=a\partial_{vv}(\mathcal I_k f)-a\,e^{-k(1-v)}\,\mathcal R f .
\end{aligned}
\end{equation}
For $v<0$, \eqref{eq:weighted-atom} gives
$[\partial_v f]_0(\mathcal I_k\delta_0)(v)=e^{kv}[\partial_v f]_0$, which cancels the boundary
term $-e^{kv}[\partial_v f]_0$ at reset.

For the drift term, we write $w-q=(v-q)+(w-v)$ to obtain
\[
 \mathcal I_k\bigl((w-q)\partial_w f\bigr)(v)=(v-q)(\mathcal I_k(\partial_v f))(v)
   +\int_v^1(w-v)e^{-k(w-v)}\partial_w f(w)\,dw .
\]
To express the last integral in terms of $\mathcal I_k$, we write
\[
 w-v=\int_v^w 1\,du,\qquad
 e^{-k(w-v)}=e^{-k(u-v)}e^{-k(w-u)},\qquad v\le u\le w\le1.
\]
Since $\partial_v f\in L^1(v,1)$, we may apply Fubini's theorem on the triangle
$v\le u\le w\le1$. Reversing the order of integration and
using~\eqref{eq:Ik-def} twice, we obtain
\[
\begin{aligned}
 &\int_v^1(w-v)e^{-k(w-v)}\partial_w f(w)\,dw\\
 &\quad=\int_v^1\int_v^w e^{-k(u-v)}e^{-k(w-u)}\partial_w f(w)\,du\,dw\\
 &\quad=\int_v^1 e^{-k(u-v)}
       \left(\int_u^1 e^{-k(w-u)}\partial_w f(w)\,dw\right)\,du\\
 &\quad=\int_v^1 e^{-k(u-v)}(\mathcal I_k(\partial_v f))(u)\,du
       =(\mathcal I_k^2(\partial_v f))(v).
\end{aligned}
\]
Substituting $\mathcal I_k(\partial_v f)=\partial_v(\mathcal I_k f)=k\mathcal I_k f-f$ from~\eqref{eq:weighted-derivative}
into the two drift terms, we obtain
\begin{equation}\label{eq:weighted-drift}
\begin{aligned}
 \mathcal I_k\bigl((w-q)\partial_w f\bigr)
 &=(v-q)\mathcal I_k(\partial_v f)+\mathcal I_k^2(\partial_v f)\\
 &=(v-q)\partial_v(\mathcal I_k f)-\mathcal I_k(f-k\mathcal I_k f).
\end{aligned}
\end{equation}
Adding~\eqref{eq:weighted-diffusion} and~\eqref{eq:weighted-drift}, we obtain
\[
 \mathcal I_k(\mathcal D_t f)=\mathcal D_t(\mathcal I_k f)-a\,e^{-k(1-v)}\,\mathcal R f-\mathcal I_k(f-k\mathcal I_k f).
\]
Using $\mathcal L_t=\mathcal D_t-1+k\mathcal I_k$ and the preceding identity, we obtain
\begin{equation}\label{eq:weighted-ibp}
\begin{aligned}
 \mathcal L_t(f-k\mathcal I_k f)
 &=(\mathcal D_t-1)(f-k\mathcal I_k f)+k\mathcal I_k(f-k\mathcal I_k f)\\
 &=(\mathcal D_t-1)f-k\bigl[\mathcal D_t(\mathcal I_k f)-\mathcal I_k(f-k\mathcal I_k f)\bigr]+k\mathcal I_k f\\
 &=(\mathcal D_t-1)f-k\bigl[\mathcal I_k(\mathcal D_t f)+a\,e^{-k(1-v)}\,\mathcal R f\bigr]+k\mathcal I_k f\\
 &=(\mathcal D_t-1)f-k\mathcal I_k\bigl((\mathcal D_t-1)f\bigr)-ak\,e^{-k(1-v)}\,\mathcal R f .
\end{aligned}
\end{equation}

\par\medskip
\noindent\emph{Step 3. The equations for $Z$ and $A_k$.}
Since the kernel of $\mathcal I_k$ is independent of $t$, we have
$\partial_t(\mathcal I_k f)=\mathcal I_k(\partial_t f)$. Expanding the time derivative
and substituting for $\mathcal L_t(f-k\mathcal I_k f)$ from~\eqref{eq:weighted-ibp}, we obtain
\begin{equation}\label{eq:weighted-evolution}
\begin{aligned}
 &(\partial_t-\mathcal L_t)(f-k\mathcal I_k f)\\
 &\quad=\partial_t f-k\mathcal I_k(\partial_t f)-\mathcal L_t(f-k\mathcal I_k f)\\
 &\quad=\partial_t f-k\mathcal I_k(\partial_t f)
       -\Bigl[(\mathcal D_t-1)f-k\mathcal I_k\bigl((\mathcal D_t-1)f\bigr)-ak\,e^{-k(1-v)}\,\mathcal R f\Bigr]\\
 &\quad=(\partial_t-\mathcal D_t+1)f-k\mathcal I_k\bigl((\partial_t-\mathcal D_t+1)f\bigr)+ak\,e^{-k(1-v)}\,\mathcal R f .
\end{aligned}
\end{equation}
For $f=Z_Y$, the choice $\partial_t Y=\lambda(N-Y)$ in~\eqref{eq:exc-current} yields
\[
 (\partial_t-\mathcal D_t+1)Z_Y
 =(N-Y)M_h+(1-\lambda)(N-Y)A .
\]
Substituting this expression into~\eqref{eq:weighted-evolution} and
using~\eqref{eq:weighted-transform} and~\eqref{eq:weighted-traces}, we obtain
\begin{equation}\label{eq:weighted-Z}
\begin{aligned}
 (\partial_t-\mathcal L_t)Z
 &=(N-Y)(M_h-k\mathcal I_k M_h)+(1-\lambda)(N-Y)(A-k\mathcal I_k A)\\
 &\quad+ak\,e^{-k(1-v)}(N-Y)\\
 &=(N-Y)\bigl[M_h-k\mathcal I_k M_h+ak\,e^{-k(1-v)}+(1-\lambda)A_k\bigr].
\end{aligned}
\end{equation}
For $f=A$, \eqref{eq:exc-tail} gives
$(\partial_t-\mathcal D_t+1)A=M_h+A$ and $\mathcal R A=1$.
Thus~\eqref{eq:weighted-transform} and~\eqref{eq:weighted-evolution} yield
\[
 (\partial_t-\mathcal L_t)A_k=M_h-k\mathcal I_k M_h+(A-k\mathcal I_k A)+ak\,e^{-k(1-v)} .
\]
Subtracting $\lambda A_k$ from both sides, we find
\begin{equation}\label{eq:weighted-A}
 (\partial_t-\mathcal L_t-\lambda)A_k=M_h-k\mathcal I_k M_h+ak\,e^{-k(1-v)}+(1-\lambda)A_k .
\end{equation}

\par\medskip
\noindent\emph{Step 4. The source measure $W_\lambda$.}
To identify the common measure in~\eqref{eq:weighted-Z}
and~\eqref{eq:weighted-A}, we first separate the atom and the density
of $M_h$ in~\eqref{eq:A-Mh} by writing
\[
 M_h=a\delta_0+g,\qquad g(v)=(v-h)\mathbf1_{(0,1)}(v).
\]
The jump $[g]_0=-h$ at reset implies
\[
 \partial_v g=\mathbf1_{(0,1)}-h\delta_0\qquad\text{in }\mathcal D'(-\infty,1).
\]
Applying~\eqref{eq:weighted-derivative} to $g$ and using $g(1^-)=1-h$, we obtain
\[
\begin{aligned}
 g-k\mathcal I_k g&=e^{-k(1-v)} g(1^-)-\mathcal I_k(\partial_v g)\\
         &=(1-h)e^{-k(1-v)}-\mathcal I_k\mathbf1_{(0,1)}+h\mathcal I_k\delta_0 .
\end{aligned}
\]
Adding the contribution of $a\delta_0$ and using~\eqref{eq:weighted-atom}
and $ak=h$, we find
\begin{equation}\label{eq:weighted-Mh}
\begin{aligned}
 &M_h-k\mathcal I_k M_h+ak\,e^{-k(1-v)}\\
 &\quad=a\delta_0-ak\mathcal I_k\delta_0+g-k\mathcal I_k g+ak\,e^{-k(1-v)}\\
 &\quad=a\delta_0+\underbrace{(h-ak)}_{=0}\,e^{kv}\mathbf1_{\{v<0\}}
       +\underbrace{(1-h+ak)}_{=1}\,e^{-k(1-v)}-\mathcal I_k\mathbf1_{(0,1)}\\
 &\quad=a\delta_0+e^{-k(1-v)}-\mathcal I_k\mathbf1_{(0,1)} .
\end{aligned}
\end{equation}
Since $b<0$, \eqref{eq:weighted-def} gives
$A_k=\mathcal I_k\mathbf1_{(0,1)}+|b|\mathcal I_k p$. Combining this identity
with~\eqref{eq:weighted-Mh}, we recover the source measure in~\eqref{eq:inh-weight-source} as
\[
\begin{aligned}
 &M_h-k\mathcal I_k M_h+ak\,e^{-k(1-v)}+(1-\lambda)A_k\\
 &\quad=a\delta_0+e^{-k(1-v)}-\mathcal I_k\mathbf1_{(0,1)}
   +(1-\lambda)\bigl(\mathcal I_k\mathbf1_{(0,1)}+|b|\mathcal I_k p\bigr)\\
 &\quad=a\delta_0+e^{-k(1-v)}-\lambda \mathcal I_k\mathbf1_{(0,1)}
   +(1-\lambda)|b|\mathcal I_k p=W_\lambda .
\end{aligned}
\]
Substituting this expression into~\eqref{eq:weighted-Z}
and~\eqref{eq:weighted-A}, we obtain~\eqref{eq:inh-weight-system} in the form
\begin{align*}
 (\partial_t-\mathcal L_t)Z&=(N-Y)W_\lambda,\\
 (\partial_t-\mathcal L_t-\lambda)A_k&=W_\lambda . \qedhere
\end{align*}
\end{proof}

\Needspace{16\baselineskip}
\section{Removing the exponential moment assumption}\label{app:weighted}

For $b<0$ and $h>0$, Section~\ref{sec:inh-moment} establishes exponential
convergence under the additional exponential moment assumption~\eqref{eq:exp-moment}.
We complete the proof of Theorem~\ref{thm:inhib} by showing that a finite
first absolute moment~\eqref{as:first-moment} suffices for the firing rate
and the density to converge to equilibrium at the same rate
$\lambda=(h/a)/(e^{h/a}-1)$.

Appendix~\ref{app:weighted-polynomial} gives an example with a polynomial
left tail for which the bound~\eqref{eq:weighted-start} fails at every
positive time. Appendix~\ref{app:weighted-free} establishes bounds on the
solution of an auxiliary equation on $\mathbb R$ and its spatial derivative.
In Appendix~\ref{app:weighted-comparison}, we use these bounds to modify
the auxiliary function $C_s A_k$ from Section~\ref{sec:inh-moment} and
obtain a supersolution that controls the left tail of $Z$.

\subsection{Failure of the initial comparison for polynomial tails}\label{app:weighted-polynomial}

Suppose that $p_0(v)\sim C|v|^{-m}$ as $v\to-\infty$, with $m>2$.
Fix $s>0$, write $q=h+bN$ and set $d_s=\int_0^s e^{u-s}q(u)\,du$.
Applying~\eqref{eq:limit-duhamel} on $[0,s]$, we obtain
\[
 p(s,v)=\int_{-\infty}^1 G_s(v-e^{-s}w-d_s)\,p_0(w)\,dw
        +\int_0^s N(u)K(s,u)(v)\,du .
\]
We first estimate the second integral. Since $q=h+bN\in L^1(0,s)$,
we have for all sufficiently negative $v$
\[
 \left|v-e^{u-s}w-\int_u^s e^{z-s}q(z)\,dz\right|
 \ge |v|-1-\|q\|_{L^1(0,s)}\ge\frac{|v|}{2}\ge\sqrt a,
 \qquad 0\le u<s,\quad w\in\{0,1\}.
\]
Since $a(1-e^{-2(s-u)})\le a$ and $\sigma^{-1}e^{-v^2/(8\sigma^2)}$
is increasing for $0<\sigma\le |v|/2$, the kernel formula
preceding~\eqref{eq:limit-duhamel} yields
\[
 P(s,u;v,w)\le\sup_{0<\sigma\le\sqrt a}
 \frac{e^{-v^2/(8\sigma^2)}}{\sqrt{2\pi}\,\sigma}
 =\frac{e^{-v^2/(8a)}}{\sqrt{2\pi a}} .
\]
Thus the reset and threshold terms satisfy
\[
 \left|\int_0^s N(u)K(s,u)(v)\,du\right|
 \le\int_0^s N(u)\bigl(P(s,u;v,0)+P(s,u;v,1)\bigr)\,du
 \le\frac{2\|N\|_{L^1(0,s)}}{\sqrt{2\pi a}}e^{-v^2/(8a)} .
\]
In the first integral, we extend $p_0$ by zero to $[1,\infty)$ and
set $z=v-e^{-s}w-d_s$. By continuity and the tail assumption,
$p_0(w)\le C_0(1+|w|)^{-m}$ on $\mathbb R$. Thus
\[
 \lim_{v\to-\infty}|v|^m p_0\bigl(e^s(v-d_s-z)\bigr)=Ce^{-ms},
 \qquad
 |v|^m p_0\bigl(e^s(v-d_s-z)\bigr)\le C_s(1+|z|)^m .
\]
Since $(1+|z|)^mG_s(z)$ is integrable and $\int_{\mathbb R}G_s(z)\,dz=1$,
dominated convergence and the estimate on the second integral yield
\[
\begin{aligned}
 p(s,v)&=e^s\int_{\mathbb R}G_s(z)\,p_0\bigl(e^s(v-d_s-z)\bigr)\,dz
          +O_s(e^{-v^2/(8a)})\\
 &\sim C e^{-(m-1)s}|v|^{-m},\qquad v\to-\infty .
\end{aligned}
\]

For $j=0,1$, we use this asymptotic formula and l'H\^opital's rule to obtain
\[
 \lim_{v\to-\infty}
 \frac{\displaystyle\int_v^1 e^{-kw}(-w)^j p(s,w)\,dw}
      {e^{-kv}|v|^{j-m}}
 =\frac{C e^{-(m-1)s}}{k}.
\]
Thus $A_k(s,v)\sim |b|p(s,v)/k$ and $Z(s,v)\sim |v|p(s,v)/k$
by~\eqref{eq:weighted-def} and~\eqref{eq:weighted-Lone}. Consequently,
\[
 \frac{|Z(s,v)|}{A_k(s,v)}\sim\frac{|v|}{|b|}
 ,\qquad v\to-\infty,
\]
so \eqref{eq:weighted-start} fails for every $s>0$.

\Needspace{12\baselineskip}
\subsection{A preliminary estimate on the whole line}\label{app:weighted-free}

\begin{lemma}\label{lemma:inh-kernel}
Fix $s\ge0$ and let $f$ be nonnegative, bounded, continuous and integrable
on $\mathbb R$. Let $\mathcal D_t$ be as in~\eqref{eq:Ik-def} and set
\[
 k=\frac{h}{a},\qquad \lambda=\frac{k}{e^k-1},\qquad
 (\mathcal K g)(v)=\int_0^\infty ke^{-kw}g(v+w)\,dw .
\]
The problem
\[
 \partial_t U=\mathcal D_t U-U+\mathcal K U,\qquad U(s,\cdot)=f
 \quad\text{on }\mathbb R
\]
has a unique continuous solution, classical for $t>s$ and bounded
on each finite time interval. It is nonnegative and satisfies
\begin{equation}\label{eq:free-integral}
 \int_s^\infty e^{\lambda(t-s)}
 \bigl(\|U(t)\|_\infty+\|\partial_v U(t)\|_\infty\bigr)\,dt
 \le C_{a,h}\bigl(\|f\|_\infty+\|f\|_1\bigr).
\end{equation}
\end{lemma}

\begin{proof}[Proof of Lemma~\ref{lemma:inh-kernel}]
\emph{Step 1. The Gaussian evolution.}
Write $\tau=t-s$ and $q=h+bN$. The Gaussian kernel $P$ in~\eqref{eq:limit-duhamel}
satisfies
\[
 \partial_t P=a\partial_{vv}P+\partial_v\bigl((v-q(t))P\bigr)
             =(\mathcal D_t+1)P .
\]
Multiplying by $e^{-\tau}$ and integrating against $f$, we obtain
\begin{subequations}
\begin{equation}\label{eq:whole-gaussian}
 g(t,v)=e^{-\tau}\int_{\mathbb R}P(t,s;v,w)f(w)\,dw,\qquad
 (\partial_t-\mathcal D_t)g=0 .
\end{equation}
The substitution $z=v-e^{-\tau}w-\int_s^t e^{r-t}q(r)\,dr$ yields
\begin{equation}\label{eq:whole-change}
 g(t,v)=\int_{\mathbb R}G_\tau(z)\,
 f\left(e^\tau(v-z)-\int_s^t e^{r-s}q(r)\,dr\right)\,dz .
\end{equation}
Since $G_\tau$ has mass one and variance $a(1-e^{-2\tau})\to0$ as
$\tau\downarrow0$, the boundedness and continuity of $f$ imply
\[
 0\le g(t,v)\le\|f\|_\infty,\qquad
 g(t,\cdot)\longrightarrow f\quad\text{in }C_{\mathrm{loc}}(\mathbb R)
 \quad\text{as }t\downarrow s .
\]

\par\medskip
\noindent\emph{Step 2. Construction of $U$.}
Fubini's theorem and the substitution $z=u+w$ yield
\begin{equation}\label{eq:whole-square}
\begin{aligned}
 (\mathcal K^2 g)(t,v)
 &=\int_0^\infty\!\int_0^\infty k^2e^{-k(u+w)}g(t,v+u+w)\,du\,dw\\
 &=\int_0^\infty k^2e^{-kz}g(t,v+z)\left(\int_0^z dw\right)dz
 =\int_0^\infty k^2ze^{-kz}g(t,v+z)\,dz .
\end{aligned}
\end{equation}
By~\eqref{eq:whole-gaussian}, the spatial derivatives of $g$ are bounded
and $\partial_t g$ grows at most linearly in $v$, locally uniformly for $t>s$.
Differentiating under the integral and using~\eqref{eq:Ik-def} as
in~\eqref{eq:weighted-drift}, we obtain
\begin{equation}\label{eq:whole-commutator}
\begin{aligned}
 (\partial_t-\mathcal D_t)(\mathcal K g)
 &=(\mathcal K\mathcal D_t-\mathcal D_t\mathcal K)g\\
 &=\int_0^\infty kwe^{-kw}\partial_v g(t,v+w)\,dw\\
 &=\int_0^\infty (k^2w-k)e^{-kw}g(t,v+w)\,dw
 =(\mathcal K-1)(\mathcal K g),
\end{aligned}
\end{equation}
where we integrated by parts in $w$ and used~\eqref{eq:whole-square}.
By Step~1 and dominated convergence, $\mathcal K g$ has initial value
$\mathcal K f$. To account for $f-\mathcal K f$, we apply the product
rule to $e^{-\tau}(g-\mathcal K g)$ and use~\eqref{eq:whole-gaussian}
and~\eqref{eq:whole-commutator} to obtain
\begin{equation}\label{eq:whole-correction}
\begin{aligned}
 (\partial_t-\mathcal D_t)\bigl[e^{-\tau}(g-\mathcal K g)\bigr]
 &=e^{-\tau}\bigl[\mathcal K g-\mathcal K^2g-(g-\mathcal K g)\bigr]\\
 &=(\mathcal K-1)\bigl[e^{-\tau}(g-\mathcal K g)\bigr].
\end{aligned}
\end{equation}
Adding~\eqref{eq:whole-commutator} and~\eqref{eq:whole-correction} shows that
\begin{equation}\label{eq:whole-evolution}
 U=\mathcal K g+e^{-\tau}(g-\mathcal K g)
  =e^{-\tau}g+(1-e^{-\tau})\mathcal K g
\end{equation}
satisfies $(\partial_t-\mathcal D_t)U=\mathcal K U-U$.
Since $\int_0^\infty ke^{-kw}\,dw=1$, Step~1 and~\eqref{eq:whole-evolution} yield
\[
 0\le U(t,v)\le\|f\|_\infty,\qquad
 \|U(t)-g(t)\|_\infty\le 2(1-e^{-\tau})\|f\|_\infty\longrightarrow0
 \quad\text{as }t\downarrow s .
\]
Thus $U(t,\cdot)\to f$ in $C_{\mathrm{loc}}(\mathbb R)$ as $t\downarrow s$.

\par\medskip
\Needspace{8\baselineskip}
\noindent\emph{Step 3. Uniqueness.}
Fix $T>s$ and let $W$ be the difference of two solutions.
With $M=\sup_{[s,T]\times\mathbb R}|W|<\infty$, we have
\begin{equation}\label{eq:whole-difference}
 W(s,\cdot)=0,\qquad
 (\partial_t-\mathcal D_t+1)(\pm W)=\pm\mathcal K W
 \le M=(\partial_t-\mathcal D_t+1)\bigl[M(1-e^{-\tau})\bigr] .
\end{equation}
To apply the maximum principle on $\mathbb R$, choose
$C\ge 2+2a+\max_{[s,T]}|q|^2$. By~\eqref{eq:Ik-def} and
$2v(v-q)\le3v^2+q^2$, we have
\[
 (\partial_t-\mathcal D_t+1)\bigl[e^{C\tau}(1+v^2)\bigr]
 =e^{C\tau}\bigl[(C+1)(1+v^2)-2a-2v(v-q(t))\bigr]\ge0 .
\]
For $\varepsilon>0$ and $R$ large enough that $\varepsilon R^2\ge M$,
comparison in~\eqref{eq:whole-difference} on $[s,T]\times[-R,R]$ gives
\[
 |W(t,v)|\le M(1-e^{-\tau})+\varepsilon e^{C\tau}(1+v^2).
\]
Letting $R\to\infty$ and then $\varepsilon\downarrow0$, we obtain
\[
 M\le (1-e^{-(T-s)})M\quad\Longrightarrow\quad M=0 .
\]

\par\medskip
\Needspace{7\baselineskip}
\noindent\emph{Step 4. Proof of~\eqref{eq:free-integral}.}
Since $\mathcal K$ commutes with $\partial_v$ and has norm one on
$L^\infty(\mathbb R)$, \eqref{eq:whole-evolution} yields, for $j=0,1$,
\begin{equation}\label{eq:whole-contraction}
\begin{aligned}
 \|\partial_v^j U(t)\|_\infty
 &\le e^{-\tau}\|\partial_v^j g(t)\|_\infty
     +(1-e^{-\tau})\|\mathcal K(\partial_v^j g)(t)\|_\infty\\
 &\le \|\partial_v^j g(t)\|_\infty .
\end{aligned}
\end{equation}
As in~\eqref{eq:whole-change}, let
$z=v-e^{-\tau}w-\int_s^t e^{r-t}q(r)\,dr$.
Since $P(t,s;v,w)=G_\tau(z)$ and $\partial_v z=1$,
differentiating~\eqref{eq:whole-gaussian} in $v$ gives
\[
 \partial_v^j g(t,v)=e^{-\tau}\int_{\mathbb R}
       (\partial_v^jG_\tau)(z)\,f(w)\,dw,\qquad j=0,1 .
\]
For $0<\tau\le1$, we bound $|f(w)|$ by $\|f\|_\infty$ and integrate
the kernel. At fixed $v$, the substitution $dw=-e^\tau\,dz$ yields
\[
 |\partial_v^j g(t,v)|
 \le e^{-\tau}\|f\|_\infty\int_{\mathbb R}|(\partial_v^jG_\tau)(z)|\,dw
 =\underbrace{e^{-\tau}e^\tau}_{=1}\|f\|_\infty
       \int_{\mathbb R}|(\partial_v^jG_\tau)(z)|\,dz .
\]
For $\tau>1$, we retain the factor $e^{-\tau}$ by bounding the kernel
and integrating $|f(w)|$ in $w$. We obtain
\[
 |\partial_v^j g(t,v)|
 \le e^{-\tau}\|\partial_v^jG_\tau\|_\infty\int_{\mathbb R}|f(w)|\,dw
 =e^{-\tau}\|\partial_v^jG_\tau\|_\infty\|f\|_1 .
\]
Taking the supremum in $v$ and applying the Gaussian estimates from
Step~1 of the proof of Proposition~\ref{prop:limit}, we obtain
\begin{equation}\label{eq:whole-kernel-bounds}
\begin{aligned}
 \|\partial_v^j g(t)\|_\infty
 &\le \|\partial_v^jG_\tau\|_1\|f\|_\infty
 \le C_a\tau^{-j/2}\|f\|_\infty, &&0<\tau\le1,\\
 \|\partial_v^j g(t)\|_\infty
 &\le e^{-\tau}\|\partial_v^jG_\tau\|_\infty\|f\|_1
 \le C_a e^{-\tau}\|f\|_1, &&\tau>1 .
\end{aligned}
\end{equation}
Substituting~\eqref{eq:whole-kernel-bounds} into~\eqref{eq:whole-contraction}
and summing over $j=0,1$ yields
\begin{equation}\label{eq:whole-decay}
 \|U(t)\|_\infty+\|\partial_v U(t)\|_\infty
 \le C_a
 \begin{cases}
  \tau^{-1/2}\|f\|_\infty,&0<\tau\le1,\\
  e^{-\tau}\|f\|_1,&\tau>1 .
 \end{cases}
\end{equation}
\end{subequations}
Since $0<\lambda<1$, integration of~\eqref{eq:whole-decay} yields
\[
\begin{aligned}
 &\int_s^\infty e^{\lambda(t-s)}
 \bigl(\|U(t)\|_\infty+\|\partial_v U(t)\|_\infty\bigr)\,dt\\
 &\quad\le C_a\left(\|f\|_\infty\int_0^1 e^{\lambda\tau}\tau^{-1/2}\,d\tau
             +\|f\|_1\int_1^\infty e^{-(1-\lambda)\tau}\,d\tau\right)\\
 &\quad\le C_a\left(2e^\lambda\|f\|_\infty+
             \frac{e^{-(1-\lambda)}}{1-\lambda}\|f\|_1\right)
 \le C_{a,h}\bigl(\|f\|_\infty+\|f\|_1\bigr).
\end{aligned}
\]
This proves~\eqref{eq:free-integral}.
\end{proof}

\Needspace{12\baselineskip}
\subsection{Construction of the supersolution}\label{app:weighted-comparison}

\begin{proof}[Completion of the proof of Theorem~\ref{thm:inhib} for $h>0$]
Take $Y(0)=N(0)$ in~\eqref{eq:inh-reference} and set
$H=e^{\lambda t}Z$ as in Section~\ref{sec:inh-moment} with $s=0$.
Choose a smooth nonincreasing function $\chi$ with
$\chi=1$ on $(-\infty,-1]$ and $\chi=0$ on $[0,\infty)$.
We seek a supersolution of~\eqref{eq:inh-common} of the form
\begin{equation}\label{eq:inh-barrier}
 V(t,v)=B(t)A_k(t,v)+e^{\lambda t}\chi(v)U(t,v).
\end{equation}
Since $\chi$ vanishes near $v=1$, Lemma~\ref{lemma:inh-weighted} gives
\[
 V(t,1)=0,\qquad (\mathcal R V)(t)=B(t)(\mathcal R A_k)(t)=B(t).
\]
To construct $U$, we extend $|Z(0,\cdot)|$ by zero to $[1,\infty)$.
The extension is continuous since $Z(0,1)=0$. By~\eqref{eq:Ik-def}, we have
\[
 \|\mathcal I_k f\|_\infty\le\|f\|_1,\qquad
 \|\mathcal I_k f\|_1\le\int_{-\infty}^1 |f(w)|
 \int_{-\infty}^w e^{-k(w-v)}\,dv\,dw=\frac{\|f\|_1}{k}.
\]
By Assumption~\ref{ass:classical-data}, $p_0$ is bounded.
Since $p_0$ has finite first absolute moment, these two inequalities
and~\eqref{eq:weighted-Lone} give $Z(0,\cdot)\in L^1\cap L^\infty$.
Applying Lemma~\ref{lemma:inh-kernel} with $s=0$ and $f$ equal to the extension
of $|Z(0,\cdot)|$, we obtain a nonnegative solution $U$ on $\mathbb R$ satisfying
\[
 \partial_t U=\mathcal D_t U-U+\mathcal K U,\qquad
 U(0,\cdot)=|Z(0,\cdot)|,\qquad
 (\mathcal K U)(t,v)=\int_v^\infty ke^{-k(w-v)}U(t,w)\,dw .
\]
This is the equation for $Z$ with the source term omitted and the
upper limit in $\mathcal I_k$ extended to infinity. Only $B(t)$ remains to be
determined. For these initial data, estimate~\eqref{eq:free-integral} reads
\begin{equation}\label{eq:inh-free-estimate}
  \int_0^\infty e^{\lambda t}
 \bigl(\|U(t)\|_\infty+\|\partial_v U(t)\|_\infty\bigr)\,dt
 \le C_{a,h} \bigl(\|Z(0,\cdot)\|_\infty+\|Z(0,\cdot)\|_1\bigr).
\end{equation}

\par\medskip
\Needspace{6\baselineskip}
\noindent\emph{The choice of $B(0)$.}
For $-1\le v<1$, Lemma~\ref{lem:weighted-positive} and~\eqref{eq:Ik-def} give
\begin{equation}\label{eq:inh-cutoff-lower}
 A_k(t,v)\ge\int_{\max\{v,0\}}^1 e^{-k(w-v)}\,dw
 \ge e^{-2k}\eta(v),\qquad \eta(v)=\min\{1,1-v\}.
\end{equation}
Since $Z(0,\cdot)$ is bounded and $Z(0,1)=0$, Lemma~\ref{lemma:inh-weighted}
implies
\[
 \lim_{v\uparrow1}\frac{Z(0,v)}{\eta(v)}
 =-\partial_v Z(0,1^-)=N(0)-Y(0)=0,\qquad
 K_0=\sup_{v<1}\frac{|Z(0,v)|}{\eta(v)}<\infty .
\]
Taking $B(0)=e^{2k}K_0$ in~\eqref{eq:inh-barrier} and
using~\eqref{eq:inh-cutoff-lower}, we obtain
\begin{equation}\label{eq:inh-barrier-start}
  V(0,v)\ge
 \begin{cases}
 U(0,v)=|Z(0,v)|,&v\le-1,\\
 B(0)A_k(0,v)\ge K_0\eta(v)\ge |Z(0,v)|,&-1<v<1 .
 \end{cases}
\end{equation}

\par\medskip
\Needspace{6\baselineskip}
\noindent\emph{The choice of $\partial_t B(t)$.}
Using $\mathcal R V=B$ and~\eqref{eq:inh-weight-system}, we expand~\eqref{eq:inh-barrier} to obtain
\begin{equation}\label{eq:inh-barrier-error}
\begin{aligned}
 &(\partial_t-\mathcal L_t-\lambda)V-(\mathcal R V)W_\lambda\\
 &\quad=(\partial_t B(t))A_k
       +B(t)\underbrace{\bigl[(\partial_t-\mathcal L_t-\lambda)A_k-W_\lambda\bigr]}_{=0}\\
 &\qquad\quad{}+e^{\lambda t}
       \bigl[\lambda\chi U+(\partial_t-\mathcal L_t-\lambda)(\chi U)\bigr]\\
 &\quad=(\partial_t B(t))A_k+e^{\lambda t}(\partial_t-\mathcal L_t)(\chi U).
\end{aligned}
\end{equation}
\par\Needspace{16\baselineskip}
\noindent To compute the last term in~\eqref{eq:inh-barrier-error}, we write
$q(t)=h+bN(t)$. By~\eqref{eq:Ik-def} and the product rule, we have
\[
\begin{aligned}
 \mathcal D_t(\chi U)
 &=a\bigl[\chi\partial_{vv}U+2(\partial_v\chi)(\partial_v U)
          +(\partial_{vv}\chi)U\bigr]\\
 &\quad +(v-q(t))\bigl[\chi\partial_v U+(\partial_v\chi)U\bigr]\\
 &=\chi\mathcal D_t U+2a(\partial_v\chi)(\partial_v U)+U\mathcal D_t\chi .
\end{aligned}
\]
Since $\partial_t\chi=0$, the definition of $\mathcal L_t$ in
Lemma~\ref{lemma:inh-weighted} and the equation for $U$ in
Lemma~\ref{lemma:inh-kernel} yield
\[
\begin{aligned}
 (\partial_t-\mathcal L_t)(\chi U)
 &=\chi\partial_t U-\mathcal D_t(\chi U)+\chi U-k\mathcal I_k(\chi U)\\
 &=\chi\underbrace{(\partial_t-\mathcal D_t+1)U}_{=\mathcal K U}
   -k\mathcal I_k(\chi U)-2a(\partial_v\chi)(\partial_v U)-U\mathcal D_t\chi\\
 &=\chi\mathcal K U-k\mathcal I_k(\chi U)-a(\partial_{vv}\chi)U\\
 &\quad{}-2a(\partial_v\chi)(\partial_v U)-(v-q(t))(\partial_v\chi)U .
\end{aligned}
\]
Since $\chi$ is nonincreasing, $\chi=0$ on $[0,\infty)$ and $U\ge0$, we have
\[
 \chi(v)(\mathcal K U)(t,v)-k \mathcal I_k(\chi U)(t,v)
 =\int_v^\infty ke^{-k(w-v)}
   \bigl(\chi(v)-\chi(w)\bigr)U(t,w)\,dw\ge0 .
\]
On $[-1,0]$, the signs $bN(t)\le0$ and $\partial_v\chi\le0$ imply
\[
 -(v-q(t))(\partial_v\chi)U=(v-h-bN(t))|\partial_v\chi|U\ge-(1+h)|\partial_v\chi|U .
\]
Since $\partial_v\chi$ and $\partial_{vv}\chi$ vanish outside $[-1,0]$, we conclude that
\[
 (\partial_t-\mathcal L_t)(\chi U)
 \ge -C_{a,h}\bigl(\|U(t)\|_\infty+\|\partial_v U(t)\|_\infty\bigr)
       \mathbf1_{[-1,0]} .
\]
With the same constant $C_{a,h}$, choose $B$ absolutely continuous
so that for almost every $t>0$,
\begin{equation}\label{eq:inh-barrier-growth}
 \partial_t B(t)=e^{2k}C_{a,h} e^{\lambda t}
 \bigl(\|U(t)\|_\infty+\|\partial_v U(t)\|_\infty\bigr).
\end{equation}
On $[-1,0]$, \eqref{eq:inh-cutoff-lower} gives $A_k\ge e^{-2k}$.
Substituting~\eqref{eq:inh-barrier-growth} into~\eqref{eq:inh-barrier-error}, we obtain
\[
 (\partial_t-\mathcal L_t-\lambda)V-(\mathcal R V)W_\lambda
 \ge (\partial_t B(t))\bigl(A_k-e^{-2k}\mathbf1_{[-1,0]}\bigr)\ge0 .
\]

\par\medskip
\Needspace{6\baselineskip}
\noindent\emph{Comparison at the threshold.}
By~\eqref{eq:inh-barrier-growth}, \eqref{eq:inh-free-estimate} and
$\|Z(0,\cdot)\|_\infty\le K_0$, we have
\[
B(t)=e^{2k}K_0+\int_0^t \partial_u B(u)\,du
 \le C_{a,h}\bigl(K_0+\|Z(0,\cdot)\|_1\bigr),\qquad t\ge0 .
\]
The bounds on $H$ and $A_k$ following~\eqref{eq:inh-local-bounds}
require only Assumption~\ref{ass:classical-data} and~\eqref{as:first-moment} on $p_0$. Together with Lemma~\ref{lemma:inh-kernel},
they give the boundedness and continuity of $H$ and $V$ on each
$[0,T]\times(-\infty,1]$.
Applying Lemma~\ref{lem:comparison} to $-V$, $H$ and $V$ with
\eqref{eq:inh-barrier-start} and using~\eqref{eq:inh-comparison-traces}, we obtain for $t\ge0$,
\[
 e^{\lambda t}|N(t)-Y(t)|
 =|(\mathcal R H)(t)|\le(\mathcal R V)(t)=B(t)\le  C_{a,h}\bigl(K_0+\|Z(0,\cdot)\|_1\bigr) .
\]
Since $\partial_t Y=\lambda(N-Y)$, Proposition~\ref{prop:limit} with $s_0=0$ and uniqueness
of the stationary pair as in Section~\ref{sec:inh-moment} yield
\[
 |N(t)-n_*|+\|p(t,\cdot)-p_*\|_1
 \le  Ce^{-\lambda t},\qquad t\ge0 . \qedhere
\]
\end{proof}
\Needspace{21\baselineskip}

\end{document}